\documentclass[11pt]{amsart}
\usepackage{amsmath,amssymb,amsthm,enumerate,array}
\usepackage[margin=1.1in]{geometry}
\usepackage[colorlinks=true,linkcolor=blue,citecolor=blue]{hyperref}
\usepackage{cleveref}

\newtheorem{Mainthm}{Main Theorem}
\newtheorem{thm}{Theorem}[section]
\newtheorem{prop}[thm]{Proposition}
\newtheorem{lemma}[thm]{Lemma}
\newtheorem{cor}[thm]{Corollary}
\newtheorem{conj}[thm]{Conjecture}

\theoremstyle{definition}

\theoremstyle{remark}
\newtheorem{remark}[thm]{Remark}
\numberwithin{equation}{section}

\def\cA{{\mathcal A}}\def\cB{{\mathcal B}}\def\cC{{\mathcal C}}\def\cD{{\mathcal D}}\def\cE{{\mathcal E}}\def\cF{{\mathcal F}}
\def\cH{{\mathcal H}}\def\cI{{\mathcal I}}\def\cM{{\mathcal M}}
\def\cS{{\mathcal S}}\def\cV{{\mathcal V}}\def\cW{{\mathcal W}}
\def\fg{{\mathfrak g}}\def\fa{{\mathfrak a}}\def\fh{{\mathfrak h}}\def\fp{{\mathfrak p}}
\def\osp{\mathfrak{osp}}\def\fsl{\mathfrak{sl}}\def\fso{\mathfrak{so}}\def\fsp{\mathfrak{sp}}
\def\C{\mathbb{C}}\def\Z{\mathbb{Z}}\def\N{\mathbb{N}}
\def\bb{\bar b}\def\bc{\bar c}
\DeclareMathOperator{\Com}{Com}\DeclareMathOperator{\Sym}{Sym}\DeclareMathOperator{\gr}{gr}\DeclareMathOperator{\Mat}{Mat}
\DeclareMathOperator{\tr}{tr}\DeclareMathOperator{\Ad}{Ad}
\newcommand{\no}[1]{:\!#1\!:}
\newcommand{\vac}{\mathbf 1}
\newcommand{\Hrel}[2]{H^{\frac\infty2+#1}\big(\widehat{\fso}_n,\fso_n;#2\big)}
\newcommand{\Ld}{L^{\mathrm{diag}}}

\begin{document}

\title{Logarithmic Minimal $W$-Algebras of Type $D$}
\author{T. Arakawa}
\address{Okinawa Institute of Science and Technology (OIST), 1919-1 Tancha, Onna-son, Kunigami-gun, Okinawa, Japan 904-0497}
\email{tomoyuki.arakawa@oist.jp}
\author{T. Creutzig}
\address{Department Mathematik, Friedrich-Alexander Universit\"at Erlangen-N\"urnberg, 
Erlangen, Germany}
\email{thomas.creutzig@fau.de}
\author{A. Kontrec}
\address{University of Zagreb, Faculty of Mechanical Engineering and Naval Architecture,
Ivana Lu\v ci\' ca 5, 10002 Zagreb, p.p. 102, Croatia}
\email{ana.kontrec@fsb.unizg.hr}
\author{A. Linshaw}
\address{Department of Mathematics, University of Denver, C. M. Knudson Hall, 2390 S. York St., Denver, CO 80210}
\email{andrew.linshaw@du.edu}
\author{V. Sopin}
\address{Shanghai Institute for Mathematics and Interdisciplinary Sciences, Shanghai 200433, China; Research Institute of Intelligent Complex Systems, Fudan University, Shanghai 200433, China}
\email{vVS@myself.com, vsopin@simis.cn}

\begin{abstract}
We prove that the simple lisse minimal $W$-algebra of type $D_n$ is non-rational at every nonnegative integer level for all $n\geq 4$. This establishes the non-rationality assertion of \cite[Conjecture~1]{ACK} for type $D_4$ and extends it to all higher ranks.
 \end{abstract}

\maketitle
\tableofcontents

\section{Introduction}
The theory of vertex operator algebras was initially developed largely in the rational setting, motivated in particular by rational conformal field theory. A fundamental result of Zhu \cite{Zhu} established the modular invariance of characters of rational, \(C_2\)-cofinite vertex operator algebras and initiated the systematic use of finiteness conditions in the representation theory of vertex operator algebras. Many of the basic examples, including affine vertex operator algebras at positive integral levels, Virasoro minimal models, and positive-definite lattice vertex operator algebras, belong to this semisimple framework.

A substantially richer picture emerges when rationality is dropped while \(C_2\)-cofiniteness is retained. Such vertex operator algebras arise naturally in logarithmic conformal field theory, where the Virasoro zero mode \(L_0\) may act nonsemisimply on modules. Miyamoto \cite{Miyamoto} extended Zhu's modular-invariance theory to the \(C_2\)-cofinite non-semisimple setting, where ordinary characters must in general be supplemented by pseudo-trace functions. Thus \(C_2\)-cofinite, or lisse, vertex operator algebras retain strong finiteness and modularity properties even when their representation categories are not semisimple.

Among the prototypical examples are the triplet algebras \(\mathcal W(p)\) and the symplectic fermion vertex operator algebras. Adamovi\'c and Milas \cite{AMtriplet} proved that the triplet algebras are \(C_2\)-cofinite but non-rational and constructed logarithmic modules for them. Closely related examples arise from symplectic fermions: Abe \cite{Abe} showed that the even part \(SF^+\) of the symplectic fermion vertex operator superalgebra, equivalently its \(\mathbb Z_2\)-orbifold, is \(C_2\)-cofinite but non-rational and determined its irreducible modules and automorphism group. In rank one, this construction recovers the \(c=-2\) triplet algebra. These examples have become basic testing grounds for logarithmic conformal field theory and for the study of non-semisimple representation categories.

A categorical theory appropriate to this setting has developed in parallel. The logarithmic tensor category theory of Huang--Lepowsky--Zhang \cite{HLZ} provides a general framework for generalized modules and logarithmic intertwining operators. Symplectic fermions and the triplets have played a central role in making the resulting non-semisimple structures explicit, including their braided tensor categories and their relation to finite-dimensional quasi-Hopf algebras; see, for example, \cite{GRsf,DR, TW, GN, CGR, CLR1, CLR2}. These developments are closely related to the construction of full logarithmic conformal field theories and to non-semisimple analogues of modular tensor category methods; see, for instance, the work of Fuchs and Schweigert \cite{FS} and references therein. Non-semisimple analogues of the Verlinde formula \cite{C} and their relation to pseudo-trace functions provide another manifestation of this structure \cite{GR, CG}.  

Despite these developments, explicit infinite families of lisse but non-rational vertex operator algebras remain relatively scarce, especially in comparison with the wealth of known rational examples. It is therefore natural to seek new infinite families for which both the lisse property and non-rationality can be established uniformly, and whose logarithmic representation theory can be studied explicitly. 
Our principal result supplies such a family: the simple minimal \(W\)-algebras of type \(D_n\) at nonnegative integer levels are non-rational for every \(n\geq4\). This proves the non-rationality assertion of \cite[Conjecture~1]{ACK} in type \(D_4\) and extends it to all higher ranks. The key ingredient is a realization in relative semi-infinite (BRST) cohomology. This realization allows us to construct grading-restricted generalized modules on which \(L_0\) acts nonsemisimply.

Let \(\mathcal W^k(\mathfrak g,f_{\min})\) denote the universal minimal \(W\)-algebra associated with \(\mathfrak g\) at level \(k\) \cite{KRW,KW04}, and let
\[
\mathcal W_k(\mathfrak g,f_{\min})
\]
denote its unique simple graded quotient. Our first main result is the following.

\begin{Mainthm}[Theorem \ref{thm:nonrational}]\label{Mainthm:B}
For every even \(N\geq 8\) and every integer \(\ell\geq0\), the simple minimal \(W\)-algebra
\[
\mathcal W_\ell(\mathfrak{so}_N,f_{\min})
\]
is not rational.
\end{Mainthm}

It was proved in \cite{AM} that
\[
\mathcal W_\ell(\mathfrak{so}_N,f_{\min})
\]
is lisse for every integer \(\ell\geq-2\). Hence Main Theorem \ref{Mainthm:B} provides an infinite family of lisse but non-rational vertex
operator algebras. At level \(-1\) the algebra is rational \cite{CFKLN}. At the collapsing level \(-2\) it is \(L_{N/2-4}(\mathfrak{sl}_2)\),
which is trivial precisely when \(N=8\) in this range \cite[Theorem 3.33]{Jin}.

We establish non-rationality by explicitly constructing a logarithmic module. We construct a grading-restricted generalized module for
\[
\mathcal W_\ell(\mathfrak{so}_{r+4},f_{\min})
\]
whose lowest conformal-weight space has conformal weight \(0\) and on which \(L_0\) has a Jordan block of size \(2\). Consequently, the Zhu algebra of the minimal $W$-algebra is not semisimple. This is also consistent with the corresponding non-semisimplicity phenomenon for finite \(W\)-algebras studied in \cite{P}.

We cannot use Drinfeld--Sokolov reduction to transport the representation theory of simple affine vertex algebras to prove Main Theorem  \ref{Mainthm:B} 
since $H_{DS,f_{\min}}(L_k(\mathfrak g))=0$ at nonnegative integer levels $k$ \cite{A},
where $H_{DS,f_{\min}}$ denotes quantum Drinfeld--Sokolov reduction with respect to the minimal nilpotent $f_{\min}$.
Instead, 
the key ingredient in the construction is a new realization of
\(\mathcal W_\ell(\mathfrak{so}_{r+4},f_{\min})\)
by relative semi-infinite, or BRST, cohomology. Let \(r\geq4\) be even and \(\ell\geq0\), and put
\[
n=\ell+2,\qquad s=\frac r2+\ell.
\]
Consider the vertex superalgebra
\[
\mathcal V=L_s(\mathfrak{osp}_{n|2})\otimes\mathcal F(nr),
\]
where
\[
\mathcal F(nr)=\mathcal F(\mathbb C^n\otimes\mathbb C^r)
\]
is the free fermion vertex superalgebra. The even part of \(\mathfrak{osp}_{n|2}\) is
\[
\mathfrak{so}_n\oplus\mathfrak{sl}_2.
\]
We normalize the invariant form so that the \(\mathfrak{sl}_2\)-factor of
\(L_s(\mathfrak{osp}_{n|2})\) has level \(s\). The \(\mathfrak{so}_n\)-factor then has level \(-2s\), whereas \(\mathcal F(nr)\) carries commuting actions of
\(\widehat{\mathfrak{so}}_n\) and \(\widehat{\mathfrak{so}}_r\) at levels \(r\) and \(n\), respectively. The diagonal \(\widehat{\mathfrak{so}}_n\)-action on \(\mathcal V\) therefore has level
\[
-2s+r=-2(n-2),
\]
which cancels the level of the ghost currents for the half-trace form on $\mathfrak{so}_n$. Thus the relative semi-infinite cohomology is defined. Moreover,
\[
O_n/SO_n\cong\mathbb Z_2
\]
acts naturally on this cohomology.
When $n=2$, write $H^T$ for the diagonal current corresponding to a nonzero generator of $\mathfrak{so}_2$.

Our second main theorem identifies its \(\mathbb Z_2\)-orbifold with the minimal \(W\)-algebra.

\begin{Mainthm}[Theorem \ref{thm:main}]\label{Mainthm:A}
For every even \(r\geq4\) and every integer \(\ell\geq0\),
\[
H^{\frac\infty2+j}
\big(
\widehat{\mathfrak{so}}_n,\mathfrak{so}_n;\mathcal V
\big)=0
\qquad (j\neq0),
\]
and there is an isomorphism of vertex operator algebras
\[
\mathcal W_\ell(\mathfrak{so}_{r+4},f_{\min})
\cong
H^{\frac\infty2+0}
\big(
\widehat{\mathfrak{so}}_n,\mathfrak{so}_n;\mathcal V
\big)^{\mathbb Z_2}.
\]
\end{Mainthm}

This realization is the main structural input for Main Theorem \ref{Mainthm:B}. It transports suitable nonsemisimple modules of the orthosymplectic affine vertex superalgebra through relative semi-infinite cohomology, yielding the logarithmic module described above.

The proof of Main Theorem \ref{Mainthm:A} combines the uniqueness theorem for minimal \(W\)-algebras \cite{ACKL}, faithful localization \cite{ADS}, the Casimir trace identity for Ramond-twisted modules \cite{Jin}, and the realization of
$L_s(\mathfrak{osp}_{n|2})$  in \cite{CLS, LS1}.

It may also be viewed as a higher-level counterpart of the realization
\[
\mathcal W_{-1}(\mathfrak{so}_{r+4},f_{\min})
\cong
\big(
L_{r/2-1}(\mathfrak{osp}_{1|2})\otimes\mathcal F(r)
\big)^{\mathbb Z_2},
\]
established in \cite{CFKLN}.

An additional consequence of the realization is an explicit integral formula for the equivariant vacuum character of
\[
\mathcal W_\ell(\mathfrak{so}_{r+4},f_{\min}).
\]
Indeed, the vanishing of the relative semi-infinite cohomology outside degree zero allows its character to be computed by the Euler--Poincar\'e principle. Combined with the free-field realization of \(L_s(\mathfrak{osp}_{n|2})\), this leads first to a constant-term formula for its \(O(n)\times SU(2)\)-equivariant affine vacuum character and then to an \(O(n)\)-integral formula for the vacuum character of the minimal \(W\)-algebra. More precisely, if \(x\in SU(2)\), \(y\in SO(r)\), and
\[
A_{n,s}(q;g,x)=\operatorname{tr}_{L_s(\mathfrak{osp}_{n|2})}(gxq^{L_0}),
\]
then Theorem \ref{thm:vacuum-characters} gives
\begin{align*}
&\operatorname{tr}_{\mathcal W_\ell(\mathfrak{so}_{r+4},f_{\min})}
\left(xyq^{L_0-c(\ell)/24}\right)\\
&\quad=q^{-c(\ell)/24}\int_{O(n)} A_{n,s}(q;g,x)
\prod_{m\geq1}
\det_{\mathbb C^n\otimes\mathbb C^r}\left(1+q^{m-1/2}(g\otimes y)\right)
\det_{\wedge^2\mathbb C^n}\left(1-q^m\wedge^2g\right)^2\,dg,
\end{align*}
where \(A_{n,s}(q;g,x)\) itself is given by an explicit theta-function constant-term formula. In particular, setting \(x=y=1\) gives an explicit integral expression for the ordinary vacuum character. Thus the semi-infinite realization provides not only a structural description of these logarithmic minimal \(W\)-algebras, but also an effective character formula.

The BRST realization of Main Theorem \ref{Mainthm:A} also admits a natural coset interpretation.
Consider the natural vertex algebra homomorphism
\begin{align}\label{eq:coset-realization}
 \pi\colon   \Com\big(V^{-2(n-2)}(\mathfrak{so}_n),\mathcal V\big)^{\mathbb{Z}_2}
    \to H^{\frac\infty2+0}
\big(\widehat{\mathfrak{so}}_n,\mathfrak{so}_n;\mathcal V\big)^{\mathbb Z_2}
\cong \mathcal W_\ell(\mathfrak{so}_{r+4},f_{\min}).
\end{align}

\begin{Mainthm}[Theorem \ref{thm:kernel}]\label{thm:C}
Let \(r\geq4\) be even and \(n=\ell+2\). The map
\eqref{eq:coset-realization}
is surjective. For \(n\geq3\), its kernel is generated by the central-charge-zero Virasoro element \(L^{\mathrm{diag}}\) of Lemma
\ref{lem:Ldiag}. The same description holds before taking invariants. For \(n=2\), write \(A=\Com(H^T,\mathcal V)\) and \(A^\pm\) for its
reflection eigenspaces. The kernel before taking invariants is \(\langle H^T\rangle_A\), and the kernel on \(A^+\) is
\[
\langle H^T\rangle_A\cap A^+=\sum_{m\geq1}H^T_{(-m)}A^- .
\]
\end{Mainthm}

We also prove that, for the same values of \(N\) and \(\ell\) as in Main Theorem \ref{Mainthm:B}, the maximal ideal of
\(\mathcal W^\ell(\mathfrak{so}_N,f_{\min})\) is generated by the maximal ideal of its universal affine subalgebra associated with
\(\mathfrak g^\natural\). Theorem \ref{prop:powers} gives the generators as powers of highest-root currents. This presentation yields the affine
integrability criterion for ordinary modules in Theorem \ref{thm:integrable}. Another consequence of Theorem \ref{prop:powers} is that $\cW_{\ell+1}(\mathfrak{so}_{r+4}, f_{\text{min}})$ embeds into $\cW_{\ell}(\mathfrak{so}_{r+4}, f_{\text{min}}) \otimes L_1(\mathfrak{so}_{r+4})$; see Remark \ref{rem:embedding}. 

\smallskip

Although the preceding results are proved uniformly for even \(r\), the level-zero case admits a second and rather different treatment. When \(\ell=0\), the relative cohomology is the quotient
\[
\Com(H^T,\mathcal V)/\langle H^T\rangle.
\]
The lattice realization of the charged fermions gives vertex generators of this quotient at every rank. The branching rule for
\(L_2(\mathfrak{so}_r)\subset L_1(\mathfrak{sl}_r)\) then identifies its reflection orbifold with the minimal \(\mathcal W\)-algebra for both
even and odd \(r\).

\begin{Mainthm}[Theorem \ref{thm:CthetaD}]\label{thm:Dintro}
For every integer \(r\geq3\),
\[
\mathcal W_0(\mathfrak{so}_{r+4},f_{\min})
\cong
\left(
\Com(H^T,\mathcal V)/\langle H^T\rangle
\right)^{\mathbb Z_2},
\qquad
\mathcal V=L_{r/2}(\mathfrak{osp}_{2|2})\otimes\mathcal F(2r).
\]
\end{Mainthm}

For odd \(r\geq3\) and positive integral \(\ell\), we conjecture that the same relative semi-infinite cohomology and coset constructions realize
\(\mathcal W_\ell(\mathfrak{so}_{r+4},f_{\min})\), as stated in Conjecture \ref{conj:odd}. The main obstruction to extending the uniform proof is that the relevant \(\mathfrak{sl}_2\)-level is then half-integral rather than integral, so the integrability and free-field arguments used above are no longer available.

As in \cite{CFKLN}, the perspective that led us to discover the realization given by Theorem \ref{thm:main} comes from the universal $2$-parameter vertex algebra $\cW^{\mathfrak{sp}_2}_{\infty}$ of type $\cW(1^3, 2, 3^3, 4,\dots)$, constructed in \cite{CKL}. This admits $8$ families of $1$-parameter quotients $\mathcal{C}^\psi_{XY}(n,m)$, for $X\in\{B,C\}$, $Y\in\{B,C,D,O\}$, and $n,m\geq 0$. These families are obtained from affine cosets, with a reflection orbifold in the orthogonal cases below, of
a $\mathcal{W}$-(super)algebra $\mathcal{W}^\psi_{XY}(n,m)$, whose nilpotent is principal in
$\mathfrak{b}\in\{\mathfrak{sp}_{2m},\mathfrak{so}_{2m+1}\}$. In every case, $\mathfrak{sp}_2$
sits at a level which we denote by $K$, and $\psi$ is the critically shifted level of the ambient affine algebra.

Write $\mathcal W^t=\mathcal W^t(\mathfrak{so}_{r+4},f_{\min})$ and $\mathcal W_t$ for its simple quotient.
The affine subalgebra of $\mathcal W^t$ is $V^{t+r/2}(\mathfrak{sl}_2)\otimes V^{t+2}(\mathfrak{so}_r)$, so $K=t+r/2$.
For $m=1$ the following identifications of one-parameter families hold \cite[\S4]{CKL}:
\[
\mathrm{Com}\big(V^{t+2}(\mathfrak{so}_r),\mathcal W^t\big)^{\mathbb Z_2}\;\cong\;
\begin{cases}
\mathcal C^{\psi}_{CD}(\tfrac r2,1), & r\text{ even},\\[2pt]
\mathcal C^{\psi}_{CB}(\tfrac{r-1}2,1), & r\text{ odd},
\end{cases}
\qquad \psi=t+r+2 .
\]

On the orthosymplectic side, $\mathrm{Com}(V^{-2K}(\mathfrak{so}_d),V^K(\mathfrak{osp}_{d|2}))^{\mathbb Z_2}$
belongs to the family $\mathcal C^{\psi}_{BD}(\tfrac d2,0)$ for even $d$ and
$\mathcal C^{\psi}_{BB}(\tfrac{d-1}2,0)$ for odd $d$, with $\psi=K+2-d/2$.
At $t=a$, $d=a+2$ and $K=a+r/2$, the two cosets have the same central charge and the same residual $\mathfrak{sp}_2$ level.
This intersection of truncation curves suggests the isomorphism
\begin{equation}\label{eq:intro-main-conj}
\mathrm{Com}\big(L_{a+2}(\mathfrak{so}_r),\mathcal{W}_a\big)^{\mathbb{Z}_2}
\;\cong\;
\mathrm{Com}\big(L_{-r-2a}(\mathfrak{so}_{a+2}),L_{a+r/2}(\mathfrak{osp}_{a+2|2})\big)^{\mathbb{Z}_2}
\qquad (a\ge 1).
\end{equation}
At $a=0$ and $r\geq3$, the left side properly contains the right side as a conformal subalgebra, and the right side is not lisse
(Corollary \ref{cor:coset}). We expect the left side to be lisse for even $r\geq4$. For all integers $a\geq1$ and $r\geq3$ we expect \eqref{eq:intro-main-conj} to hold, and for even $r$ we expect the common algebra to be a lisse quotient of $\cW^{\mathfrak{sp}_2}_{\infty}$. Corollary \ref{cor:logcosets} proves non-rationality for even $r$ on each side independently.

Taking the $\mathfrak{sl}_2$ coset on both sides leads to the following conjecture. In these formulas the commutants can always be formed using the affine currents. At levels where simplicity of a current subalgebra is open, its identification with the indicated simple affine algebra is part of the conjecture.
\begin{conj}\label{conj:full}
Let $a\ge1$ and $r\ge3$ be integers. Then
$$
\mathrm{Com}\big(L_{a+r/2}(\mathfrak{sl}_2)\otimes L_{a+2}(\mathfrak{so}_r),\mathcal{W}_a\big)^{\mathbb{Z}_2}
\;\cong\;
\mathrm{Com}\big(L_{a+r/2}(\mathfrak{sp}_2)\otimes L_{-r-2a}(\mathfrak{so}_{a+2}),
L_{a+r/2}(\mathfrak{osp}_{a+2|2})\big)^{\mathbb{Z}_2},
$$
and both sides are lisse. For odd $r$ we also conjecture that both sides are non-rational.
\end{conj}

For all these parameters the two full current commutants and their indicated orbifolds are $\Z_{\geq0}$-graded of CFT type with zero weight-one space (Corollary \ref{cor:logcosets}).
Conjecture \ref{conj:full} would give an $\mathbb{N}\times\mathbb{N}$ family of lisse, non-rational vertex algebras of
CFT type with trivial weight one space, analogous to the triplet algebras. It would also show
that logarithmic vertex algebras of this kind arise as affine cosets of affine vertex
superalgebras.

The paper is organized as follows. Section \ref{sec:prelim} recalls minimal \(W\)-algebras of type \(D\), twisted
modules, and the Casimir trace identity. Section \ref{sec:osp} studies the affine vertex superalgebra \(L_s(\mathfrak{osp}_{n|2})\), while
Section \ref{sec:vanish} establishes the vanishing and simplicity results for the relative semi-infinite cohomology. Sections \ref{sec:embedding}
and \ref{sec:BD} prove the realization theorem and derive the equivariant vacuum character formula. Section \ref{sec:log} constructs the
logarithmic module and proves non-rationality, and Section \ref{sec:modules} studies ordinary modules. Section \ref{sec:coset} proves the coset
theorem and formulates the conjectures for odd \(r\). Section \ref{sec:level0} gives the lattice proof at level zero. Appendix \ref{app:tables} gives the ordinary modules obtained from the construction of Section \ref{sec:modules} for $r=4$ and $\ell=0,1$.

\bigskip
\noindent \textbf{Acknowledgements}.
Tomoyuki Arakawa is partially supported by JSPS KAKENHI Grant Numbers
25K21659 and 26H01997. 
Part of this paper was written during his stay at SLMath 
for the program
``Representation Theory Under the Influence of Quantum Field Theory".
He thanks the institute for its excellent working environment.
Thomas Creutzig is supported by DFG project Projektnummer 551865932.
Ana Kontrec is partially supported by the Croatian Science Foundation
under the project IP-2022-10-9006 and partially funded by the EU NextGeneration under the Juraj Dobrila University of Pula institutional research project number $IIP\textunderscore UNIPU\textunderscore 010159$.
Andrew Linshaw is supported by NSF Grant DMS-2401382 and Simons Foundation Grant MPS-TSM-00007694.

\bigskip 
\noindent \textbf{Statement about use of AI.}
The main new idea in this paper, which is the realization of $\cW_a(\mathfrak{so}_{r+4}, f_{\text{min}})$ for $a \in \mathbb{Z}_{\geq 0}$ via relative semi-infinite cohomology, or alternatively as an orbifold of the simple quotient of a diagonal coset, is due to the authors. It is the correct analogue of the orbifold realization of $\cW_{-1}(\mathfrak{so}_{r+4}, f_{\text{min}})$ in \cite{CFKLN}, and was inspired by properties of the universal object $\cW^{\mathfrak{sp}_2}_{\infty}$ constructed in \cite{CKL}. After proving the case $r=4$ and $a=0$, the authors proposed proof strategies and identified relevant inputs from \cite{ADS,CLS}. Claude and ChatGPT then generated a proof of the main result in full generality. Claude also generated a construction of logarithmic modules based on the realization proposed by the authors. The main body of the text was initially drafted by Claude and subsequently revised and edited by the authors. We take full responsibility for the correctness of the results. 
\section{Preliminaries}\label{sec:prelim}

\subsection{Conventions}
All vertex superalgebras are graded by $\frac12\Z_{\geq0}$, and modules are graded by generalized $L_0$-eigenvalues. A
\emph{grading-restricted generalized module} is a module whose generalized $L_0$-eigenspaces are finite-dimensional and whose
eigenvalues are bounded below in each coset of $\Z$. A vertex operator algebra $V$ is \emph{rational} if every $\frac12\N$-gradable weak
module is a direct sum of irreducible ordinary modules. On an ordinary module $L_0$ acts semisimply.

We write $Y(a,z)=\sum_{j\in\Z}a_{(j)}z^{-j-1}$. For a state $a$ of conformal weight $\Delta_a$, the conformal modes are
$a_m=a_{(m+\Delta_a-1)}$, so that $Y(a,z)=\sum_m a_m z^{-m-\Delta_a}$.
For a vertex superalgebra $V$, put $C_2(V)=\mathrm{span}\{u_{(-2)}v:u,v\in V\}$ and $R_V=V/C_2(V)$.
For an affine superscheme $X$, we write $J_\infty X$ for its arc space and $\mathcal O(J_\infty X)$ for its coordinate superalgebra.

\subsection{Ideals, commutants and projections}
We take subalgebras and ideals of vertex superalgebras to be parity-stable. For a vertex superalgebra $V$ and a subset $X\subseteq V$ we write $\langle X\rangle_V$, or $\langle X\rangle$, for the ideal generated by $X$.

\begin{lemma}\label{lem:ideal}
Let $V$ be a vertex superalgebra and let $a\in V$ be homogeneous for parity. Then
$$\langle a\rangle_V=\mathrm{span}\{a_{(j)}v:\ j\in\Z,\ v\in V\}.$$
\end{lemma}

\begin{proof}
Let $S_x=\mathrm{span}\{w_{(p)}x:\ w\in V,\ p\in\Z\}$ for $x\in V$. We first show that $S_x$ is stable under all modes. Fix $u,v\in V$ and choose
$l\geq0$ with $u_{(j)}x=0$ for $j\geq l$. Weak associativity \cite[Ch.~3]{LL} gives
$$(z_0+z_2)^lY(u,z_0+z_2)Y(v,z_2)x=(z_0+z_2)^lY(Y(u,z_0)v,z_2)x .$$
The right side has coefficients in $S_x$. On the left, the coefficient of $z_0^{-m-1+l}z_2^{-n-1}$ (after expanding in non-negative powers of
$z_2$) is $u_{(m)}v_{(n)}x$ plus a finite combination of the vectors $u_{(m-i)}v_{(n+i)}x$, $i\geq1$. Since $v_{(n)}x=0$ for $n\gg0$, descending
induction on $n$ gives $u_{(m)}v_{(n)}x\in S_x$ for all $m,n$. Now put $S=\sum_{k\geq0}S_{\partial^kx}$ with $x=a$. It is stable under all modes, and
it is stable under $\partial$ because $\partial(w_{(p)}\partial^ka)=-p\,w_{(p-1)}\partial^ka+w_{(p)}\partial^{k+1}a$. A $\partial$-stable left ideal is a
two-sided ideal, by skew-symmetry. Since $a\in S\subseteq\langle a\rangle$, we get $S=\langle a\rangle$. Finally, by skew-symmetry $w_{(p)}\partial^ka$ is a
finite combination of the vectors $\partial^j\big((\partial^ka)_{(q)}w\big)$, and $(\partial^ka)_{(q)}$ is a multiple of $a_{(q-k)}$; and
$\partial(a_{(q)}w)=-q\,a_{(q-1)}w+a_{(q)}\partial w$. Hence $S$ is the span of the vectors $a_{(q)}w$.
\end{proof}

\begin{lemma}\label{lem:projsimple}
Let $V$ be a vertex superalgebra and $C\subseteq V$ a vertex subalgebra. Suppose there is a linear projection $e\colon V\to C$, $e|_C=\mathrm{id}$,
which commutes with the operators $x_{(j)}$ for all $x\in C$ and $j\in\Z$.
\begin{enumerate}
\item For every $a\in C$, $\langle a\rangle_V\cap C=e\big(\langle a\rangle_V\big)=\langle a\rangle_C$.
\item If $V$ is simple, then $C$ is simple.
\end{enumerate}
\end{lemma}

\begin{proof}
(1) It suffices to treat each parity component of $a$ separately, since the generated ideal is their sum. For homogeneous $a$, Lemma \ref{lem:ideal} gives $e(a_{(j)}v)=a_{(j)}e(v)\in\langle a\rangle_C$, so $e(\langle a\rangle_V)\subseteq\langle a\rangle_C$, and the other inclusions are clear,
since $e$ is the identity on $C$. (2) Let $I\subseteq C$ be a nonzero ideal and choose a nonzero parity-homogeneous $x\in I$. Since $V$ is simple, $\vac\in\langle x\rangle_V$, so
$\vac=\sum_ix_{(j_i)}v_i$ by Lemma \ref{lem:ideal}. Applying $e$ gives $\vac=\sum_ix_{(j_i)}e(v_i)\in I$.
\end{proof}

We use two kinds of projections. If a finite group $\Gamma$ acts on $V$ by automorphisms, the average $e=|\Gamma|^{-1}\sum_{g\in\Gamma}g$ is a
projection onto $C=V^\Gamma$ of this kind. If a simple Lie algebra $\fa$ acts on $V$ through currents at a level $\kappa$ with $\kappa+h^\vee_\fa>0$, and
the hypotheses of Lemma \ref{lem:invariants} below hold, then the projection onto the generalized zero eigenspace of the Sugawara operator
$S_0$ is a projection onto $C=V^{\fa[t]}=\Com(V^\kappa(\fa),V)$ of this kind: every $x\in C$ commutes with the $\fa$-currents, hence with $S_0$, so
$x_{(j)}$ preserves the generalized eigenspaces of $S_0$.

\subsection{Minimal $\cW$-algebras of type $D$}
Let $r\geq3$, $q=\frac r2$, and $\fg=\fso_{r+4}$, so $h^\vee=r+2$. The minimal nilpotent $f$ has $\fg^\natural=\fsl_2\oplus\fso_r$ \cite{KW04}. The
universal minimal $\cW$-algebra $\cW^k=\cW^k(\fso_{r+4},f_{\min})$ is freely generated by
\begin{itemize}
\item affine currents of $\fsl_2$ at level $K=k+q$ and of $\fso_r$ at level $N=k+2$;
\item $2r$ even primary fields $G$ of weight $\frac32$, transforming as $\C^2\otimes\C^r$;
\item a Virasoro field $L$ of central charge
\begin{equation}\label{eq:cmin}
c(k)=\frac{k(r+4)(r+3)}{2(k+r+2)}-6k+r-2 .
\end{equation}
\end{itemize}
The $\fsl_2$ form is normalized by long root length squared $2$. On $\fso_r$ we use $\frac12\mathrm{tr}_{\C^r}$, which has this normalization for
$r\geq4$. For $r=3$ it is twice the normalized $\fsl_2$ form, so the standard affine $\fsl_2$ level of that factor is $2N$. The third-order pole
of $G$ with $G$ is a
nonzero multiple of $p(k)=(k+2)(k+q)=NK$ times the product of the two forms. We write $\cW_k$ for the simple quotient. At $k=\ell$ we have
$K=s$ and $N=n$. For even $r$ we write $r=2q$ with $q\geq2$, so that $\fg=\fso_{2q+4}$ is of type $D$. Then, by \cite{AM}, $\cW_\ell$ is lisse,
and its affine subalgebra is $L_K(\fsl_2)\otimes L_N(\fso_{2q})$.

We use the following uniqueness theorem, which is the case of \cite[Theorem 3.1]{ACKL} relevant here:

\begin{thm}[\cite{ACKL}]\label{thm:ACKL}
Let $\cA$ be a vertex operator algebra strongly generated by the currents of $\fsl_2\oplus\fso_r$ at levels $K=k+q$ and $N=k+2$, by
$2r$ even affine-primary fields $G$ of weight $\frac32$ transforming as $\C^2\otimes\C^r$, and by a Virasoro field of central charge $c(k)$
for which the currents and the $G$ are primary. Assume that $p(k)\neq0$, that the pairing $G_{(2)}G$ is nondegenerate, and that the pairing
$u_{(3)}v$ on $\cA_2$ is nondegenerate. Then $\cA$ is a homomorphic image of $\cW^k$; if moreover $\cA$ is simple, then $\cA\cong\cW_k$.
\end{thm}

\subsection{Twisted modules and the trace identity}\label{subsec:twist}
In this subsection $r=2q$ is even.
Let $H$ be the coroot current of $\fsl_2\subseteq\fg^\natural$, so that $H_{(0)}$ acts by $2$ on the raising current $X$. Put $h=\frac12H$.
By Li's construction \cite{Li96}, every module $W$ of $\cW^k$ (or of a quotient of it) becomes an $e^{2\pi ih_{(0)}}$-twisted module
$W^{\mathrm{tw}}$, with fields $Y(\Delta(h,z)\,\cdot\,,z)$. A field $a$ of conformal weight $\Delta_a$ with $h_{(0)}a=c_aa$ and $h_{(j)}a=0$ for $j>0$ has twisted modes
$a^{\mathrm{tw}}_m=a_{m+c_a}$; the Cartan zero mode satisfies $H^{\mathrm{tw}}_0=H_0+K$. Moreover,
$$L^{\mathrm{tw}}_0=L_0+\tfrac12H_0+\tfrac K4 .$$
Since $h_{(0)}$ acts by $\pm\frac12$ on the fields $G$, and by integers on the currents, $e^{2\pi ih_{(0)}}$ is the Ramond automorphism,
which is $-1$ on the $G$ and $+1$ on the currents and $L$. We call
$$t=L_0+\tfrac12H_0$$
the \emph{twisted degree}. The twisted modes $a^{\mathrm{tw}}_m$ change $t$ by $-m$. The currents of $\fsl_2$ have twisted degrees $2$
($X$), $1$ ($H$) and $0$ ($Y$), the currents of $\fso_{2q}$ and $L$ have twisted degree $1$ and $2$, and the $G$ have twisted degrees $1$
and $2$. Since $\frac12H$ pairs integrally with the roots of $\fsl_2$, the twisted action of the affine subalgebra is again an untwisted
action, related to the original one by spectral flow.

Let $\Omega_A$ and $\Omega_D$ be the Casimirs of $\fsl_2$ and $\fso_{2q}$, normalized so that they act on an irreducible module of highest
weight $\lambda$ by $(\lambda,\lambda+2\rho)$, for the forms with long roots of squared length $2$. For $\fsl_2$ and highest weight $a\in\Z_{\geq0}$,
this is $C(a)=\frac{a(a+2)}2$. For $\fso_{2q}$ we use orthonormal coordinates $\varepsilon_1,\dots,\varepsilon_q$ and
$\rho_D=(q-1,q-2,\dots,1,0)$. (For $q=2$, $\Omega_D$ is the sum of the Casimirs of the two $\fsl_2$-factors.)

\begin{thm}[\cite{Jin}, Remarks 3.13 and 4.9]\label{thm:traceid}
Let $M$ be a nonzero finite-dimensional module for the Ramond twisted Zhu algebra of $\cW^k(\fso_{2q+4},f_{\min})$, $q\geq2$, on which
$L_0$ acts by the scalar $h$. Then
$$\frac{\tr_M\Omega_A}{\dim M}+\frac{q+2}{2q}\,\frac{\tr_M\Omega_D}{\dim M}=(k+2q+2)\,h+\frac{p(k)}4 .$$
\end{thm}

\begin{remark}\label{rem:traceid}
The zero-mode relation explains the form of the identity. The twisted vacuum and the level $-1$ realization give two specializations.
\begin{enumerate}
\item In the Ramond sector the $G$ have integral modes, and the commutator of zero modes is
$[G^u_0,G^v_0]=(G^u_{(0)}G^v)_0+\frac12(G^u_{(1)}G^v)_0-\frac18G^u_{(2)}G^v$. By the $\lambda$-bracket of \cite[Theorem 5.1]{KW04}, $G^u_{(0)}G^v$ is
$-2(k+h^\vee)\langle u,v\rangle L$ plus quadratics in the currents, plus $2(k+1)\partial J^{[[e,u],v]^\natural}$. Also $G^u_{(1)}G^v$ consists of
$4(k+1)J^{[[e,u],v]^\natural}$ plus further current terms, and $G^u_{(2)}G^v=4\langle u,v\rangle p(k)$. On the lowest weight space the two terms
proportional to $k+1$ cancel, because $(\partial J)_0=-J_0$. Taking the trace, which kills the commutator, gives an identity of the
stated shape. The coefficients of $\Omega_A$ and $\Omega_D$ come from averaging the quadratic current terms over $u,v$; in \cite{Jin} they
are $1$ and $\frac{q+2}{2q}$.
\item In a simple vacuum quotient with integrable $\widehat{\fsl}_2$ at level $K\in\Z_{\geq0}$, after Li twisting, the lowest twisted degree space is spanned by $Y_{(-1)}^j\vac$, $0\leq j\leq K$. It is the irreducible
$\fsl_2$-module of highest weight $K$, and $\fso_{2q}$ acts trivially, while $h=\frac K4$. The identity then reads
$C(K)=(k+2q+2)\frac K4+\frac{(k+2)(k+q)}4$, which holds identically in $k$.
\item At $k=-1$, $\cW_{-1}(\fso_{2q+4},f_{\min})\cong\big(L_{q-1}(\osp_{1|2})\otimes\cF(2q)\big)^{\Z_2}$ \cite{CFKLN}. Its Ramond modules include
$L_{q-1}(\osp_{1|2};j)\otimes\cF(2q)^{\mathrm{R}}$, for $0\leq j\leq q-1$. The lowest weight space is $V_j\otimes S$, where $V_j$ is the irreducible
$\osp_{1|2}$-module of $\fsl_2$-highest weight $j$ and $S$ is the spinor module of $\fso_{2q}$. Here $h=\frac{j(j+1)}{4q+2}+\frac q8$, the average
of $\Omega_A$ is $\frac{j(j+1)}2$, and $\Omega_D=\frac{q(2q-1)}4$. Substituting these values and $p(-1)=q-1$
in Theorem \ref{thm:traceid}, both sides reduce to
\[
\frac{j(j+1)}2+\frac{(q+2)(2q-1)}8 .
\]
\end{enumerate}
\end{remark}
\section{The affine vertex superalgebra $L_s(\osp_{n|2})$}\label{sec:osp}

In this section $r$ is even, so that $s$ is an integer. Throughout, $W=\C^{n|2}$ with its even symmetric and odd symplectic form, and $E=\C^{2s}$ with its symplectic form. Let $X$ be the
raising current of $\fsp_2\subseteq\osp_{n|2}$.

\begin{prop}\label{prop:ideal}
For $s\geq n\geq2$,
$$L_s(\osp_{n|2})=V^s(\osp_{n|2})/\langle X_{(-1)}^{s+1}\vac\rangle,\qquad A\big(L_s(\osp_{n|2})\big)=U(\osp_{n|2})/\langle X^{s+1}\rangle .$$
Here the first ideal is an ideal of the universal affine vertex algebra, while the second is the two-sided ideal of $U(\osp_{n|2})$ generated by $X^{s+1}$. In
particular, the weight spaces of $L_s(\osp_{n|2})$ of weight $\leq s$ agree with those of $V^s(\osp_{n|2})$.
\end{prop}

\begin{proof}
There is a homomorphism $V^{1-n/2}(\fsp_{2s})\otimes V^s(\osp_{n|2})\to\cS(ns)\otimes\cE(2s)$ \cite[(2.7)]{CLS}. By \cite[Corollary 2.1(2)]{CLS},
which applies since $s+2-\frac n2>0$, the image of $V^s(\osp_{n|2})$ is simple, and by \cite[Theorem 6.3]{LS1} it is the full commutant, so
\begin{equation}\label{eq:fft}
L_s(\osp_{n|2})\cong\Com\big(V^{1-n/2}(\fsp_{2s}),\cS(ns)\otimes\cE(2s)\big),
\end{equation}
where $\cS(ns)$ is the $\beta\gamma$-system on $\C^n\otimes\C^s$ and $\cE(2s)$ is the $bc$-system on $\C^{2s}$. By \cite[Theorem 3.1]{CLS},
$L_s(\osp_{n|2})$ is classically free, and the derivative-free part of that computation gives
$$R_{L_s(\osp_{n|2})}\cong\big(\Sym(E\otimes\C^n)\otimes\textstyle\bigwedge(E\otimes\C^2)\big)^{Sp(E)} .$$

\emph{The relation $X_{(-1)}^{s+1}\vac=0$.} In the free field realization, $X$ is a sum of $s$ pairwise commuting products of two
isotropic fermions, with no contractions between them. So its $(s+1)$-st normally ordered power vanishes.

\emph{The relations of the invariant ring.} By the first and second fundamental theorems of invariant theory for $Sp(E)$
\cite{We}, the invariant ring is generated by the quadratic pairings, which span $\bigwedge^2_{\mathrm{super}}W\cong\osp_{n|2}$. Its
relations are generated by the Pfaffian relations of degree $s+1$. To pass from the tensor form of the fundamental theorems to the super
setting, tensor the pairing map in tensor degree $j$ with $W^{\otimes j}$ and take coinvariants under the diagonal symmetric group,
which acts on the $W$-factors with Koszul signs. This is exact in characteristic zero. The tensor relation is alternation over $2s+2$
symplectic slots, which becomes super-alternation over the corresponding $W$-slots. So the space of generating relations is the image
of $\bigwedge^{2s+2}_{\mathrm{super}}W$.

\emph{This space is generated by one vector.} We have
$$\textstyle\bigwedge^{2s+2}_{\mathrm{super}}W=\bigoplus_{a=0}^n\bigwedge^a\C^n\otimes\Sym^{2s+2-a}\C^2 .$$
Let $p\in\C^2$ be an odd vector of highest weight. The $\fsl_2$-action generates the summand $a=0$ from $p^{2s+2}$. Suppose the summands
with fewer than $a$ exterior factors have been generated. Apply to an element with $a-1$ exterior factors and $2s+3-a$ copies of $p$
an odd element of $\osp_{n|2}$ that sends $p$ to a prescribed new exterior factor. The term with $a$ exterior factors has
coefficient $2s+3-a\neq0$, since the odd vectors commute in the super exterior power. The remaining terms have $a-2$ exterior
factors. By induction, together with the $\fso_n\oplus\fsl_2$-action, every summand is generated. The relation corresponding to
$p^{2s+2}$ is a nonzero multiple of the symbol $x^{s+1}$ of $X^{s+1}$.

\emph{Comparison.} Let $Q=V^s(\osp_{n|2})/\langle X^{s+1}_{(-1)}\vac\rangle$. By the first step $Q$ surjects onto $L_s(\osp_{n|2})$. The kernel of $\Sym(\fg)\twoheadrightarrow R_Q$, with $\fg=\osp_{n|2}$, is a Poisson ideal containing $x^{s+1}$. It therefore contains the ideal generated by its horizontal orbit $U(\fg)\cdot x^{s+1}$. By the preceding description, this is the full ideal of relations for $R_{L_s}$. Conversely the surjection $Q\to L_s$ gives $R_Q\twoheadrightarrow R_{L_s}$ on the same generators. Thus $R_Q\cong R_{L_s}$. The canonical surjections
$$\mathcal O\bigl(J_\infty(\operatorname{Spec}R_{L_s})\bigr)\cong\mathcal O\bigl(J_\infty(\operatorname{Spec}R_Q)\bigr)
 \longrightarrow\gr Q\longrightarrow\gr L_s(\osp_{n|2})$$
for Li's filtration compose to an isomorphism, by classical freeness. Hence both are isomorphisms. Since the filtration is finite in each
weight, $Q\cong L_s(\osp_{n|2})$.

\emph{Low weights and Zhu's algebra.} The vector $X_{(-1)}^{s+1}\vac$ is singular. For the mode $Y_{(1)}$ this is the usual $\fsl_2$
computation at level $s$; the $\fso_n$-currents commute with $X$; and an odd current, commuted past one copy of $X$, produces an odd vector
which commutes with $X$ and whose nonnegative modes kill $\vac$. So the ideal it generates lies in weights $\geq s+1$. The image of
$X_{(-1)}^{s+1}\vac$ in Zhu's algebra is $X^{s+1}$. To see that the image of the vertex ideal is generated by this class, use affine PBW:
the ideal is spanned by nonpositive current modes applied to the singular vector. For a current $x$ and a state $u$, the Zhu relations give
\[
[x_{(0)}u]=[x]*[u]-(-1)^{p(x)p(u)}[u]*[x],\qquad
[x_{(-1)}u]=[x]*[u]-[x_{(0)}u],
\]
and $[x_{(-m)}u]=-[x_{(-m+1)}u]$ for $m\geq2$, by the higher Zhu residue relations for a weight-one state.
Thus the image of each such descendant lies in the two-sided ideal generated by $X^{s+1}$. The reverse inclusion follows because the image
of a vertex ideal is an ideal in Zhu's algebra.
\end{proof}
\section{The relative cohomology: vanishing and simplicity}\label{sec:vanish}

\subsection{The relative complex}
In this section $n\geq2$. In Propositions \ref{prop:n2} and \ref{prop:heis} we allow every integer $r\geq3$. Elsewhere $r\geq4$ is even. Let $\cV=L_s(\osp_{n|2})\otimes\cF(nr)$. Here $\cF(nr)$ is generated by odd fields $\psi^{v,i}$, $v\in\C^n$, $i\in\C^r$, of weight $\frac12$, with
$\psi^{v,i}(z)\psi^{w,j}(w)\sim(v,w)(i,j)(z-w)^{-1}$. The diagonal $\fso_n$-currents of $\cV$ have level $-2(n-2)$ in the half-trace convention. So the relative
semi-infinite complex
$$C^\bullet(\cV)=\big(\cV\otimes\textstyle\bigwedge{}^{\frac\infty2+\bullet}\big)_{\mathrm{rel}}$$
with ghosts $b,c$ valued in $\fso_n$ (of weights $1$ and $0$), relative to $\fso_n$, is defined, and its cohomology is a vertex superalgebra
\cite{FGZ}. Concretely, $C^\bullet$ consists of the $\fso_n$-invariant vectors of $\cV\otimes\bigwedge(b_{-m},c_{-m}:m\geq1)$ that are
annihilated by $b_0$. Write $L^{\osp}$ and $L^{\cF}$ for the conformal vectors of the affine and fermion factors, and
$L^\cV=L^{\osp}+L^{\cF}$ for their sum. With $L^{\mathrm{gh}}$ the ghost conformal vector, the total conformal vector
$T=L^\cV+L^{\mathrm{gh}}$ is closed under the BRST differential $d$. We put
$$\cH=H^0(C^\bullet)=\Hrel{0}{\cV},\qquad \cB=\cH^{O_n/SO_n}=H^0\big(C^\bullet{}^{O_n}\big),$$
where $O_n$ acts on $\cV$ through $\osp_{n|2}$ and $\cF(nr)$. The second equality holds because $O_n/SO_n$ is finite and $SO_n$ is connected,
so relative cochains are $SO_n$-invariant.

\subsection{Exactness of invariants}

\begin{lemma}\label{lem:invariants}
Let $\fa$ be a simple Lie algebra and $\kappa+h^\vee_\fa>0$. On smooth $\widehat\fa$-modules of level $\kappa$ with a bounded-below grading,
finite-dimensional graded pieces, modes of degree $\deg a_{(j)}=-j$, and locally finite semisimple horizontal action, the functor $M\mapsto
M^{\fa[t]}$ is exact on grading-preserving maps.
\end{lemma}

\begin{proof}
The Sugawara operator $S_0$ acts locally finitely because it preserves the finite-dimensional graded pieces.
Since $\fa[t]$ lowers or preserves degree and the grading is bounded below, $U(\fa[t])m$ is finite-dimensional for each $m\in M$.
Together with horizontal semisimplicity this gives $M\in\mathrm{KL}_\kappa$ in the sense of \cite[\S2]{ACL}.
By \cite[Lemma~2.1]{ACL}, evaluation at the vacuum identifies
$\operatorname{Hom}_{\widehat\fa}(V^\kappa(\fa),M)$ with the generalized zero eigenspace of $S_0$.
The same evaluation identifies this Hom space with $M^{\fa[t]}$ by the universal property of $V^\kappa(\fa)$.
By the projectivity of $V^\kappa(\fa)$ in $\mathrm{KL}_\kappa$ \cite[Lemma~2.1]{ACL}, the functor $M\mapsto M^{\fa[t]}$ is exact.
\end{proof}

\subsection{Vanishing}

\begin{prop}\label{prop:n2}
Let $n=2$, let $r\geq3$ be arbitrary, and let $H^T$ be the diagonal $\fso_2$-current of $\cV=L_{r/2}(\osp_{2|2})\otimes\cF(2r)$, so that $H^T_{(1)}H^T=0$. Then
$\Hrel{j}{\cV}=0$ for $j\neq0$, and $u\mapsto[u\otimes|0\rangle_{\mathrm{gh}}]$ induces an isomorphism of vertex superalgebras
$$\Com(H^T,\cV)/\langle H^T\rangle\ \cong\ \Hrel{0}{\cV},$$
compatible with the action of $O_2$.
\end{prop}

\begin{proof}
Write $H^T=J^{\osp}+J^{\cF}$, the sum of the $\fso_2$-currents of the two factors. They are commuting Heisenberg fields of levels $\kappa$ and
$-\kappa$, with $\kappa\neq0$. Put $h=H^T$ and $e=\frac1{2\kappa}(J^{\osp}-J^{\cF})$, so that $h_{(1)}h=e_{(1)}e=0$ and $h_{(1)}e=1$. The zero modes
$J^{\osp}_{(0)}$ and $J^{\cF}_{(0)}$ act semisimply on $\cV$, and the positive modes act locally nilpotently. Hence
$$\cV\cong\bigoplus_{\alpha,\beta}\cF_{\alpha,\beta}\otimes\Omega_{\alpha,\beta},$$
where $\cF_{\alpha,\beta}$ is the Fock module of the rank-two Heisenberg algebra of $h,e$ on which $h_{(0)}=\alpha$ and $e_{(0)}=\beta$, and
$\Omega_{\alpha,\beta}$ is the space of vectors of these charges annihilated by the positive modes of $h$ and $e$. This is the standard structure
theorem for restricted Heisenberg modules with nondegenerate form, semisimple zero modes, and locally nilpotent positive modes \cite[Theorem 1.7.3]{FLM}.

The relative complex is the subspace of $\cV\otimes\bigwedge(b_{-m},c_{-m}:m\geq1)$ with $h_{(0)}=0$, and its differential is
$d=\sum_{m\neq0}c_{-m}h_m$ in conformal mode notation. As a module for $J^{\osp},J^{\cF}$, the Fock factor $\cF_{\alpha,\beta}$ is the tensor product
of two rank-one Fock modules at levels $\kappa$ and $-\kappa$, with charges $\alpha/2+\kappa\beta$ and $\alpha/2-\kappa\beta$, respectively.
The differential uses their sum $h$ and acts only on the Fock and ghost factors. By \cite[Proposition~6.1]{CGNS}, the relative cohomology of these
Fock factors is zero unless the charges sum to zero and the cohomological degree is zero. Thus $\Hrel{j}{\cV}=0$ for $j\neq0$, and
$\Hrel{0}{\cV}\cong\bigoplus_\beta\Omega_{0,\beta}$, with each $\omega\in\Omega_{0,\beta}$ represented by
$(|0,\beta\rangle\otimes\omega)\otimes|0\rangle_{\mathrm{gh}}$.

Since $[h_m,e_{-j}]=m\delta_{m,j}$ and $[h_m,h_{-j}]=0$ for $m,j\geq1$, the commutant is
$$\Com(H^T,\cV)=\bigoplus_\beta\C[h_{-1},h_{-2},\dots]|0,\beta\rangle\otimes\Omega_{0,\beta}.$$
The ideal $\langle H^T\rangle$ is spanned by the vectors $h_{(-m)}u$ with $m\geq1$ and $u\in\Com(H^T,\cV)$, by Lemma~\ref{lem:ideal} and
centrality of $h$ in the commutant. Inserting the ghost vacuum gives a homomorphism to the relative cocycles in degree zero, and hence a homomorphism
$u\mapsto[u\otimes|0\rangle_{\mathrm{gh}}]$ to $\Hrel{0}{\cV}$. It kills $\langle H^T\rangle$ since
$h\otimes|0\rangle_{\mathrm{gh}}=d(\vac\otimes b_{-1}|0\rangle_{\mathrm{gh}})$. The quotient is represented by the Fock highest-weight vectors in
the displayed decomposition, and their images give the identification of $\Hrel{0}{\cV}$ with $\bigoplus_\beta\Omega_{0,\beta}$ above.
Thus the induced homomorphism is an isomorphism.

The diagonal $SO_2$ acts trivially on the relative complex, and a reflection negates $h,b,c$, leaving $d$ invariant. Since the ghost vacuum
is fixed by $O_2$, the induced isomorphism is $O_2$-equivariant.
\end{proof}

So for $n=2$, $\cH\cong\cC_0:=\Com(H^T,\cV)/\langle H^T\rangle$ and $\cB\cong\cC_0^{\Z_2}$. The parity of $r$ plays no role here. The following
lemma shows that $\cC_0$ is simple; it is proved by a direct analysis of the Fock decomposition.

\subsection{Cosets by degenerate Heisenberg fields}

\begin{lemma}\label{lem:simplicity}
Let $V$ be a simple vertex operator superalgebra, graded by $\frac12\Z_{\geq0}$, with $V_0=\C\mathbf 1$ and $L_1V_1=0$. Let
$h,e\in V_1$ be even primary fields satisfying
$$h_{(1)}h=0,\qquad h_{(1)}e=1,\qquad h_{(0)}e=0=e_{(0)}e,$$
and assume that $h_{(0)}$ and $e_{(0)}$ act semisimply on $V$. Let $A=\Com(h,V)$ and let $\langle h\rangle\subseteq A$ be the
ideal generated by $h$ in $A$. Then $A/\langle h\rangle$ is simple, and $\langle h\rangle$ is the unique maximal graded ideal of $A$ for the ambient grading.
\end{lemma}

\begin{proof}
\emph{Step 1: Fock space decomposition.} The span $\fh=\C h\oplus\C e$ generates a Heisenberg vertex algebra, and its form
$(h,h)=0$, $(h,e)=1$, $(e,e)=\epsilon:=e_{(1)}e$ is nondegenerate. Since the positive modes of $h,e$ lower the weight and the
zero modes are semisimple, $V$ decomposes as
\begin{equation}\label{eq:Fockdecomp}
V=\bigoplus_{\mu\in\fh^*}F_\mu\otimes\Omega_\mu ,
\end{equation}
where $F_\mu$ is the Fock module of highest weight $\mu$ and $\Omega_\mu$ is the space of vectors $v$ with $h_{(n)}v=e_{(n)}v=0$
for $n\geq1$ and $h_{(0)}v=\mu(h)v$, $e_{(0)}v=\mu(e)v$ (see \cite[Theorem 1.7.3]{FLM}). Write $|\mu\rangle$ for the highest
weight vector of $F_\mu$, and $L^\fh$ for the Sugawara vector of $\fh$. Since $h$ and $e$ are primary of weight one, $L-L^\fh$
commutes with $\fh$, so $\Omega_\mu$ is graded by $L_0-L^\fh_0$, and $L^\fh_0|\mu\rangle=\frac12(\mu,\mu)|\mu\rangle$.

\emph{Step 2: the coset and the ideal $\langle h\rangle$.} On $F_\mu$ the modes $h_{(n)}$, $n\geq1$, act as
$n\,\partial/\partial e_{(-n)}$, since $h_{(1)}e=1$ and $h_{(1)}h=0$. A vector of $F_\mu\otimes\Omega_\mu$ is therefore killed by
all $h_{(n)}$ with $n\geq0$ if and only if $\mu(h)=0$ and it is a polynomial in the $h_{(-n)}$ only. Identifying $\fh^*\cong\fh$
via the form, $\mu(h)=(\mu,h)=0$ means $\mu=th$ for some $t\in\C$. Hence
\begin{equation}\label{eq:Adecomp}
A=\bigoplus_{t}\C[h_{(-1)},h_{(-2)},\dots]\,|th\rangle\otimes\Omega_{th}.
\end{equation}
Let $I_0\subseteq A$ be the span of the summands with a positive number of factors $h_{(-n)}$. The modes of elements of $A$
commute with all $h_{(n)}$, so $I_0$ is an ideal; it contains $h$, and it is spanned by elements $h_{(-n)}a$ with $a\in A$,
which lie in $\langle h\rangle$ by skew-symmetry. Hence $\langle h\rangle=I_0$ and
$$\bar A:=A/\langle h\rangle\cong\bigoplus_t\Omega_{th},$$
the class of $|th\rangle\otimes\omega$ corresponding to $\omega$. Since $(th,th)=0$, the vector $|th\rangle\otimes\omega$ has the same
$L_0$-weight as $\omega$. In particular all weights of $\bar A$ are $\geq0$, and its weight-$0$ space is $\C\mathbf 1\subseteq\Omega_0$,
because $V_0=\C\mathbf1$ has $\fh$-weight $0$.

\emph{Step 3. The induced conformal vector.} Replacing $e$ by $e-\frac{\epsilon}{2}h$ makes $e$ isotropic and leaves $A$ and $I_0$ unchanged. In
this basis $L^\fh=\no{he}$ and $L'=L-L^\fh$ belongs to $A$. For $a\in A$ and $m\geq0$ the normal product formula gives
\[
(L^\fh)_{(m)}a=\sum_{j\geq0}h_{(-1-j)}e_{(m+j)}a\in I_0 .
\]
Indeed the nonnegative $e$-modes preserve $A$. Thus the coset Virasoro vector $L'$ induces translation and the ambient grading on $\bar A$. Its $L_1$ action also agrees there with that induced by the ambient $L_1$.

\emph{Step 4. The invariant form and simplicity.} By \cite{Li94,FHL}, $V$ has a nondegenerate invariant bilinear form. The adjoint of a mode
$h_{(n)}$ or $e_{(n)}$ is the negative of the opposite mode. Hence $I_0$ is orthogonal to $A$. A simultaneous Heisenberg highest vector of charge
$th$ pairs only with the opposite-charge sector, and is orthogonal to every vector containing a creation oscillator there. Nondegeneracy on $V$
therefore gives a nondegenerate pairing of the oscillator-free spaces at $th$ and $-th$, weight by weight. By \eqref{eq:Adecomp} the radical on
$A$ is exactly $I_0$. The descended form on $\bar A$ is invariant for $L'$: the grading and $L_1$ in the adjoint-field identity agree modulo
$I_0$ with those for $L$, by Step 3.

Every proper ideal of $\bar A$ is graded by the internal conformal operator and has zero weight-zero part. Its orthogonal complement thus
contains the vacuum and is stable under all modes by invariance. The complement is the entire algebra, so nondegeneracy forces the ideal to
vanish. Finally a proper graded ideal of $A$ has zero weight-zero part, and so does its image in $\bar A$. Simplicity forces this image to
vanish. This proves the asserted graded maximality.
\end{proof}

\begin{remark}
The simplicity conclusion can fail for a vertex algebra whose grading is unbounded below. For example, let $V=V_L$ be the lattice vertex
algebra of the hyperbolic lattice $L=\Z\alpha\oplus\Z\beta$ with $(\alpha,\alpha)=(\beta,\beta)=0$ and $(\alpha,\beta)=1$, and
let $h=\alpha$, $e=\beta$. Then $\Com(h,V_L)/\langle h\rangle$ is spanned by the classes of $e^{t\alpha}$, $t\in\Z$, with vanishing nonnegative
products and multiplication $e^{s\alpha}_{(-1)}e^{t\alpha}=e^{(s+t)\alpha}$ after choosing the standard isotropic lattice basis,
and is isomorphic to the commutative algebra $\C[x,x^{-1}]$, which is not simple. Here $V_L$ is not graded by
$\frac12\Z_{\geq0}$.
\end{remark}

\begin{prop}\label{prop:heis}
Let $n=2$ and $r\geq3$. Then $\langle H^T\rangle$ is the unique maximal graded ideal of $\Com(H^T,\cV)$, and $\cH\cong\Com(H^T,\cV)/\langle H^T\rangle$ and
$\cB=\cH^{\Z_2}$ are simple.
\end{prop}

\begin{proof}
$\cV$ is simple, $\cV_0=\C\vac$, and $L^\cV_1\cV_1=0$, since the weight-one space is spanned by currents and fermion bilinears, all of which are
primary. Apply Lemma \ref{lem:simplicity} with $h=H^T$ and $e$ as in the proof of Proposition \ref{prop:n2}; the zero modes of the two
$\fso_2$-currents act semisimply. So $\cH$ is simple, by Proposition \ref{prop:n2}. The orbifold $\cB$ is simple by Lemma
\ref{lem:projsimple}, applied to the averaging projection.
\end{proof}

\begin{prop}\label{prop:vanish}
For $n\geq3$, $\Hrel{j}{\cV}=0$ for $j\neq0$.
\end{prop}

\begin{proof}
We use \cite[\S5]{ADS} with $G=SO_n$, $W_0=\mathrm{Mat}_{n\times s}=\C^n\otimes\C^s$ and $W_1=(\C^n)^{\oplus r/2}$. An invariant polarization of
$\C^r$ identifies $\cF(nr)$ with the $bc$-system $\cE(nr/2)$ on $W_1$, so the matter algebra $\cS(ns)\otimes\cF(nr)$ is the algebra
$\mathcal D^{\mathrm{ch}}_{\wedge F}(W_0)$ of \cite{ADS}. The standing assumption (5.3) of \cite{ADS} consists of two conditions, which we check separately. The \emph{level condition}: the
$\fso_n$-level of the matter algebra is $(-s+\frac r2)\tr_{\C^n}=-(n-2)\tr_{\C^n}$, which is minus the Killing form, so that the total level with the
ghosts is zero. The \emph{trace condition}: the characters $x\mapsto\tr_{W_0}(x)$ and $x\mapsto\tr_{W_1}(x)$ vanish on $\fso_n$, because $\fso_n$ is
semisimple. Let $Z\subseteq W_0$ be the
locus where the first $n$ columns are linearly dependent, and $U=W_0\setminus Z$. Then $SO_n$ acts freely on $U$. Every orbit in $U$ is closed in
$W_0$: if the first $n$ columns form the invertible matrix $A$ and the others form $E'$, the invariants $A^{\mathsf T}A$, $\det A$ and
$A^{\mathsf T}E'$ are constant on the closure of the orbit; equality of $\det A$ keeps the closure inside $U$, and the other invariants then
determine the point up to the unique element of $SO_n$ relating the two first blocks. So hypotheses (A1) and (A2) of
\cite[Theorem 5.4]{ADS} hold. By that theorem, the relative cohomology
$$\widetilde\cH=\Hrel{\bullet}{\cS(ns)\otimes\cF(nr)}$$
vanishes in nonzero degrees, and $\widetilde\cH$ is a simple vertex superalgebra.

Tensor this complex with the spectator $\cE(2s)$. The diagonal $\fsp_{2s}$-currents on $\cS(ns)\otimes\cE(2s)$ commute with the differential;
their level $\kappa=1-\frac n2$ has $\kappa+h^\vee_{\fsp_{2s}}=1-\frac n2+s+1=\frac{d_*}2>0$, where $d_*=r+\ell+2$. Grade the free fields so that
all creation
operators of $\cS$ and $\cE$ have degree $\geq\frac12$, and the ghosts by their weight. Then the graded pieces are finite-dimensional and the
horizontal $\fsp_{2s}$-action is locally finite and semisimple. By Lemma \ref{lem:invariants}, taking $\fsp_{2s}[t]$-invariants commutes with
cohomology. The invariant subcomplex is the relative complex of $\Com\big(V^{1-n/2}(\fsp_{2s}),\cS(ns)\otimes\cE(2s)\big)\otimes\cF(nr)=\cV$, by the
proof of Proposition \ref{prop:ideal}.
\end{proof}

\begin{prop}\label{prop:simple}
For every even $r\geq4$ and every $n\geq2$, $\cH$ and $\cH^{\Z_2}$ are simple vertex superalgebras.
\end{prop}

\begin{proof}
For $n=2$ this is Proposition \ref{prop:heis}. Let $n\geq3$. By the proof of Proposition \ref{prop:vanish}, $\widetilde\cH\otimes\cE(2s)$ is simple, being a
tensor product of simple vertex superalgebras of countable dimension (the proof of \cite[Proposition 4.7.2]{FHL} applies verbatim in the super
case). The $\fsp_{2s}$-currents act on it at level $1-\frac n2$, with $1-\frac n2+h^\vee_{\fsp_{2s}}>0$, and its $\fsp_{2s}[t]$-invariants are $\cH$.
These invariants are the commutant of the $\fsp_{2s}$-currents, and the projection onto the generalized zero eigenspace of the Sugawara operator
is a projection as in Lemma \ref{lem:projsimple}. Hence $\cH$ is simple, and $\cB=\cH^{\Z_2}$ is simple by the same lemma with the averaging
projection.
\end{proof}

Section \ref{sec:BD} gives a second simplicity argument for $\cB=\cH^{\Z_2}$ using twisted degree zero. Its identification of the generating subalgebra uses the low-weight calculation of Proposition \ref{prop:lowweights}, which for $n\geq3$ uses the vanishing theorem of \cite{ADS}.
\section{The subalgebra $\cD$}\label{sec:embedding}

In Sections \ref{sec:embedding}--\ref{sec:modules}, $r\geq4$ is even. Let $V=\C^n$, $R=\C^r$ and $U=\C^2$, with their invariant forms, and put $\alpha=\dim\bigwedge^2R$ and $\beta=\dim\Sym^2R$. The odd currents of
$\osp_{n|2}$ are $\Psi^{v,u}$, $v\in V$, $u\in U$. Put
$$G^{u,i}=\sum_v\no{\Psi^{v,u}\psi^{v,i}},$$
the sum over an orthonormal basis of $V$. We write $J$ collectively for the $\fsl_2$-currents of $L_s(\osp_{n|2})$ and the
$\fso_r$-currents of $\cF(nr)$, or for their cohomology classes when working in $\cB$.

\subsection{Low weights}

\begin{prop}\label{prop:lowweights}
\begin{enumerate}
\item $\cB_{1/2}=0$, $\cB_1$ is spanned by the currents of $\fsl_2$ and of $\fso_r$, and $\cB_{3/2}$ is spanned by the $2r$ classes $G^{u,i}$.
\item $\dim\cB_2=(3+\alpha)+\binom{4+\alpha}2+1$, and $\cB_2$ is spanned by the weight-two states of the affine subalgebra together with $T$.
\end{enumerate}
\end{prop}

\begin{proof}
The currents and the $G$ have regular OPE with the diagonal $\fso_n$-currents: the simple pole cancels on each contracted index, and a
double pole would pair an even and an odd vector. They are $O_n$-invariant, so they define classes in $\cB$.

By Propositions \ref{prop:n2} and \ref{prop:vanish} and exactness of invariants of the finite group $O_n/SO_n$, $\dim\cB_w$ is the $O_n$-invariant Euler
characteristic of $C^\bullet_w$, with signs given by ghost number. By Proposition \ref{prop:ideal}, $L_s(\osp_{n|2})$ agrees with
$V^s(\osp_{n|2})$ in weights $\leq2$. The creation operators are: in $L_s(\osp_{n|2})$, even copies of $\bigwedge^2V\oplus\C^3$ and odd copies of
$V\otimes U$ in each integral weight $\geq1$; fermions, odd copies of $V\otimes R$ in each weight $\frac12,\frac32,\dots$; and ghosts, two odd
copies of $\bigwedge^2V$ in each weight $\geq1$, of ghost numbers $\pm1$. Odd tensor powers of $V$ have no $O_n$-invariants.
\begin{itemize}
\item Weight $1$: $3$ from $\C^3$ and $\alpha$ from the fermion bilinears $\bigwedge^2(V\otimes R)\supseteq\Sym^2V\otimes\bigwedge^2R$.
\item Weight $\frac32$: the contractions $V\otimes U\otimes V\otimes R\to U\otimes R$.
\item Weight $2$, integral modes only: $3$ derivatives, $6$ from $\Sym^2\C^3$, $1$ each from $\Sym^2\bigwedge^2V$, $\bigwedge^2(V\otimes U)$ and the
pair $b_{-1}c_{-1}$, and $-2$ from a ghost times an $\fso_n$-current. (No other $O_n$-invariants occur. In particular $\bigwedge^2(\bigwedge^2V)$ has
none: it is zero for $n=2$, and for $n=4$ the invariant bilinear forms on the simple factors of $\fso_4$ are symmetric.) Total $10$.
\item Weight $2$, one weight-one creation operator and two fermions: $3\alpha$ from $\C^3$, $\beta$ from $\bigwedge^2V\otimes\Sym^2R\subseteq\bigwedge^2(V\otimes R)$
paired with an $\fso_n$-current, and $-2\beta$ from the two ghosts. Total $3\alpha-\beta$.
\item Weight $2$, fermions only: $r^2=\alpha+\beta$ from $\psi_{-3/2}\psi_{-1/2}$, and $\dim\Sym^2(\bigwedge^2R)$ from four fermions of weight
$\frac12$. Indeed $\bigwedge^4(V\otimes R)=\bigoplus_{\lambda\vdash4}S_\lambda V\otimes S_{\lambda'}R$, and $S_\lambda V$ has an $O_n$-invariant (of
multiplicity one) exactly for $\lambda=(4),(2,2)$. For $n\geq3$ this is classical. For $n=2$ one checks directly that
$S_{(3,1)}\C^2=\det\otimes\Sym^2\C^2$ has no $O_2$-invariants, while $\Sym^4\C^2$ and $S_{(2,2)}\C^2=\det^2$ have one each. The corresponding $S_{\lambda'}R$ are $\bigwedge^4R$ and $S_{(2,2)}R$,
whose sum is $\Sym^2(\bigwedge^2R)$.
\end{itemize}
So $\dim\cB_2=10+4\alpha+\binom{\alpha+1}2=(3+\alpha)+\binom{4+\alpha}2+1$. The affine currents generate a copy of $L_s(\fsl_2)\otimes L_n(\fso_r)$, since
$X_{(-1)}^{s+1}\vac=0$ in $L_s(\osp_{n|2})$ and the highest-root powers of $\fso_r$ vanish in $\cF(nr)$. This copy is simple, so it injects. As
$s,n\geq2$, it has no singular vectors in weight $2$, and its weight-two space has dimension $(3+\alpha)+\binom{4+\alpha}2$. Let $T^{\mathrm{sug}}$ be the sum of the Sugawara
vectors of $L_s(\fsl_2)$ and $L_n(\fso_r)$. Then $T-T^{\mathrm{sug}}$ commutes with the currents, so its mode $(T-T^{\mathrm{sug}})_{(3)}$ kills the affine weight-two states. It does not kill
$T-T^{\mathrm{sug}}$ itself. Indeed, subtracting the central charges of the two affine factors gives
\[
\begin{aligned}
c(T-T^{\mathrm{sug}})
 &= c(\ell)-\frac{3s}{s+2}-\frac{nr(r-1)}{2(n+r-2)}\\
 &=-\frac{(\ell+2)(2\ell+r)(2\ell+r+1)(3\ell+2r+4)}{(\ell+r)(\ell+r+2)(2\ell+r+4)}\ne0 ,
\end{aligned}
\]
where $c(T)=c(\ell)$ by Lemma \ref{lem:cB} below.
Hence $T$ is independent of the affine weight-two states, and the dimension count gives (2).
\end{proof}

\begin{lemma}\label{lem:cB}
The central charge of $T$ is
$$c_\cB=\frac{s(n-2)(n-3)}{2(s+\frac{4-n}2)}+\frac{nr}2-n(n-1)=c(\ell),$$
the central charge \eqref{eq:cmin} of $\cW^\ell(\fso_{r+4},f_{\min})$.
\end{lemma}

\begin{proof}
The three terms are the Sugawara central charge of $L_s(\osp_{n|2})$ (superdimension $\frac{(n-2)(n-3)}2$, dual Coxeter number $\frac{4-n}2$ in
this normalization), the fermions, and the ghosts. Substituting $n=\ell+2$ and $s=\ell+r/2$ gives
\[
\begin{aligned}
c_\cB
 &=\frac{(2\ell+r)\ell(\ell-1)}{2(\ell+r+2)}
       +(\ell+2)\Big(\frac r2-\ell-1\Big)\\
 &=\frac{\ell(r+4)(r+3)}{2(\ell+r+2)}-6\ell+r-2=c(\ell)
\end{aligned}
\]
by \eqref{eq:cmin}.
\end{proof}

\subsection{$\cD$ is a quotient of $\cW^\ell$}

Let $\cD$ be the vertex subalgebra of $\cB$ generated by the classes of $J$, $G$ and $T$.

\begin{prop}\label{prop:Dquotient}
The fields $J$, $G$ and $T$ strongly generate $\cD$, and, after a common nonzero rescaling of the $G$, there is a surjective homomorphism
$\cW^\ell(\fso_{r+4},f_{\min})\to\cD$ of vertex operator algebras. The affine subalgebra of $\cD$ is $L_s(\fsl_2)\otimes L_n(\fso_r)$.
\end{prop}

\begin{proof}
The currents $J$ are primary of weight one for the matter conformal vector. Each $G$ is a sum of tensor products of a primary
affine current and a primary fermion, hence is primary of weight $\frac32$. The ghost Virasoro field has regular OPE with these matter fields,
so the same primary identities hold for their classes with respect to $T$. The currents act on the $G$ by the simple pole action on $U\otimes R$. For an orthonormal basis $v_1,\ldots,v_n$ of $V$, the double contraction gives
\[
 G^{u,i}_{(2)}G^{u',j}=-(i,j)\sum_{p=1}^n \Psi^{v_p,u}_{(1)}\Psi^{v_p,u'} .
\]
The minus sign comes from moving the first fermion past the second odd affine current. At level $s$ the affine pairing on $V\otimes U$ is a nonzero multiple of the product of the orthogonal and symplectic forms. The displayed pairing remains nondegenerate in $\cB$, since the weight-zero relative complex consists of the vacuum in ghost number zero. So the $2r$ classes $G$ are
linearly independent and $G_{(2)}G$ is nondegenerate. The remaining singular products are $G_{(1)}G\in\cB_1$ and $G_{(0)}G\in\cB_2$. By
Proposition \ref{prop:lowweights}, these lie in the span of the currents, respectively of the affine weight-two states and $T$. So all
singular OPEs among $J$, $G$, $T$ close, and $\cD$ is strongly generated by these fields. The levels are $s=\ell+\frac r2=K$ and $n=\ell+2=N$,
the central charge is $c(\ell)$ by Lemma \ref{lem:cB}, and $p(\ell)=(\ell+2)(\ell+\frac r2)\neq0$.
On the affine weight-two states the pairing $u_{(3)}v$ is nondegenerate by the nondegenerate invariant form of the simple affine subalgebra.
By Proposition \ref{prop:lowweights}, the remaining weight-two direction is $T-T^{\mathrm{sug}}$. It is orthogonal to the affine states and
has nonzero self-pairing by the central charge computed there. Thus Theorem \ref{thm:ACKL} gives the surjection $\cW^\ell\to\cD$.
The assertion about the affine subalgebra was also shown in the proof of Proposition \ref{prop:lowweights}.
\end{proof}
\section{The equality $\cB=\cD$}\label{sec:BD}

\subsection{The twisted degree on the relative complex}
The automorphism $e^{2\pi i\cdot\frac12H_{(0)}}$ and the twisted degree $t=T_0+\frac12H_0$ of \S\ref{subsec:twist} make sense on $C^\bullet$, $\cB$ and
$\cD$, since $H\in\cD$. Write $C^\bullet[t]$ and $\cB[t]$ for the twisted degree $t$ parts. The $\fso_r$-weights are taken with respect to an
isotropic basis $e_{\pm1},\dots,e_{\pm q}$ of $R=\C^r$, $q=\frac r2$, so that $\psi^{v,e_{\pm i}}$ has weight $\pm\varepsilon_i$.
For a weight $\lambda=\sum_{i=1}^q\lambda_i\varepsilon_i$, set
\[
\|\lambda\|_\infty=\max_{1\leq i\leq q}|\lambda_i|,
\qquad
\|\lambda\|_1=\sum_{i=1}^q|\lambda_i|,
\qquad
\|\lambda\|^2=(\lambda,\lambda)=\sum_{i=1}^q\lambda_i^2.
\]
\begin{lemma}\label{lem:degree}
Let $C=C^\bullet{}^{O_n}$.
\begin{enumerate}
\item $C[t]=0$ unless $t\in\Z_{\geq0}$, and $\dim C[t]<\infty$ for all $t$.
\item $C[0]$ is spanned by the vectors $Y_{(-1)}^j\vac$, $0\leq j\leq s$, where $Y$ is the lowering current of $\fsl_2$.
\item Every $\fso_r$-weight $\lambda$ occurring in $C[t]$ satisfies $\|\lambda\|_\infty\leq t$ and $\|\lambda\|_1\leq2t$.
\end{enumerate}
The same holds for $\cB$, which is a subquotient of $C$. In particular $\cB[0]\subseteq\cD$.
\end{lemma}

\begin{proof}
The twisted degree of a creation operator $a_{(-1-p)}$, $p\geq0$, of a field of weight $\Delta_a$ and $\frac12H_{(0)}$-eigenvalue $c_a$ is
$\Delta_a+p+c_a$. The values are:
\begin{itemize}
\item $\fsl_2$-currents: $Y$: $p$; $H$: $1+p$; $X$: $2+p$;
\item $\fso_n$-currents of $\osp_{n|2}$ and ghosts $b_{-1-p}$, $c_{-1-p}$: $1+p$;
\item odd currents $\Psi^{v,u}$: $\frac12+p$ or $\frac32+p$, according to the weight $\mp\frac12$ of $u$;
\item fermions $\psi^{v,i}$: $\frac12+p$.
\end{itemize}
$L_s(\osp_{n|2})\otimes\cF(nr)\otimes\bigwedge(b,c)$ is spanned by ordered monomials in these operators applied to $\vac$; we order the operator
$Y_{(-1)}$ last. Since $Y_{(-1)}^{s+1}\vac=0$ in $L_s(\osp_{n|2})$ (by $\fsl_2$-symmetry from $X_{(-1)}^{s+1}\vac=0$), $Y_{(-1)}$ occurs at most
$s$ times. The element $-I_n\in O_n$ negates each odd affine current and each matter fermion, and fixes the other creation operators.
Thus an invariant is spanned by monomials containing an even number of the operators of half-integral degree, and its homogeneous degrees are integers.
The only operator of degree $0$ is $Y_{(-1)}$, and all others have degree $\geq\frac12$. This proves (1) and (2).

For (3), the twisted degree and the $\fso_r$-weight are gradings compatible with the PBW filtration of $V^s(\osp_{n|2})\otimes\cF(nr)\otimes
\bigwedge(b,c)$, which surjects $O_n$-equivariantly onto the space above. Since $O_n$ is reductive, it suffices to bound the weights of
$O_n$-invariants in the associated graded algebra, which is the supersymmetric algebra on the creation operators. By the first fundamental
theorem for $O_n$, the invariants are spanned by images of complete contractions of the $V$-indices. Here a fermion or an odd current has
one $V$-slot, an $\fso_n$-current or a ghost has two, and the $\fsl_2$-currents have none. Fix a nonzero term of a complete
contraction, of twisted degree $t$ and weight $\lambda$. Distribute the degree of each operator equally over its $V$-slots. Each slot then
carries at least $\frac12$, so each contracted pair of slots carries at least $1$.

Fix $i$ and suppose $\lambda_i>0$. There are at least $\lambda_i$ fermions of weight $+\varepsilon_i$. Consider a pair in which both slots
belong to such fermions. Their modes must differ, since $\sum_v\psi^{v,e_i}_{(m)}\psi^{v,e_i}_{(m)}=0$ in the supersymmetric algebra (the $\psi^{v,e_i}$
anticommute and the contraction is symmetric). So such a pair has degree $\geq\frac12+\frac32=2$. Every other pair containing a
$+\varepsilon_i$-fermion carries $\geq1$ and contains only one of them. Hence $t\geq\lambda_i$. The case $\lambda_i<0$ is the same, so
$\|\lambda\|_\infty\leq t$. Finally, each fermion has degree $\geq\frac12$ and changes $\|\lambda\|_1$ by at most $1$, so $\|\lambda\|_1\leq2t$.

The vectors $Y_{(-1)}^j\vac$ are cocycles whose classes are the descendants $Y_{(-1)}^j\vac$ of the vacuum in the affine subalgebra of $\cD$.
\end{proof}

\subsection{The key estimate}

\begin{prop}\label{prop:key}
Let $r=2q\geq4$ and $\ell\in\Z_{\geq0}$, and let $M'$ be a nonzero $\cW^\ell$-module whose action on the universal affine subalgebra
factors through $L_K(\fsl_2)\otimes L_N(\fso_{2q})$, where $K=\ell+q$ and $N=\ell+2$. Suppose $t=L_0+\frac12H_0$ grades $M'$ in nonnegative
integer degrees with finite-dimensional pieces and that every $\fso_{2q}$-weight $\lambda$ of $M'[d]$ satisfies
$\|\lambda\|_\infty\leq d$ and $\|\lambda\|_1\leq2d$. Then $M'[0]\neq0$.
\end{prop}

\begin{proof}
Let $t_0$ be the least degree with $M:=M'[t_0]\neq0$. Suppose $t_0>0$.

Twist $M'$ by Li's construction with $\frac12H$ (\S\ref{subsec:twist}). The twisted modes of positive index lower $t$, so they kill $M$.
Hence $M$ is a finite-dimensional module for the Ramond twisted Zhu algebra, on which $L^{\mathrm{tw}}_0$ acts by the scalar
$h=\frac K4+t_0$.

\emph{Bounds from integrability.} On the simple affine factors the twist gives an untwisted weak module action. By regularity of the simple
affine algebras at positive integral levels, $M'$ is a direct sum of integrable highest weight modules for each factor \cite{DLM}. The vectors killed by all positive modes are sums of
highest weight spaces. Therefore every $\fsl_2$-highest weight $a$ on $M$ satisfies $a\leq K$, and every dominant $\fso_{2q}$-weight $\lambda$
on $M$ satisfies $(\lambda,\theta)\leq N$, where $\theta=\varepsilon_1+\varepsilon_2$; for $q=2$ we use both $\varepsilon_1\pm\varepsilon_2$. In particular
$\tr_M\Omega_A\leq C(K)\dim M$.

\emph{Bounds from the twisted grading.} Every weight $\lambda$ of $M$ satisfies $\|\lambda\|_\infty\leq t_0$ and $\|\lambda\|_1\leq2t_0$. Let
$\lambda$ be the highest weight of an irreducible $\fso_{2q}$-constituent of $M$, and put $x_i=|\lambda_i|$, in decreasing order. Then
$x_1+x_2\leq N$, $x_1\leq t_0$ and $\sum x_i\leq2t_0$, so
\begin{align*}
\|\lambda\|^2&\leq x_1^2+x_2(2t_0-x_1)\leq t_0(x_1+x_2)\leq Nt_0,\\
2(\rho_D,\lambda)&\leq2(q-1)x_1+2(q-2)\textstyle\sum_{i\geq2}x_i\leq2x_1+4(q-2)t_0\leq(4q-6)t_0 .
\end{align*}
The second inequality in the first line is $(x_1-x_2)(x_1-t_0)\leq0$. So $\Omega_D\leq(N+4q-6)t_0$ on $M$.

\emph{The trace identity.} With $\gamma=\frac{q+2}{2q}$, Theorem \ref{thm:traceid} gives
$$C(K)+(N+2q)\,t_0=(\ell+2q+2)\Big(\frac K4+t_0\Big)+\frac{NK}4=\frac{\tr_M(\Omega_A+\gamma\Omega_D)}{\dim M}\leq C(K)+\gamma(N+4q-6)\,t_0.$$
The first equality uses $C(K)=(\ell+2q+2)\frac K4+\frac{NK}4$ and $N+2q=\ell+2q+2$.  Therefore
$$\Big(N+2q-\gamma(N+4q-6)\Big)t_0=\frac{(q-2)N-2q+12}{2q}\,t_0\leq0 .$$
Since $N\geq2$ and $q\geq2$, the coefficient is at least $\frac{2(q-2)-2q+12}{2q}=\frac4q>0$. So $t_0\leq0$, a contradiction.
\end{proof}

\subsection{The main theorem}

\begin{thm}\label{thm:main}
Let $r\geq4$ be even and $\ell\geq0$. Then $\Hrel{j}{\cV}=0$ for $j\neq0$, the vertex superalgebra $\cH=\Hrel{0}{\cV}$ is simple, its
$\Z_2$-orbifold $\cB=\cH^{O_n/SO_n}$ is simple and equals $\cD$, and
$$\cB\cong\cW_\ell(\fso_{r+4},f_{\min})$$
as vertex operator algebras.
\end{thm}

\begin{proof}
The vanishing is Proposition \ref{prop:n2} for $\ell=0$ and Proposition \ref{prop:vanish} for $\ell\geq1$.
By Proposition \ref{prop:Dquotient} and Lemma \ref{lem:degree}, every nonzero $\cD$-subquotient of $\cB$ satisfies the hypotheses of
Proposition \ref{prop:key}. If $\cB\neq\cD$, applying it to $\cB/\cD$ gives $(\cB/\cD)[0]\neq0$. Since $\cB[0]\subseteq\cD$ by
Lemma \ref{lem:degree}, we have $\cB=\cD$.

Let $\cI\subseteq\cB$ be a nonzero ideal. It is a $\cD$-submodule, so $\cI[0]\neq0$ by Proposition \ref{prop:key}. Now $\cI[0]\subseteq
\mathrm{span}\{Y^j_{(-1)}\vac:0\leq j\leq s\}$, and it is stable under the twisted zero modes $X_{(1)}$ and $Y_{(-1)}$ of $\fsl_2$, which preserve $t$.
These vectors span the irreducible $\fsl_2$-module of highest weight $s$, since $X_{(1)}Y^j_{(-1)}\vac=j(s-j+1)Y^{j-1}_{(-1)}\vac$. So $\vac\in\cI$, and $\cI=\cB$.

The simplicity of $\cH$ is Proposition \ref{prop:simple}. Thus $\cB=\cD$ is simple, and by Proposition \ref{prop:Dquotient} it is a simple quotient of $\cW^\ell(\fso_{r+4},f_{\min})$, namely
$\cW_\ell(\fso_{r+4},f_{\min})$. The conformal vectors agree by construction.
\end{proof}

\subsection{The maximal ideal of the universal minimal \texorpdfstring{\(W\)}{W}-algebra}

\begin{thm}\label{prop:powers}
Let $r=2q\geq4$ and $\ell\in\Z_{\geq0}$, and put $K=\ell+q$ and $N=\ell+2$.
Let $I_{\mathrm{aff}}$ be the maximal graded ideal of the universal affine subalgebra
$A=V^K(\fsl_2)\otimes V^N(\fso_r)$ in $\cW^\ell=\cW^\ell(\fso_{r+4},f_{\min})$. Then
\[
\ker\bigl(\cW^\ell\longrightarrow\cW_\ell\bigr)
=\langle I_{\mathrm{aff}}\rangle_{\cW^\ell}.
\]
Equivalently, the kernel is generated as a vertex algebra ideal by
\[
 (J^{e_A}_{(-1)})^{K+1}\vac,\qquad
 (J^{e_i}_{(-1)})^{N+1}\vac
 \quad\text{for each simple factor of $\fso_r$},
\]
where $e_A$ and $e_i$ are highest-root vectors of the distinguished $\fsl_2$ and the indicated simple factors of $\fso_r$, respectively.
For $r=4$, there are three simple $\fsl_2$ factors in $\fg^\natural$, each at level $\ell+2$, and all three powers have order $\ell+3$.
\end{thm}

\begin{proof}
The affine embedding follows from the PBW theorem and the current OPEs of the universal minimal $W$-algebra \cite{KW04}.
At a nonnegative integral level the maximal ideal of a universal affine vertex algebra for a simple Lie algebra is generated by the
highest-root current raised to the level plus one. Applied factor by factor, this gives the stated generators of $I_{\mathrm{aff}}$.
The image of $A$ in $\cW_\ell$ is $L_K(\fsl_2)\otimes L_N(\fso_r)$ by the lisse theorem and the integrability of its weight-one currents
\cite[Theorem 7.1 and the proof of Lemma 7.4]{AM}. Hence the quotient $Q=\cW^\ell/\langle I_{\mathrm{aff}}\rangle_{\cW^\ell}$ maps onto
$\cW_\ell$. In particular, $Q$ is nonzero and contains $A/I_{\mathrm{aff}}$.

In $Q$, the relation $Y_{(-1)}^{K+1}\vac=0$ follows by $\fsl_2$-symmetry from the relation on the raising current.
By the twisted degrees in \S\ref{subsec:twist}, $Y$ is the only strong generator of degree zero. In ordered PBW monomials we place
$Y_{(-1)}$ next to the vacuum, with exponent at most $K$. Each other creation mode contributes a positive integer to the twisted degree.
Thus $Q$ has nonnegative integral twisted degrees with finite-dimensional pieces, and its degree-zero part is spanned by
$Y_{(-1)}^j\vac$, $0\leq j\leq K$.
The generators with nonzero $\fso_r$-weight are currents and the fields $G$. Each has twisted degree at least one, and their weights
have $\ell^\infty$ norm at most one and $\ell^1$ norm at most two. By additivity on PBW monomials, every weight $\lambda$ in $Q[d]$
satisfies $\|\lambda\|_\infty\leq d$ and $\|\lambda\|_1\leq2d$.

Let $I$ be a nonzero ideal of $Q$. It inherits the twisted grading, the weight bounds, and the action of the simple affine factors, so Proposition \ref{prop:key}
gives $I[0]\neq0$. The degree-zero space of $Q$ is the irreducible module of highest weight $K$ for the twisted $\fsl_2$ zero modes.
Indeed, $X_{(1)}Y_{(-1)}^j\vac=j(K-j+1)Y_{(-1)}^{j-1}\vac$ for $1\leq j\leq K$. Since $I[0]$ is stable under these modes, it
contains $\vac$. Therefore $Q$ is simple, and the canonical map $Q\to\cW_\ell$ is an isomorphism.
\end{proof}

\begin{remark}\label{rem:embedding}
The translation construction of \cite[\S1.2]{ACF} gives a vertex algebra homomorphism
$\cW^{k+\ell}(\fg,f)\to\cW^k(\fg,f)\otimes L_\ell(\fg)$ for positive integral $\ell$. The translated grading on the affine factor uses the Urod
conformal vector. Composing with the quotient in the first factor gives a homomorphism $\varphi$ to $\cW_k(\fg,f)\otimes L_\ell(\fg)$. In our
case its image is simple.

In this remark, write $\fg^\sharp$ for the semisimple part of the current Lie algebra $\fg^\natural$.
Here $\fg^\sharp=\fg^\natural=\fsl_2\oplus\fso_r$, and $k^\sharp_\fa$ is the affine level of a simple direct summand $\fa$ in $\cW^k(\fg,f)$.
It is $k+r/2$ for the distinguished $\fsl_2$ and $k+2$ for each simple factor of $\fso_r$.
For such a summand, \cite[Remark~2.1]{CL} says
that if $k^\sharp_\fa$ is admissible for $\fa$ and if the simple quotient $L_{k^\sharp_\fa}(\fa)$ is a subalgebra of $\cW_{k}(\fg, f)$ then the
image of $\varphi$ restricted to $V^{(k+\ell)_\fa^\sharp}(\fa)$ is $L_{(k+\ell)_\fa^\sharp}(\fa)$. Thus Theorem \ref{prop:powers} immediately
implies that there is an embedding
\[
\cW_{\ell+k}(\fso_{r+4},f_{\min}) \hookrightarrow \cW_\ell(\fso_{r+4},f_{\min}) \otimes L_k(\fso_{r+4})^{\text{tw}}
\]
for all nonnegative integers $k,\ell$, where $L_k(\fso_{r+4})^{\mathrm{tw}}$ denotes the simple affine vertex algebra
equipped with the Urod conformal vector of the translation construction.
\end{remark}

\subsection{Equivariant vacuum characters}\label{subsec:vacuum-characters}

We use ordinary traces and give each compact group Haar measure of total mass one.
The following consequence of Lemma~\ref{lem:invariants} extracts the vacuum
multiplicity for the affine symplectic action in \eqref{eq:fft}.

\begin{lemma}\label{lem:affine-character-extraction}
Let $\fa$ be simple, let $K$ be its simply connected compact form, and let
$M$ satisfy the hypotheses of Lemma~\ref{lem:invariants} at level $\kappa$.
Suppose its grading operator $D$ has spectrum in $\frac12\Z$, and let $b$
be a grading-preserving automorphism commuting with the affine action. Then
\begin{equation}\label{eq:affine-character-extraction}
 \tr_{M^{\fa[t]}}(bq^D)=
 \int_K \tr_M(hbq^D)
 \prod_{m\geq1}\det_{\fa}(1-q^m\Ad h)\,dh .
\end{equation}
The identity holds coefficientwise.
\end{lemma}

\begin{proof}
Both sides are additive on $b$-equivariant short exact sequences, by
Lemma~\ref{lem:invariants} on the left and finite-dimensional trace
additivity on the right. Consider first the affine module induced from an
irreducible horizontal module $V_\lambda$ killed by $t\fa[t]$, with its
lowest space in degree zero. By PBW, the determinant product cancels the
character of the negative modes. Haar integration of the remaining
character gives $\delta_{\lambda,0}$. On relative degree $j$ the Sugawara
operator acts by $(\lambda,\lambda+2\rho)/(2(\kappa+h^\vee))+j$,
where the form is normalized by long roots of squared length two.
This is positive except when $\lambda=0$ and $j=0$. By the proof of
Lemma~\ref{lem:invariants}, its zero eigenspace is the space of
$\fa[t]$-invariants. Thus both sides agree on induced modules, also after
a grading shift and tensoring with a finite-dimensional multiplicity space
on which $b$ acts.

For a general nonzero $M$, let $I$ be the affine module induced from its
entire lowest graded piece. The canonical map $I\to M$ is $b$-equivariant
and is an isomorphism in lowest degree. Let $N$ and $Q$ be its kernel and
cokernel, respectively. Horizontal semisimplicity gives the preceding
calculation on $I$, with $b$ acting on the multiplicity spaces.
Write $\Delta(M)$ for the left-hand side of \eqref{eq:affine-character-extraction}
minus the right-hand side. By additivity and $\Delta(I)=0$,
\[
\Delta(M)=\Delta(Q)-\Delta(N).
\]
Both $N$ and $Q$ are supported in degrees strictly above the lowest degree
of $M$. For a fixed $d\in\frac12\Z$, the coefficient of $q^d$ vanishes
if the module has no degrees at or below $d$, since the determinant product
has only nonnegative powers of $q$. The displayed identity then proves
the vanishing of that coefficient by induction on the number of half-integer
degrees between the lowest degree and $d$.
\end{proof}

\begin{thm}\label{thm:vacuum-characters}
Let $r\geq4$ be even, $\ell\in\Z_{\geq0}$, $n=\ell+2$, and $s=\ell+r/2$.
Put $V=\C^n$, $U=\C^2$, and $R=\C^r$. For $g\in O(n)$ let $B(g)$ be the
multiset of eigenvalues on $V$, and let $u,u^{-1}$ be the eigenvalues
of $x\in SU(2)$ on $U$. Set
\[
 (a;q)_\infty=\prod_{j\geq0}(1-aq^j),\qquad
 \theta(a;q)=(a;q)_\infty(q/a;q)_\infty .
\]
Let $z_1,\ldots,z_s$ be standard torus coordinates for $Sp_{2s}$, and
let $\Delta_+$ be the positive roots of type $C_s$. Then the ordinary
equivariant affine vacuum character
$A_{n,s}(q;g,x)=\tr_{L_s(\osp_{n|2})}(gxq^{L_0})$ is
\begin{equation}\label{eq:osp-vacuum-theta}
\begin{aligned}
 A_{n,s}(q;g,x)
 &=\frac{(q;q)_\infty^s}{2^s s!}\operatorname{CT}_{z}
 \left[
 \prod_{\alpha\in\Delta_+}(1-z^{-\alpha})\theta(z^\alpha;q)
 \prod_{i=1}^s
 \frac{\displaystyle\prod_{\epsilon=\pm1}
             \theta(-q^{1/2}z_i u^\epsilon;q)}
      {\displaystyle\prod_{\beta\in B(g)}\theta(q^{1/2}z_i\beta;q)}
 \right].
\end{aligned}
\end{equation}
Here $\operatorname{CT}_{z}$ takes the constant term in all $s$ variables
after expansion in $q^{1/2}$. For $y\in SO(r)$, the normalized vacuum
character of $\cW=\cW_\ell(\fso_{r+4},f_{\min})$ is
\begin{equation}\label{eq:minimal-vacuum-integral}
\begin{aligned}
 \tr_{\cW}(xyq^{L_0-c(\ell)/24})
 &=q^{-c(\ell)/24}\int_{O(n)} A_{n,s}(q;g,x)\\[-2pt]
 &\quad{}\times\prod_{m\geq1}
 \det_{V\otimes R}\!\bigl(1+q^{m-1/2}(g\otimes y)\bigr)
 \det_{\wedge^2 V}\!\bigl(1-q^m\wedge^2 g\bigr)^2\,dg .
\end{aligned}
\end{equation}
In particular, $x=y=1$ gives the one-variable vacuum character.
\end{thm}

\begin{proof}
By \eqref{eq:fft} and \cite[Corollary~2.1(2)]{CLS}, the simple affine
algebra is the $\fsp_{2s}[t]$-invariant subspace of
$\cS(ns)\otimes\cE(2s)$. Give the basic free fields weight $1/2$.
The quadratic affine generators then have weight one, so the induced
grading on the subalgebra they generate agrees with its affine grading.
The symplectic level is $\kappa=1-n/2$, giving
$\kappa+h^\vee=s+2-n/2=(\ell+r+2)/2>0$. The free-field grading has
finite-dimensional pieces and the horizontal action integrates to the
compact symplectic group. Thus Lemma~\ref{lem:affine-character-extraction}
applies with $b=(g,x)$.

Write $E=\C^{2s}$ for the standard symplectic representation. In each
weight $m-1/2$, $m\geq1$, the even oscillators transform as $E\otimes V$
and the odd ones as $E\otimes U$. Their ordinary traces are inverse
determinants and plus-sign determinants, respectively. Pairing $z_i$ with
$z_i^{-1}$ and using inversion symmetry of $B(g)$ and $\{u,u^{-1}\}$
gives the theta quotient in \eqref{eq:osp-vacuum-theta}. The Cartan
part of the determinant in \eqref{eq:affine-character-extraction}
contributes $(q;q)_\infty^s$. For each positive root, its two root
spaces and the Weyl integration factor together contribute
\[
 (1-z^\alpha)(1-z^{-\alpha})
 \prod_{m\geq1}(1-q^m z^\alpha)(1-q^m z^{-\alpha})
 =(1-z^{-\alpha})\theta(z^\alpha;q).
\]
Dividing by the Weyl group order $2^s s!$ gives
\eqref{eq:osp-vacuum-theta}. The free-field embedding uses contraction
in $E$ and intertwines the full $O(n)$ acting on $V$, so the same
calculation computes the trace on the component $\det g=-1$.

Finally, apply Main Theorem~\ref{Mainthm:A} and the relative
Euler--Poincar\'e calculation of \cite[\S5.16]{ADS} to the vacuum
complex. In each weight its Euler trace computes the trace on degree-zero
cohomology. Taking the relative horizontal invariants and then averaging
over $O(n)/SO(n)$ amounts to averaging over $O(n)$. The matter fermions
in weight $m-1/2$ give the first determinant in
\eqref{eq:minimal-vacuum-integral}. The relative ghost creation modes
in weight $m\geq1$ give two copies of the self-dual module $\wedge^2 V$,
of ghost numbers $1$ and $-1$. Their alternating trace gives the squared
determinant. The only sign insertion here is the Euler sign for ghost
number. The conformal identification in Main Theorem~\ref{Mainthm:A}
gives the stated normalization.
\end{proof}

\section{Logarithmic modules}\label{sec:log}

Let $\fg=\osp_{n|2}$, $\fg_{\bar0}=\fso_n\oplus\fsl_2$, and $P=U(\fg)\otimes_{U(\fg_{\bar0})}\C$, with generator $e_0=1\otimes1$. As a
$\fg_{\bar0}$-module $P\cong\bigwedge(\fg_{\bar1})$, and $e_0$ is fixed by $O_n\times SL_2$.

\begin{lemma}\label{lem:cas}
Normalize the Casimir $\Omega$ of $\fg$ so that the Sugawara operator acts on lowest weight spaces of level-$s$ modules by
$\Omega/(2(s+h^\vee_\fg))=\Omega/d_*$. Then the minimal polynomial of $\Omega$ on $e_0$ is
$$\prod_{j=0}^n\big(x-j(j-n+1)\big).$$
It has the factor $x^2$ exactly once, coming from $j=0$ and $j=n-1$. Write it as $x^2g(x)$ and put $v=g(\Omega)e_0$ and $w=\Omega v$.
Then $w\neq0$, $\Omega w=0$, and $v,w$ are fixed by $O_n\times SL_2$.
\end{lemma}

\begin{proof}
In this basis calculation, and again in \eqref{eq:ospOPE}, $H$ denotes half the coroot used in \S\ref{subsec:twist}. Choose generators $H,X,Y$ of $\fsl_2$ with $[H,X]=X$, $[H,Y]=-Y$, $[X,Y]=2H$, odd generators $b_i,c_i$ ($1\leq i\leq n$), and
$J_{ij}=-J_{ji}\in\fso_n$, with
$$[H,b_i]=\tfrac12b_i,\quad[H,c_i]=-\tfrac12c_i,\quad[X,c_i]=-b_i,\quad[Y,b_i]=-c_i,$$
$$[b_i,b_j]=\tfrac12\delta_{ij}X,\qquad[c_i,c_j]=-\tfrac12\delta_{ij}Y,\qquad[b_i,c_j]=\tfrac12(\delta_{ij}H+J_{ij}),$$
where $J_{ij}$ sends the $i$-th basis vector of $\C^n$ to half the $j$-th, and the $j$-th to minus half the $i$-th. Then
$$\Omega=2H^2+XY+YX+2\sum_{i<j}J_{ij}^2+2\sum_{i=1}^n(c_ib_i-b_ic_i),$$
and $\Omega e_0=-4Se_0$ with $S=\sum_ib_ic_i$. For $I=(i_1<\dots<i_j)$ write $B_I=b_{i_1}\cdots b_{i_j}$, $C_I=c_{i_1}\cdots c_{i_j}$, and put
$e_j=\sum_{|I|=j}B_IC_Ie_0$, $e_{n+1}=0$. Moving $b_a$ in $B_IC_Ib_ac_ae_0$ to the left past $C_I$ gives:
\begin{itemize}
\item for $a\notin I$: the term without brackets is $(-1)^jB_{I\cup a}C_{I\cup a}e_0$, and each bracket $\frac12J_{ai}$, $i\in I$, contributes
$\frac14B_IC_Ie_0$ after the even operators kill $e_0$, for a total of $\frac j4B_IC_Ie_0$;
\item for $a=i_p\in I$: the term without brackets vanishes; the bracket $\frac12H$ contributes $-\frac{j-p+1}4B_IC_Ie_0$; the brackets
$\frac12J_{ai_q}$ cancel in pairs for $q<p$ and contribute $+\frac14B_IC_Ie_0$ for each $q>p$. The total is $-\frac14B_IC_Ie_0$.
\end{itemize}
Summing, $\sum_{|I|=j}B_IC_ISe_0=\frac{j(n-j-1)}4e_j+(-1)^j(j+1)e_{j+1}$. Since $\Omega$ is central,
$$\Omega e_j=j(j-n+1)e_j-4(-1)^j(j+1)e_{j+1}.$$
The $e_j$ are linearly independent by PBW, and the subdiagonal entries are nonzero, so $e_0$ is cyclic for $\Omega$ on $\mathrm{span}\{e_j\}$,
and its minimal polynomial is the characteristic polynomial of this bidiagonal matrix. The roots $j(j-n+1)$ vanish exactly for $j=0,n-1$,
since $n\geq2$. The remaining statements follow because $\Omega$ is central and $e_0$ is invariant.
\end{proof}

For $n=2$ the minimal polynomial specializes to $x^2(x-2)$.

\begin{prop}\label{prop:log}
There is a grading-restricted generalized $\cB$-module containing vectors $\bar v,\bar w$ of generalized weight $0$ with
$$T_0\bar v=d_*^{-1}\,\bar w\neq0,\qquad T_0\bar w=0,$$
and all of whose generalized weights are $\geq0$.
\end{prop}

\begin{proof}
The $\fsl_2$-weights of $P\cong\bigwedge(\C^n\otimes\C^2)$ are sums of distinct exterior generators of weights $\pm1$ for $2H$, with only $n$ of
each sign. So $X^{n+1}P=0$, and $X^{s+1}P=0$ since $s\geq n$. The $\fg$-submodule $P_0=\ker(\Omega^2|_P)$ contains $v$ and $w$. By Proposition
\ref{prop:ideal} it is a module for $A(L_s(\fg))$. 
Zhu induction for the integer-graded vertex superalgebra $L_s(\fg)$
\cite[Theorem~2.30, with $\Gamma=\Z$]{DSK} gives an $\N$-graded module $\widehat P_0$ generated by its degree-zero space, which is isomorphic to
$P_0$ as an $A(L_s(\fg))$-module. 
The construction is $O_n$-equivariant. By affine PBW, each degree $d$ is a quotient of $U(t^{-1}\fg[t^{-1}])_d\otimes P_0$ and is finite-dimensional. Let $D_{\mathrm{aff}}$ be the degree operator on $\widehat P_0$.
The operator $L^{\osp}_0-D_{\mathrm{aff}}$ commutes with all current modes and restricts to $\Omega/d_*$ on $P_0$.
Its square therefore vanishes on $\widehat P_0$, since $P_0$ generates that module.

Let $C^\bullet=C^\bullet_{\mathrm{rel}}(\widehat{\fso}_n,\fso_n;\widehat P_0\otimes\cF(nr))$ and let $D_{\mathrm{tot}}$ be its total degree operator.
The modes of the relative vacuum complex $C^\bullet(\cV)$ act on $C^\bullet$ because they preserve the relative conditions.
The BRST zero mode satisfies the supercommutator identity with these vertex operators, so the action descends to an $\cH$-module structure
on $H^0(C^\bullet)$. This action is $O_n$-equivariant, and $SO_n$ acts trivially on the relative complex. Thus
$\cM=H^0(C^\bullet)^{O_n/SO_n}$ is a $\cB$-module.

The fermion and ghost degree operators are their Virasoro zero modes, so on $C^\bullet$ we have
\[
T_0-D_{\mathrm{tot}}=(L^{\osp}_0-D_{\mathrm{aff}})\otimes\mathrm{id}.
\]
The BRST differential preserves total degree, and $T_0$ commutes with it since $T$ is BRST-closed. Hence $(T_0-D_{\mathrm{tot}})^2=0$ also on
$\cM$. The degree spaces of $C^\bullet$ are finite-dimensional and have degrees in $\frac12\Z_{\geq0}$, so $\cM$ is grading-restricted
with those degrees as its possible generalized weights.

All fermion and relative ghost creation operators have positive degree, so the degree-zero subcomplex is $P_0^{\fso_n}$ in ghost number $0$.
It follows that $\cM[0]=P_0^{O_n}$, and the classes $\bar v,\bar w$ of $v,w$ survive there. On this space $T_0$ acts by $\Omega/d_*$,
which gives $T_0\bar v=d_*^{-1}\bar w\ne0$ and $T_0\bar w=0$ by Lemma~\ref{lem:cas}.
%
\end{proof}

\begin{thm}\label{thm:nonrational}
For even $r\geq4$ and $\ell\geq0$, $\cW_\ell(\fso_{r+4},f_{\min})$ has a grading-restricted generalized module whose lowest weight space has
weight $0$ and carries a Jordan block of $L_0$ of size $2$. In particular $\cW_\ell(\fso_{r+4},f_{\min})$ is lisse and not rational, and its Zhu
algebra is not semisimple.
\end{thm}

\begin{proof}
By Theorem \ref{thm:main}, $\cB\cong\cW_\ell(\fso_{r+4},f_{\min})$ with the same conformal vector, so the module of Proposition \ref{prop:log} is a
$\cW_\ell$-module. The
lowest weight space is a module for Zhu's algebra on which $[\omega]$ acts nonsemisimply. Zhu's algebra is finite-dimensional because $\cW_\ell$
is lisse \cite{AM}. The class $[\omega]$ is central and acts nonsemisimply on the degree-zero space, so the Zhu algebra is not semisimple.
Rationality would imply semisimplicity of the Zhu algebra \cite{DLM}.
\end{proof}

\begin{remark}
Restricting to $P_0=\ker\Omega^2$ avoids the other eigenvalues $j(j-n+1)$ of $\Omega$, which may be negative.
\end{remark}

\begin{cor}\label{cor:logcosets}
Let $a\geq1$ and $r\geq3$ be integers.
\begin{enumerate}
\item The two full current commutants in Conjecture \ref{conj:full} and their indicated reflection orbifolds are $\Z_{\geq0}$-graded of CFT type, with zero weight-one space.
\item If $r\geq4$ is even, each orthogonal current commutant in \eqref{eq:intro-main-conj}, each full current commutant in Conjecture \ref{conj:full}, and each indicated reflection orbifold has a grading-restricted generalized module with an $L_0$-Jordan block of size two at weight zero. In particular, each is non-rational. This conclusion also holds at $a=0$, with the $\fso_2$ current generating a Heisenberg algebra.
\end{enumerate}
\end{cor}

\begin{proof}
Write $n=a+2$, $s=a+r/2$. Let $\mathfrak b$ be the horizontal Lie algebra $\fso_r$ on the $\cW$ side or $\fso_n$ on the affine side, with the summand $\fsl_2$ added for the full commutant. For any module $M$ of the ambient algebra, the commutant acts on $M^{\mathfrak b[t]}$. The Sugawara zero mode for $\mathfrak b$ vanishes there, since every summand contains either horizontal zero modes or a positive mode on the right. The levels here are noncritical. Hence on this space the coset and ambient conformal zero modes agree.

For (1), take the full current algebra and the ambient vacuum module. On $\cW_a$, the central element $-I\in SL_2$ fixes the affine and Virasoro generators and negates the weight-$3/2$ generators. Thus it acts on a weight-$h$ vector by $(-1)^{2h}$, so full current invariants have integral weight. On the affine side the vacuum grading is already integral, and $-I$ acts by parity. Both ambient weight-zero spaces are spanned by the vacuum. At weight one the even currents form the adjoint representation of a semisimple Lie algebra, and the odd affine currents, where present, transform as $\C^n\otimes\C^2$. Neither representation contains an invariant. These properties pass to reflection invariants.

For (2), the current subalgebras on the $\cW$ side are the simple affine algebras by Theorem \ref{thm:main} and Proposition \ref{prop:Dquotient}. On the affine side, the relation $X_{(-1)}^{s+1}\vac=0$ of Proposition \ref{prop:ideal} gives $L_s(\fsl_2)$. Also $V^{-2s}(\fso_n)$ is simple. For $n\geq3$ its shifted level in the half-trace normalization is $-2s+n-2=-(a+r)<0$. The lowest positive degree of a nonzero proper ideal would contain a horizontal highest weight vector killed by the positive modes. Its Sugawara energy would be the nonnegative horizontal Casimir divided by twice this negative shifted level, contradicting its positive degree. For $n=4$ the same formula uses the sum of the two Casimirs, and for $n=2$ the level is nonzero and the current generates a simple Heisenberg algebra.

On the affine side take $M=\widehat P_0$ from Proposition \ref{prop:log}. Positive current modes kill its top, and Lemma \ref{lem:cas} gives $v,w$ fixed by both horizontal factors. On the $\cW_a$ side take the module $\cM$ of Proposition \ref{prop:log} via Theorem \ref{thm:main}. Its classes $\bar v,\bar w$ are $\fsl_2$-invariant. The $\fso_r$ zero modes act on their fermion vacuum and kill it, and all positive current modes lower the degree below zero. Thus on either side the two vectors lie in $M^{\mathfrak b[t]}$ for both choices of $\mathfrak b$. This subspace inherits the nonnegative generalized weights and finite-dimensional weight spaces of $M$. The coset conformal zero mode sends the first vector to $(a+r+2)^{-1}$ times the second and kills the second. Restriction to the reflection orbifold preserves the conformal vector and hence the same Jordan block. The argument at $a=0$ uses $n=2$ in Lemma \ref{lem:cas} and Proposition \ref{prop:log}.
\end{proof}
\section{Ordinary modules}\label{sec:modules}

In this section $r=2q\geq4$ is even, $\ell\geq0$, $n=\ell+2$, $s=q+\ell$, and
$$W=\cW_\ell(\fso_{r+4},f_{\min})\cong\cB,\qquad K=s,\quad N=n,\quad D=d_*=r+\ell+2 .$$
An \emph{ordinary} $W$-module is lower bounded, with semisimple $L_0$ and finite-dimensional eigenspaces. An irreducible such module with lowest weight $h$ is graded by $h+\frac12\Z_{\geq0}$. We
determine which highest weights can occur, construct modules from the realization of Theorem \ref{thm:main}, and state a conjectural
classification.

\subsection{Highest weights and the integrability criterion}
For the universal minimal algebra the untwisted Zhu algebra is
$A(\cW^\ell)\cong U(\fg^\natural)\otimes\C[L]$ \cite[Theorem~7.1]{KW04}, \cite[(6.2)]{AKMP}, with $[L]$ central.
The simple quotient $W$ has a Zhu algebra that is a quotient of this algebra. Hence an irreducible ordinary $W$-module $M$ has an irreducible lowest
weight space $V_\nu$, $\nu=(a;\mu)$, where $a$ is an $\fsl_2$-highest weight and $\mu$ a dominant $\fso_r$-weight, and $L_0$ acts on it by a scalar
$h$. We write $M=L(\nu,h)$. Conversely, every pair $(\nu,h)$ determines an irreducible ordinary $\cW^\ell$-module $L(\nu,h)$ \cite{KW04}.

\begin{thm}\label{thm:integrable}
$L(\nu,h)$ is a $W$-module if and only if its restriction to the affine subalgebra of $\fg^\natural$ is a direct sum of integrable highest weight
modules of levels $K$ for $\fsl_2$ and $N$ for each simple factor of $\fso_r$. In particular, $\nu=(a;\mu)$ satisfies $0\leq a\leq K$
and $(\mu,\theta)\leq N$ for the highest root $\theta$ of each simple factor of $\fso_r$.
\end{thm}

\begin{proof}
If $L(\nu,h)$ is a $W$-module, its restriction is a weak module for $L_K(\fsl_2)\otimes L_N(\fso_r)$, which is regular \cite{DLM}. Conversely, if the
restriction is a direct sum of integrable highest weight modules at the indicated levels, then $I_{\mathrm{aff}}$ acts by zero.
The annihilator of $L(\nu,h)$ is an ideal of $\cW^\ell$, so it contains $\langle I_{\mathrm{aff}}\rangle_{\cW^\ell}$.
By Theorem \ref{prop:powers}, $L(\nu,h)$ therefore descends to $W$.
\end{proof}

\subsection{The Ramond top and a bound on $h$}
Let $M=L((a;\mu),h)$ be a $W$-module, and twist it by $\frac12H$ as in \S\ref{subsec:twist}. The lowest $\fsl_2$-weight space of $V_\nu$ has
twisted degree $h-\frac a2$. The positive twisted modes of the strong generators kill this space: their untwisted indices are positive,
apart from the twisted mode of index $1$ of $Y$, which acts as the untwisted lowering zero mode $Y_{(0)}$ and also kills it.
This space generates the twisted module, since the untwisted module is irreducible and the twist is invertible.
Order mode products of the strong generators with negative twisted indices first, then zero indices, then positive indices.
The commutator terms have smaller total conformal weight of their generating factors because each singular product has smaller weight
than the sum of the weights of its inputs. Expanding these products in the strong generators gives the ordered spanning set by induction.
The negative indices raise twisted degree. Thus $h-\frac a2$ is the lowest twisted degree, and the space $M^{\mathrm R}$ there is spanned by
products of twisted zero modes on the lowest $\fsl_2$-weight space in $V_\nu$. These modes are $Y_{(-1)}$, $X_{(1)}$, $H_{(0)}+K$,
the zero modes of $\fso_r$, $G^-_{-1/2}$ and $G^+_{1/2}$, where $G^\pm$ have $\frac12H_0$-weights $\pm\frac12$.
The space $M^{\mathrm R}$ is finite-dimensional: in the conformal-weight filtration the leading term of the Ramond Zhu circle product of
homogeneous $u,v$ is $u_{(-2)}v$. Hence the associated graded of the Ramond Zhu algebra is a quotient of $W/C_2(W)$, which is finite-dimensional
by lisseness. On $M^{\mathrm R}$ we have $L^{\mathrm{tw}}_0=h-\frac a2+\frac K4$. By integrability, its $\fsl_2$-constituents have highest
weights $\leq K$, and its $\fso_r$-constituents are
level-$N$ integrable. Let $P^N_+(\fso_r)$ be the set of dominant integral weights $\mu$ with $(\mu,\theta)\leq N$ for the
highest root $\theta$ of each simple factor of $\fso_r$. Put $\Theta_N=\max\{(\mu,\mu+2\rho_D):\mu\in P^N_+(\fso_r)\}$.
Theorem \ref{thm:traceid} gives

\begin{prop}\label{prop:hbound}
If $L((a;\mu),h)$ is a $W$-module, then
$$0\ \leq\ D\Big(h-\frac a2+\frac K4\Big)+\frac{NK}4\ \leq\ C(K)+\frac{q+2}{2q}\,\Theta_N .$$
If moreover $G^-_{-1/2}$ annihilates the lowest $\fsl_2$-weight vector of the top, and $\mu=0$, then $M^{\mathrm R}=V_{K-a}\otimes\C$ and
$$h=h_a:=\frac{a(a+2-n)}{2D}.$$
\end{prop}

\begin{proof}
The first statement is Theorem \ref{thm:traceid} with $0\leq\Omega_A\leq C(K)$ and $0\leq\Omega_D\leq\Theta_N$ on $M^{\mathrm R}$. For the second, let $u$ be
the lowest weight vector. Since $Y_{(0)}G^-=0$, $G^-_{-1/2}$ commutes with $Y_{(-1)}$ and kills every $Y_{(-1)}^ju$. Also $G^+_{1/2}u=0$ by lowest conformal weight, and $[G^+_{1/2},Y_{(-1)}]$ is a multiple of $G^-_{-1/2}$ in the same $\fso_r$ component. Thus $G^+_{1/2}$ kills these vectors as well. Their span is stable under all twisted zero modes and equals $M^{\mathrm R}$. In the
integrable module generated by the top, these span the $\fsl_2$-module $V_{K-a}$ (spectral flow of $L_K(\fsl_2;a)$). Theorem \ref{thm:traceid}
then reads
$$C(K-a)=D\Big(h-\frac a2+\frac K4\Big)+\frac{NK}4 .$$
Using $D=2K+4-N$, this is equivalent to $h=\frac{a(a+2-N)}{2D}$, and $N=n$.
\end{proof}

\subsection{Modules from the realization}
Let $\fg=\osp_{n|2}$. Take a finite-dimensional $O_n$-equivariant $\fg$-module $U$, with the differential of the $SO_n$-action equal to the
horizontal $\fso_n$-action. Suppose its restriction to $\fg$ is simple or is the sum of two
simple summands exchanged by a reflection. Assume $X^{s+1}U=0$. By Proposition \ref{prop:ideal} each simple summand has a simple affine lift with
that lowest space. Write $X_U$ for the corresponding lift or direct sum of lifts. The $O_n$-action lifts from the induced modules to their simple
quotients, interchanging the summands in the paired case. The Casimir has the same scalar on conjugate summands. Put
$$M(U)=\Hrel{0}{X_U\otimes\cF(nr)}^{O_n/SO_n} .$$
It is a $\cB$-module, hence a $W$-module, graded by $T_0$.

For each irreducible $O_n$-type $\sigma$ occurring in $\cF(nr)$, let $w_\sigma$ be its first horizontal occurrence weight. Let $S(w_\sigma)$ be
the common kernel of the positive $\fso_n$- and $\fso_r$-current modes in $\cF(nr)_{w_\sigma}$, and put
$T_\sigma=\mathrm{Hom}_{O_n}(\sigma,S(w_\sigma))$. This multiplicity space may vanish. For example,
\begin{itemize}
\item $\sigma=\mathbf 1$: $w=0$, $T=\C\vac$;
\item $\sigma=\C^n$: $w=\frac12$, $T=R$ (the vector representation of $\fso_r$);
\item $\sigma=\det$: $w=\frac n2$, and $T$ contains the vector $\psi^{v_1,e_1}\cdots\psi^{v_n,e_1}$ of $\fso_r$-weight $n\varepsilon_1$, which
generates $V_{n\varepsilon_1}$, since  $(e_1,e_1)=0$ and the $\fso_r$-currents are antisymmetric.
\end{itemize}

\begin{thm}\label{thm:construction}
Let $h_U=C_{\fg}(U)/D$ be the conformal weight of $U$ in $X_U$, where $C_\fg$ is the Casimir normalized as in Lemma \ref{lem:cas}. Let
$$w(U)=\min\{w_\sigma:\mathrm{Hom}_{O_n}(\sigma^*,U)\ne0\},$$
where the minimum ranges over types occurring in the fermions. Then
\begin{enumerate}
\item For every $\sigma$ with $\mathrm{Hom}_{O_n}(\sigma^*,U)\ne0$ and $T_\sigma\ne0$, there is an injection
\[
 (U\otimes\sigma\otimes T_\sigma)^{O_n}
 \cong\mathrm{Hom}_{O_n}(\sigma^*,U)\otimes T_\sigma
 \ \lhook\joinrel\longrightarrow\ M(U)_{h_U+w_\sigma}.
\]
\item Suppose some such $\sigma$ realizes $w(U)$, and every $O_n$-invariant cochain of ghost number zero has weight at least $h_U+w(U)$. Then
$M(U)$ has lowest weight $h_U+w(U)$. For each irreducible $\fg^\natural$-constituent $V_\nu$ of that lowest space, $L(\nu,h_U+w(U))$ is an
ordinary $W$-module. The cochain lower bound holds automatically if $2w(U)\leq r+1$.
\end{enumerate}
\end{thm}

\begin{proof}
(1) Evaluation embeds $\sigma\otimes T_\sigma$ in the singular fermion space. Tensor the indicated invariant matter vectors with the relative
ghost vacuum. They are cocycles since the positive diagonal modes annihilate them and they are horizontally invariant. To test a boundary, take
its ghost-vacuum component, project the affine factor onto its lowest space $U$, and then project orthogonally in the fermion factor onto
$S(w_\sigma)$ at the specified weight. The ghost-vacuum component of a relative boundary is a sum of negative diagonal current modes applied to
matter vectors: only a single $b_{-m}$, $m>0$, can contract with the matter term of the differential, and the pure ghost differential has zero
vacuum component (it preserves ghost conformal weight). The negative affine-current part raises affine degree and is killed by the first
projection. In the unitary fermion representation the adjoints of negative current modes are positive current modes of the compact real form, so
the second projection kills the remaining terms. The composite fixes each displayed cocycle and kills every boundary, proving injectivity.

(2) A type $\sigma$ attaining $w(U)$ gives a nonzero class in weight $h_U+w(U)$ by (1). The cochain bound excludes all lower weights. The lowest weight space is a finite-dimensional module for $A(W)$, which
acts through $\fg^\natural$ and $L$. So each $\fg^\natural$-constituent is an irreducible $A(W)$-module, and Zhu's correspondence gives the module.

For the last assertion, put $V=\C^n$. At weight $h_U+d$, affine PBW and the fermion and ghost creation operators express the cochains as subquotients of sums of $U\otimes V^{\otimes j}$ with $j\leq2d$. Indeed, each vector index costs at least $\frac12$ in degree: the odd currents and matter fermions have one index, the $\fso_n$ currents and relative ghosts have two, and the $\fsl_2$ currents have none. If an invariant cochain occurs, reductivity gives $(U\otimes V^{\otimes j})^{O_n}\ne0$ for some such $j$. Suppose $d<w(U)$ and $2w(U)\leq r+1$. Then $j\leq r$. Choose $j$ distinct fermion columns from an orthonormal basis $e_1,\ldots,e_r$ of $R$. The map
\[
 v_1\otimes\cdots\otimes v_j\longmapsto
 \psi^{v_1,e_1}_{-1/2}\cdots\psi^{v_j,e_j}_{-1/2}\vac
\]
embeds $V^{\otimes j}$ $O_n$-equivariantly into fermion weight $j/2$: the exterior algebra has a separate copy of $V$ in each column. Thus an $O_n$-type dual to one in $U$ occurs at weight $j/2\leq d<w(U)$, contradicting the definition of $w(U)$.
\end{proof}

Let $\delta$ be the fundamental weight of the $\fsp_2\cong\fsl_2$ factor of $\fg_{\bar0}$, extended by zero on the
$\fso_n$ Cartan subalgebra.

\begin{cor}\label{cor:families}
The following are $W$-modules.
\begin{enumerate}
\item $L\big((a;0),h_a\big)$ with $h_a=\frac{a(a+2-n)}{2D}$, for $0\leq a\leq s$. These come from $U=V(a\delta)$, the irreducible $\fg$-module of highest
weight $a\delta$, with the $O_n$-structure fixing its highest weight vector.
\item $L\big((0;n\varepsilon_1),\frac n2\big)$, from the trivial module $U=\C$ with $O_n$ acting by $\det$.
\end{enumerate}
Both families satisfy the hypotheses of Theorem \ref{thm:construction}(2).
\end{cor}

\begin{proof}
(1) The tensor power $(\C^{n|2})^{\otimes a}$ of the natural module has a unique highest $\fsl_2$-weight line of weight $a$, spanned by the
$a$-fold tensor of a highest vector of weight $\delta$. The simple quotient of the $\fg$-module generated by this line is $V(a\delta)$.
This construction makes $V(a\delta)$ finite-dimensional, bounds its $\fsl_2$-weights by $a\leq s$, and gives the compatible $O_n$-action
fixing the highest line. Thus $\sigma=\mathbf1$, $w(U)=0$, and the lowest
weight space of $M(U)$ contains $V_a\otimes\C$. The hypothesis of Theorem \ref{thm:construction}(2) holds trivially, since all cochains have weight
$\geq h_U$. With $\rho=(1-\frac n2)\delta+\rho_{\fso_n}$ and $(\delta,\delta)=\frac12$, we get
$C_\fg(a\delta)=(a\delta,a\delta+2\rho)=\frac{a(a+2-n)}2$. (2) Here $\sigma=\det$, so $w(U)=\frac n2$, and $T_{\det}\supseteq V_{n\varepsilon_1}$. For the hypothesis, an $O_n$-invariant cochain with $U=\det$ has matter and
ghost part of $O_n$-type $\det$. Such a vector involves an $\varepsilon$-contraction of $n$ $V$-slots. Fermions and odd currents carry one slot at cost
$\geq\frac12$, and $\fso_n$-currents and ghosts carry two slots at cost $\geq1$. So the weight is $\geq\frac n2$.
\end{proof}

\begin{remark}\label{rem:modchecks}
The family (1) is consistent with Proposition \ref{prop:hbound}. Let $u$ be the lowest $\fsl_2$-weight vector of $V_a\subseteq U$. Evaluating the mixed field on $u\otimes\vac_{\cF}$ gives
\[
 G^-_{-1/2}(u\otimes\vac_{\cF})
 =(-1)^{p(u)}\sum_v (\Psi^{v,-}_{(0)}u)\otimes\psi^v_{-1/2}\vac_{\cF}=0,
\]
where $p(u)$ is the parity of $u$. All other terms in the mode expansion kill the affine top or the fermion vacuum, and $\Psi^{v,-}_{(0)}$ lowers the $\frac12H_0$-weight below the minimum $-a/2$ of $U$. So the second part of Proposition \ref{prop:hbound} applies and forces $h=h_a$. This
agrees with the Casimir formula $C_\fg(a\delta)/D=a(a+2-n)/(2D)$ in the proof of Corollary \ref{cor:families}.
\begin{itemize}
\item At $n=2$, family (2) gives the reflection-odd $\cH^{\Z_2}$-module $L((0;2\varepsilon_1),1)$ in $\cH$. Its lowest space is
spanned by the traceless combinations of the fields $\xi_{ij}$ of Section \ref{sec:level0}.
\item For $n=1$, i.e. $\ell=-1$, the same formulas give $h_a=\frac{a(a+1)}{2(r+1)}$ for $0\leq a\leq q-1$. Under the diagonal parity decomposition of $L_{q-1}(\osp_{1|2};a)\otimes\cF(r)$, the even summand has lowest weight $h_a$. The odd summand also has lowest weight $h_a$ for $a>0$, and has lowest weight $1/2$ for $a=0$ \cite[Theorem~3.3 and Table~2]{CFKLN}.
\end{itemize}
\end{remark}

\begin{remark}
The conformal weights $h_a$ are negative for $0<a<n-2$. For example, for $(\ell,r)=(3,4)$, $W$ has a module with top $(1;0)$ and
$h=-\frac1{9}$. This is compatible with the lisse property, since $W$ is not unitary.
\end{remark}

\subsection{Twisted sectors}
For $n=1$, the modules of $\cW_{-1}$ coming from the Ramond sector of $\cF(r)$ have spinorial $\fso_r$-weights. These cannot come from the
construction above, since the $\fso_r$-weights of $M(U)$ lie in the lattice generated by the weights of $R$. For general $n$, the natural source of
such modules is the sector twisted by a reflection $g\in O_n\setminus SO_n$. The $g$-twisted fermion module $\cF((n-1)r)\otimes\cF(r)^{\mathrm R}$ contains the spinor modules of
$\fso_r$, and $g$ acts on $\fso_n$ and on the odd currents of $L_s(\fg)$. Making this precise requires the relative cohomology of a twisted affine
algebra of $\fso_n$, which we do not develop here.

\subsection{Conjectural classification}

\begin{conj}\label{conj:modules}
Every irreducible ordinary $W$-module whose $\fso_r$-weights lie in the lattice generated by the weights of $R$ is a subquotient of $M(U)$ for some
$U$ as above. The remaining irreducible ordinary $W$-modules, with spinorial $\fso_r$-weights, arise in the same way from the reflection-twisted
sector.
\end{conj}

Since $W$ is lisse, its Zhu algebra is finite-dimensional and has only finitely many irreducible modules \cite{Zhu}. Thus there are finitely many
pairs $(\nu,h)$; Theorem \ref{thm:integrable} and Proposition \ref{prop:hbound} constrain their values. For
$n=1$ the analogue of Conjecture \ref{conj:modules} is the classification of \cite{CFKLN}, which follows there from the rationality of $\cB$ and the
theory of orbifolds. For $n\geq2$, the conjecture would follow from a reconstruction functor: one would need to show that every $W$-module
occurs in the relative cohomology of a module over $\cV$, in the spirit of the Kazama--Suzuki correspondence for Heisenberg cosets. For $n=2$
the Fock decomposition of Proposition \ref{prop:n2} makes this plausible. There $\cV=\bigoplus_{\alpha,\beta}\cF_{\alpha,\beta}\otimes\Omega_{\alpha,\beta}$ is an extension of the
rank-two Heisenberg algebra of $h,e$ tensored with $\Omega_{0,0}$, and a correspondence of Kazama--Suzuki type between modules may be available.

The smallest cases are as follows (the computed pairs are in Appendix \ref{app:tables}):
\begin{itemize}
\item $(\ell,r)=(0,4)$, $W=\cW_0(\fso_8,f_{\min})$, $c=2$, $\fg^\natural=\fsl_2^{\oplus3}$ at levels $(2,2,2)$: Corollary \ref{cor:families} gives
$L((a;0),\frac{a^2}{12})$ for $a=0,1,2$ and $L((0;2\varepsilon_1),1)$.
\item $(\ell,r)=(1,4)$, $W=\cW_1(\fso_8,f_{\min})$, $c=0$, levels $(3,3,3)$: it gives $L((a;0),\frac{a(a-1)}{14})$ for $a=0,1,2,3$ and $L((0;3\varepsilon_1),\frac32)$. In
particular $W$ has at least two irreducible modules of conformal weight $0$, namely $W$ and $L((1;0),0)$. This happens because the vector
representation of $\osp_{3|2}$ has Casimir $C_\fg(\delta)=0$.
\end{itemize}

\section{The $\fso_a$-coset}\label{sec:coset}

\subsection{Definitions}
In this section $r\geq3$ is an arbitrary integer, $a=n=\ell+2\geq2$, $h=a-2$, $s=\frac r2+h$, and
$$\cV=L_s(\osp_{a|2})\otimes\cF(ar).$$
For odd $r$ the level $s$ is a half-integer. Let $\fg=\fso_a$, with the form $(x,y)=\frac12\tr_{\C^a}(xy)$, and let $x_i$, $x^i$ be dual bases. The Killing form is $2h$ times this form. Thus for $a=3$ the Sugawara shift in our level convention is $1$ (the standard $\fsl_2$ shift is $2$). Write
$A^x$ and $B^x$ for the $\fg$-currents of $L_s(\osp_{a|2})$ and of $\cF(ar)$, and $D^x=A^x+B^x$ for the diagonal currents. Their levels are
$$k_A=-2s=-r-2h,\qquad k_B=r,\qquad k_D=-2h .$$
For two families of currents we write $\no{XY}=\sum_i\no{X^{x_i}Y^{x^i}}$. Put
$$\mathring\cC=\Com\big(V^{-2h}(\fg),\cV\big),\qquad \cC=\mathring\cC^{\Z_2},\qquad\Z_2=O_a/SO_a,$$
where $V^{-2h}(\fg)\to\cV$ is given by the diagonal currents. The commutant is $SO_a$-invariant, so $O_a$ acts on it through $\Z_2$. For $a=2$,
$V^0(\fso_2)$ is the Heisenberg algebra of the degenerate field $H^T=D$, and $\mathring\cC=\Com(H^T,\cV)$. Let $\cH=\Hrel{0}{\cV}$ and $\cB=\cH^{\Z_2}$
as in Section \ref{sec:vanish}; these are defined for all $r$.

For $a\geq3$ the Sugawara vectors $L_A$, $L_B$, $L_D$ of the three families of currents are defined, since $k_A+h=-r-h$, $k_B+h=r+h$ and $k_D+h=-h$
are nonzero. Put
\begin{align}\label{eq:diagonal-Virasoro}
    \Ld=L_A+L_B-L_D .
\end{align}

\begin{lemma}\label{lem:Ldiag}
Let $a\geq3$. We have the following:
\begin{enumerate}
\item $\displaystyle\Ld=\frac1{2h(r+h)}\no{D(rA-k_AB)}=\frac r{2h(r+h)}\no{DD}+\frac1{r+h}\no{DB}$.
\item $\Ld\in\mathring\cC$, it is $O_a$-invariant, and it is a Virasoro field of central charge $0$.
\item Let $T^{\mathrm{amb}}$ be any field for which $A$, $B$ and $D$ are primary of weight one. Then $\Ld$ is primary of weight two for
$T^{\mathrm{amb}}$, in the sense that $T^{\mathrm{amb}}_{(1)}\Ld=2\Ld$ and $T^{\mathrm{amb}}_{(j)}\Ld=0$ for $j\geq2$.
\end{enumerate}
\end{lemma}

\begin{proof}
(1) Since $A$ and $B$ commute, $\no{AB}=\no{BA}$, and
$$\Ld=-\frac{\no{AA}}{2(r+h)}+\frac{\no{BB}}{2(r+h)}+\frac{\no{DD}}{2h}=\frac{r\no{AA}+2(r+h)\no{AB}+(r+2h)\no{BB}}{2h(r+h)} .$$
Both expressions in (1) expand to the same combination. (2) $\Ld$ is the conformal vector of the coset of the diagonal currents in the algebra
generated by $A$ and $B$, so it commutes with $D$. Its central charge is
$$\dim\fg\Big(\frac{k_A}{k_A+h}+\frac{r}{r+h}-\frac{k_D}{k_D+h}\Big)=\dim\fg\Big(\frac{r+2h}{r+h}+\frac r{r+h}-2\Big)=0 .$$
(3) Let $X$ be a family of currents of level $k_X$, primary of weight one for $T=T^{\mathrm{amb}}$, so that $T_{(0)}X=\partial X$, $T_{(1)}X=X$ and
$T_{(j)}X=0$ for $j\geq2$. Since $T$ is even, we have the formula $T_{(m)}\no{vw}=\no{(T_{(m)}v)w}+\no{v(T_{(m)}w)}+\sum_{j=0}^{m-1}\binom mj(T_{(j)}v)_{(m-1-j)}w$. With
$(\partial X)_{(p)}=-pX_{(p-1)}$ this gives, for $\no{XX}=\sum_i\no{X^{x_i}X^{x^i}}$, the following:
\begin{gather*}
T_{(1)}\no{XX}=2\no{XX},\qquad T_{(2)}\no{XX}=\textstyle\sum_iX^{x_i}_{(0)}X^{x^i}=\sum_iX^{[x_i,x^i]}=0,\\
T_{(3)}\no{XX}=\textstyle\sum_iX^{x_i}_{(1)}X^{x^i}=k_X\dim\fg,
\end{gather*}
and $T_{(m)}\no{XX}=X^{x_i}_{(m-2)}X^{x^i}=0$ for $m\geq4$. So $T_{(3)}$ of each Sugawara vector is half its central charge, and the three contributions to
$T_{(3)}\Ld$ cancel by (2).
\end{proof}

\subsection{The coset map}
For $u\in\mathring\cC$ the non-negative modes of the diagonal currents kill $u$, so $d(u\otimes|0\rangle_{\mathrm{gh}})=0$, and $u\otimes|0\rangle$ satisfies the
relative conditions. Products of such cocycles are again of this form, so
$$\pi\colon\mathring\cC\to\cH,\qquad u\mapsto[u\otimes|0\rangle_{\mathrm{gh}}],$$
is a homomorphism of vertex superalgebras. It is $O_a$-equivariant, so it restricts to $\pi\colon\cC\to\cB$.

\begin{lemma}\label{lem:exact}
\begin{enumerate}
\item If $a=2$, then $H^T\otimes|0\rangle=d(b_{-1}|0\rangle)$, so $\langle H^T\rangle_{\mathring\cC}\subseteq\ker(\pi|_{\mathring\cC})$.
\item If $a\geq3$, put $P=rA-k_AB$ and $\theta=\frac1{2h(r+h)}\sum_i\no{b^{x_i}P^{x^i}}$. Then $\theta$ is a relative cochain and $d\theta=\Ld\otimes|0\rangle$.
In particular $\langle\Ld\rangle_{\mathring\cC}\subseteq\ker\pi$.
\end{enumerate}
The same computation holds in any vertex superalgebra with two commuting families of $\fg$-currents at the stated levels. In the nonabelian case one can more generally take $r=k_B$ and $k_A=-2h-k_B$ provided $k_B\ne-h$, so that the two Sugawara fields and the displayed cochain are defined.
\end{lemma}

\begin{proof}
(1) was shown in the proof of Proposition \ref{prop:n2}. (2) We normalize the ghosts so that $d b^x=D^x+J^x_{\mathrm{gh}}$, where $J_{\mathrm{gh}}$ is
the ghost current, and $dY^y=\sum_i\no{c^{x_i}\,Y^{[x^i,y]}}$ for any family $Y$ of currents which has no double pole with $D$ and on which
$D_{(0)}$ acts by the adjoint action. The family $P$ has this property: $D_{(0)}$ acts on $P$ by the adjoint action, and the double pole of $D$
with $P$ is $(rk_A-k_Ar)(x,y)=0$. The cochain $\theta$ has ghost number $-1$; it is annihilated by $b_{(0)}$, since $b$ has regular OPE with $b$
and $P$; and it is invariant under the total horizontal action, since it is a complete contraction. Then
$$d\theta=\frac1{2h(r+h)}\Big(\no{DP}+\sum_i\no{J_{\mathrm{gh}}^{x_i}P^{x^i}}-\sum_{i,j}\no{b^{x_i}c^{x_j}P^{[x^j,x^i]}}\Big),$$
and the last two sums cancel by invariance of the form and the formula $J^x_{\mathrm{gh}}=\sum_j\no{c^{x_j}b^{[x^j,x]}}$ in this normalization.
The $b,c$ simple pole contributes a contracted structure-constant trace, which vanishes by unimodularity. The ghosts commute with $P$ and $D$ has
no double pole with $P$. By Lemma \ref{lem:Ldiag}(1),
$\no{DP}=2h(r+h)\Ld$. So $\pi(\Ld)=[d\theta]=0$, and $\ker\pi$ is an ideal containing $\Ld$.
\end{proof}

\begin{remark}\label{rem:a2}
For $a=2$ put $h=H^T$, $e=H^\perp/(2\kappa)$, where $H^\perp=J^{\osp}-J^\cF$ and $\kappa$ is the level of $J^{\osp}$. The field
$T'=L^\cV-\no{he}$ belongs to $\mathring\cC$ by Proposition \ref{prop:conformal}. With $db=h$, $de=\partial c$ and
$L^{\mathrm{gh}}=-\no{b\partial c}$, we have
\[
d(\no{be})=\no{he}-\no{b\partial c}=L^\cV+L^{\mathrm{gh}}-T'.
\]
The cochain $\no{be}$ is relative, so $\pi(T')=T$. The nonnegative modes of $\no{he}$ on $\mathring\cC$ take values in $\langle h\rangle_{\mathring\cC}$, as in Lemma \ref{lem:simplicity}.
\end{remark}

The ambient grading makes $\mathring\cC$ and $\cC$ nonnegatively graded with weight-zero space $\C\vac$. Thus each has a unique maximal graded
ideal. For $a\geq3$ the grading on the commutant is induced by its conformal vector $T'=L^\cV-L_D$, since $(L_D)_{(1)}$ kills the commutant; in
this case every ideal is graded.

\subsection{The case of even $r$}

\begin{prop}\label{prop:surj}
Let $r\geq4$ be even. Then $\pi\colon\cC\to\cB$ is surjective, and $\pi(T')=T$.
\end{prop}

\begin{proof}
For $a=2$ this follows from Proposition \ref{prop:n2}, exactness of reflection invariants and Remark \ref{rem:a2}. Let $a\geq3$. The currents $J$ and the fields $G$ lie in $\cC$, and $\pi$ maps them to the
generators of the same name. Next, $\pi(T')-T\in\cB_2$ is annihilated by the non-negative modes of $J$, since $J$ is primary of weight one for both
$T'$ and $T$. By Proposition \ref{prop:lowweights}, the commutant of the currents in $\cB_2$ is $\C(T-T^{\mathrm{sug}})$. So
$\pi(T')=T+\alpha(T-T^{\mathrm{sug}})$ for some $\alpha$. On $G$, $T'_{(1)}$ acts by $\frac32$, because $(L_D)_{(1)}$ kills elements of the commutant.
Also $T_{(1)}G=\frac32G$, while $T^{\mathrm{sug}}_{(1)}$ acts on $G$ by
$$\frac{3/2}{2(s+2)}+\frac{r-1}{2(a+r-2)}<\frac32 .$$
So $\alpha=0$. Thus $\pi(\cC)\supseteq\cD=\cB$ by Theorem \ref{thm:main}, and $\pi$ is surjective.
\end{proof}

\begin{thm}\label{thm:kernel}
Let $r\geq4$ be even and $a=\ell+2\geq2$. Then $\pi\colon\mathring\cC\to\cH$ and $\pi\colon\cC\to\cB$ are surjective, and
$$\ker\big(\pi|_{\mathring\cC}\big)=\langle\Ld\rangle_{\mathring\cC},\qquad\ker\big(\pi|_{\cC}\big)=\langle\Ld\rangle_{\cC}\qquad(a\geq3).$$
For $a=2$, write $\mathring\cC^-$ for the negative reflection eigenspace. Then
\[
 \ker(\pi|_{\mathring\cC})=\langle H^T\rangle_{\mathring\cC},\qquad
 \ker(\pi|_{\cC})=\langle H^T\rangle_{\mathring\cC}\cap\cC
 =\sum_{m\ge1}H^T_{(-m)}\mathring\cC^- .
\]
These kernels are the unique maximal graded ideals. The two quotients are respectively $\cH$ and $\cB\cong\cW_\ell(\fso_{r+4},f_{\min})$.
\end{thm}

For $a=2$ this is Proposition \ref{prop:n2}, together with Proposition \ref{prop:heis}. Indeed, averaging $H^T_{(-m)}u$ gives
$H^T_{(-m)}(u-\theta u)/2$, since $\theta H^T=-H^T$, and averaging lifts invariant classes. We now consider the $a\geq3$ case. The
last two assertions follow from the first ones: $\cH$ and $\cB$ are simple (Proposition \ref{prop:simple} and Theorem \ref{thm:main}), so the kernels
are maximal ideals, and they are unique because $\mathring\cC$ and $\cC$ have unique maximal ideals. Also, the statement for $\cC$ follows from the
statement for $\mathring\cC$: averaging over $\Z_2$ is a projection $\mathring\cC\to\cC$ as in Lemma \ref{lem:projsimple}, and $\Ld$ is
$\Z_2$-invariant, so $\langle\Ld\rangle_{\mathring\cC}\cap\cC=\langle\Ld\rangle_{\cC}$; and a $\Z_2$-invariant class is the image of the average of any preimage.
So it suffices to show that the map
\begin{equation}\label{eq:comparison}
\bar\pi\colon\mathring\cC/\langle\Ld\rangle_{\mathring\cC}\longrightarrow\cH
\end{equation}
induced by Lemma \ref{lem:exact} is an isomorphism. We first prove the analogous statement for a free field algebra and then take invariants.

\subsubsection*{Step 1: the free field comparison map}
Let
$$\widetilde\cA=\cS(as)\otimes\cF(ar),\qquad \widetilde\cC=\Com\big(V^{-2h}(\fg),\widetilde\cA\big),\qquad \widetilde\cH=\Hrel{0}{\widetilde\cA},$$
where $\cS(as)$ is the $\beta\gamma$-system on $\C^a\otimes\C^s$, and $A$ now denotes its $\fg$-current. The levels of $A$, $B$ and $D$, and Lemmas
\ref{lem:Ldiag} and \ref{lem:exact}, are unchanged. So $\Ld\in\widetilde\cC$, and we get a homomorphism
\begin{equation}\label{eq:freecomparison}
\widetilde\pi\colon\widetilde\cC/\langle\Ld\rangle_{\widetilde\cC}\longrightarrow\widetilde\cH .
\end{equation}
We show that $\widetilde\pi$ is an isomorphism, using the geometric setup of \cite[\S5]{ADS} from the proof of Proposition \ref{prop:vanish}:
$G=SO_a$, $W_0=\Mat_{a\times s}$, $W_1=(\C^a)^{\oplus r/2}$, after an invariant polarization of the fermions, with the level and trace conditions
verified there, and the free locus $U\subseteq W_0$ on which the first $a$ columns are independent, satisfying (A1) and (A2). We use the following
inputs from \cite{ADS} and from the theory of chiral differential operators.

\begin{enumerate}
\item[(F1)] \emph{Localization.} For a $G$-invariant function $f$ on $W_0$, $\widetilde\cA$ is a module over the commutative vertex algebra of
functions on the arc space of $W_0$, and the localization $\widetilde\cA_f$ is a vertex superalgebra containing $\widetilde\cA$; the relative
semi-infinite cohomology commutes with this localization \cite[Proposition 3.15]{ADS}.
\item[(F2)] \emph{Local structure.} Let $\bar U=U/G$. There is a nonempty principal open set $D(\bar f)\subseteq\bar U$ and a finite Galois \'etale cover
$S\to D(\bar f)$, with group $\Gamma$, over which the principal bundle $U_f=U\times_{\bar U}D(\bar f)\to D(\bar f)$ becomes trivial, $U_f\times_{D(\bar f)}S\cong
G\times S$. After base change to $S$, the splitting and transfer of \cite[(5.16)--(5.18)]{ADS} identify the localized matter algebra with
$$\cD^{\mathrm{ch}}_{G,-2h}(G)\otimes\cM,$$
where $\cD^{\mathrm{ch}}_{G,-2h}(G)$ is the algebra of chiral differential operators on $G$ whose left currents $J_L$ have level $-2h$, and $\cM$ is the
tensor product of the chiral differential operators on $S$ and of a transferred free fermion algebra. Under this identification $D^x\mapsto J_L^x\otimes1$,
and $\Hrel{\bullet}{\cD^{\mathrm{ch}}_{G,-2h}(G)}=\C$, concentrated in degree $0$.
\item[(F3)] \emph{Right currents.} The Killing form of $\fg$ is $2h$ times $(\ ,\ )$. The right currents $J_R$ of $\cD^{\mathrm{ch}}_{G,-2h}(G)$ commute with $J_L$ and have level $-2h-(-2h)=0$ \cite{AG}.
In the order filtration by group momenta, their symbols and derivatives are polynomial coordinates on the cotangent fibers and their jets in
the right-current frame. Hence the right currents generate a copy of the universal affine algebra $V^0(\fg)$ by PBW.
In this frame the left $G[[t]]$ action on the associated graded acts by translation on $J_\infty G$ and fixes the right-current coordinates.
Its invariants are exactly the polynomials in those coordinates and their jets, since $G[[t]]$ acts transitively on $J_\infty G$ by translation.
The leading symbol of every element of the left commutant is such an invariant. Lifting that polynomial by the right currents and inducting
on order gives $\Com(J_L,\cD^{\mathrm{ch}}_{G,-2h}(G))=V^0(\fg)$.
\item[(F4)] \emph{Fourier transform.} Use the Fourier transform $\mathfrak F$ of \cite[(5.8)--(5.11)]{ADS}, which exchanges $\beta$ and $\gamma$ with a sign and also
exchanges the two polarized fermion families. On either family of currents the label changes by $\xi\mapsto-\xi^{\mathsf T}=\xi$ in the
orthogonal representation. Thus $\mathfrak F$ fixes $A$, $B$ and $D$. The open set defined by the same rank condition in the dual coordinates
satisfies (A1) and (A2).
\item[(F5)] \emph{Faithfulness} \cite[Theorem 5.3(2)]{ADS}. Let $\phi\colon M\to M'$ be a morphism of modules of the type considered in \cite[\S5.3]{ADS}:
modules over the free-field commutant $\widetilde\cC$ with the two quasi-conformal structures of \cite[\S5.3]{ADS}, locally finite and with gradings bounded below, and
compatible with them. If $\phi$ becomes injective (resp. surjective) after localization to $D(f)$ and to the corresponding open set of the Fourier
dual chart, then $\phi$ is injective (resp. surjective).
\end{enumerate}

\subsubsection*{Step 2: localization}
Let $f$ be the pullback of $\bar f$ to $W_0$. We may shrink the principal open by replacing $f$ by $f f^{\mathrm c}$, where the second factor denotes coefficientwise complex conjugation of $f$ in the matrix coordinates. Thus we may take $f$ real for the two Fourier charts in (F5).
For every $s=f^n$, $n\geq0$, the OPE of the diagonal currents with $s$ is regular. Its possible simple pole is the infinitesimal action on the invariant function $s$.
The $B$-currents commute with functions, so the same regularity holds for $A=D-B$ and $P=rA-k_AB$. Hence $\Ld$, a multiple of $\no{DP}$, commutes with $s$ as well.

In the loop localization of \cite[\S3.1]{ADS}, denominators are products of the commuting operators $s_{(-1)}$ for $s=f^n$. Each denominator commutes with every mode of $D$ and $\Ld$. As $\widetilde\cA$ embeds into $\widetilde\cA_f$ by (F1), a fraction is annihilated by all nonnegative $D$-modes exactly when its numerator is. Thus
\[
 \Com(D,\widetilde\cA_f)=\widetilde\cC_f,\qquad
 \langle\Ld\rangle_{\widetilde\cC_f}=\big(\langle\Ld\rangle_{\widetilde\cC}\big)_f.
\]
The second equality follows by moving denominators through $\Ld_{(j)}$ in Lemma \ref{lem:ideal}. Cohomology localizes by (F1), so \eqref{eq:freecomparison} localizes to the comparison map for $\widetilde\cA_f$.

On the finite Galois \'etale cover of (F2), descent for the matter sheaf identifies $\widetilde\cA_f$ with the $\Gamma$-invariants of its pullback. The diagonal currents descend, so taking their commutant commutes with taking $\Gamma$-invariants. The relative complex descends in the same way, since the ghosts are constant and the relative conditions are equivariant. Averaging over $\Gamma$ commutes with the differential and is exact, hence identifies the cohomology downstairs with the invariant cohomology upstairs.

\subsubsection*{Step 3: the comparison map on the cover}
By (F2) and (F3), over $S$,
$$\widetilde\cC_S=\Com(J_L,\cD^{\mathrm{ch}}_{G,-2h}(G))\otimes\cM=V^0(\fg)\otimes\cM,\qquad \widetilde\cH_S=\C\otimes\cM,$$
and the comparison map is $\varepsilon\otimes\mathrm{id}$, where $\varepsilon\colon V^0(\fg)\to\C$ is the comparison map on the group factor.
Since $J_R^{[x,y]}=(J_R^x)_{(0)}J_R^y$ and zero products vanish in $\C$, $\varepsilon$ kills all right currents by $[\fg,\fg]=\fg$.
It is therefore the augmentation, and its kernel after tensoring with $\cM$ is
$\langle J_R\rangle\otimes\cM$, the ideal generated by the right currents. In particular the map on the cover is surjective. We show that
$$\langle\Ld\rangle_{V^0(\fg)\otimes\cM}=\langle J_R\rangle_{V^0(\fg)\otimes\cM},$$
which proves that $\widetilde\pi_S$ is an isomorphism. The inclusion $\subseteq$ holds by Lemma \ref{lem:exact}.

\emph{The auxiliary grading.} Give the group coordinates and the slice coordinates degree $0$, their momenta degree $1$, each fermion degree $\frac12$,
and let $\partial$ raise the degree by $1$. On $\widetilde\cA$ this is the grading in which $\gamma$ has degree $0$ and $\beta$ degree $1$. It is
preserved by the splitting and transfer of (F2). Indeed, these are built from coordinate changes of chiral differential operators, in which
coordinates are replaced by functions of coordinates, and the transfer uses a change of fermion frame by the group action.
The momentum substitutions are linear combinations of momenta with function coefficients, with corrections by fermion bilinears and terms
of the form $(\text{function})\cdot\partial(\text{function})$. These are the coordinate-change and transfer terms of (F2)
\cite[\S5.9]{AG}, \cite{GMS}. All such terms have degree one. In this grading $A$, $B$, $D$, $J_L$ and $J_R$ have degree one, and $\Ld$ has degree
two. Moreover, the transferred fermion current $B$ is a fermion bilinear with function coefficients, possibly plus a term of the form
$(\text{function})\cdot\partial(\text{function})$; it contains no group momentum.

\emph{The symbol.} Give $\cD^{\mathrm{ch}}_{G,-2h}(G)$ its order filtration by the number of group momenta, counting each derivative of a momentum as one factor. Put all of $\cM$ in order zero. The associated graded is
\[
 \mathcal O(J_\infty T^*G)\otimes\cM .
\]
Only the first factor is used for the symbol calculation. In the right-invariant frame its fiber coordinates are the symbols $\sigma(J_R^x)$ for a basis $x$ of $\fg$. These coordinates and their jets are polynomial variables over $\mathcal O(J_\infty G)$. In particular, the ordinary quadratic monomials in the undifferentiated coordinates are linearly independent over functions on $G\times S$. The symbols of the left and right currents are related by $\sigma(J_L^x)=-\sum_y(\Ad_g)_{yx}\,\sigma(J_R^y)$, where $g$ is the group coordinate.
By Lemma \ref{lem:Ldiag}(1), only $\frac r{2h(r+h)}\no{DD}$ contributes to the symbol of order two of $\Ld$, since $D=J_L$ and $B$ contains no group
momentum. Since the Casimir tensor is $\Ad$-invariant, this symbol is
$$\sigma_2(\Ld)=\frac r{2h(r+h)}\sum_i\sigma(J_R^{x_i})\sigma(J_R^{x^i}).$$

\emph{The degree-two component.} Grade $V^0(\fg)$ by its conformal weight, which equals the auxiliary degree, and $\cM$ by the auxiliary degree,
which is non-negative; the degree-zero part $\cM_{[0]}$ is the algebra of functions on $S$. Since $\Ld\in V^0(\fg)\otimes\cM$ has degree two,
$$\Ld=\Ld_{[2]}+\Ld_{[1]}+\Ld_{[0]},\qquad \Ld_{[d]}\in V^0(\fg)_d\otimes\cM_{[2-d]} .$$
Here $V^0(\fg)_2$ is spanned by the $\no{J_R^xJ_R^y}$ and the $\partial J_R^x$. Only $\Ld_{[2]}$ has terms with two group momenta, and comparing symbols
shows that its quadratic part is $\frac r{2h(r+h)}\sum_i\no{J_R^{x_i}J_R^{x^i}}\otimes1$, modulo terms $\partial J_R^x\otimes\varphi_x$ coming from the
antisymmetric parts $\no{J_R^xJ_R^y}-\no{J_R^yJ_R^x}=\partial J_R^{[x,y]}$ (there is no constant term, as the level is $0$). So
$$\Ld_{[2]}=\frac r{r+h}\,\omega_R\otimes1+\sum_x\partial J^x_R\otimes\varphi_x,\qquad \omega_R=\frac1{2h}\sum_i\no{J_R^{x_i}J_R^{x^i}},\quad\varphi_x\in\cM_{[0]} .$$
Here $\omega_R$ is the Sugawara vector of $V^0(\fg)$; its Sugawara denominator is $2h\neq0$.

\emph{Projections.} The operator $(\omega_R)_{(1)}\otimes1$ is the weight operator of $V^0(\fg)$, which acts semisimply, and
$\Ld_{[2]}=\frac12(\omega_R)_{(1)}\big((\omega_R)_{(1)}-1\big)\Ld$. This is a polynomial in a mode of an element of the algebra, so
$\Ld_{[2]}\in\langle\Ld\rangle$. Next, the horizontal right action $(J_R^x)_{(0)}$ acts on $V^0(\fg)_2\otimes\cM_{[0]}$ through the finite-dimensional
module $V^0(\fg)_2$, on which the Casimir operator $\sum_i(J^{x_i}_R)_{(0)}(J^{x^i}_R)_{(0)}$ is diagonalizable; its zero eigenspace is the space of
invariants. The projection onto it is a polynomial in this Casimir operator, hence preserves $\langle\Ld\rangle$. It fixes $\omega_R\otimes1$ and kills
$\partial J_R^x\otimes\varphi_x$, because the span of the $\partial J^x_R$ is the adjoint module, which has no invariants. Hence we get
$\frac r{r+h}\omega_R\otimes1\in\langle\Ld\rangle$. Since $r\neq0$, $\omega_R\in\langle\Ld\rangle$, and then $J_R^x=(\omega_R)_{(1)}J_R^x\in\langle\Ld\rangle$
for all $x$. 

\subsubsection*{Step 4: descent and globalization}
Over $D(\bar f)$, the comparison map from the commutant to cohomology is the $\Gamma$-invariant part of the corresponding map over $S$. An invariant class has an invariant preimage by averaging, so this map is surjective. Its kernel is
$\langle\Ld\rangle_{\widetilde\cC_S}\cap\widetilde\cC_f=\langle\Ld\rangle_{\widetilde\cC_f}$, by Lemma \ref{lem:projsimple}(1) with the averaging projection,
since $\Ld$ comes from $D(\bar f)$. So $\widetilde\pi_f$ is an isomorphism. By (F4), the Fourier transform fixes $L_A$, $L_B$, $L_D$, so $\Ld$,
and the same argument applies on the dual chart.

To apply (F5) to $\widetilde\pi$, give the source its quotient $\widetilde\cC$-module structure and the target its module structure by
restriction along the comparison map. The quasi-conformal actions are compatible with this map by \cite[Proposition 5.1]{ADS}. The two ambient
quasi-conformal structures of \cite[\S5.3]{ADS} make $A$, $B$ and $D$ primary of weight one.
By Lemma \ref{lem:Ldiag}(3), $\Ld$ is primary of weight two for both, so $\langle\Ld\rangle$ is stable under both quasi-conformal actions, and
$\widetilde\pi$ intertwines the induced actions on its source and target, whose gradings are locally finite and bounded below. Hence $\widetilde\pi$ is
an isomorphism.

\subsubsection*{Step 5: passage to $L_s(\osp_{a|2})$}
Tensor \eqref{eq:freecomparison} with the spectator $\cE(2s)$, and let $\fp=\fsp_{2s}$, acting through the diagonal currents of
$\cS(as)\otimes\cE(2s)$ at level $1-\frac a2$, with $1-\frac a2+h^\vee_\fp=s+2-\frac a2>0$. These currents commute with $A$, $B$, $D$, the ghosts and
the differential. We get an isomorphism
$$\big(\widetilde\cC\otimes\cE(2s)\big)/\langle\Ld\rangle\ \cong\ \widetilde\cH\otimes\cE(2s),$$
since $\Com\big(D,\widetilde\cA\otimes\cE(2s)\big)=\widetilde\cC\otimes\cE(2s)$ and the ideal generated by $\Ld$ in $\widetilde\cC\otimes\cE(2s)$ is
$\langle\Ld\rangle_{\widetilde\cC}\otimes\cE(2s)$. Let $e$ be the projection onto the generalized zero eigenspace of the $\fp$-Sugawara operator. By Lemma
\ref{lem:invariants}, $e$ is the functor of $\fp[t]$-invariants and is exact on these graded modules (all creation operators of the free fields
having positive weight, the graded pieces are finite-dimensional, and the horizontal $\fp$-action is locally finite and semisimple). The ideal
$\langle\Ld\rangle$ is stable under the $\fp$-currents, hence under $e$, and $e$ commutes with the comparison map, which is $\fp$-equivariant. Applying $e$:
\begin{itemize}
\item $e\big(\widetilde\cC\otimes\cE(2s)\big)=\Com\big(D,(\widetilde\cA\otimes\cE(2s))^{\fp[t]}\big)=\Com(D,\cV)=\mathring\cC$, by \eqref{eq:fft};
\item $e\big(\langle\Ld\rangle\big)=\langle\Ld\rangle_{\mathring\cC}$, by Lemma \ref{lem:projsimple}(1), since $\Ld\in\mathring\cC$;
\item $e\big(\widetilde\cH\otimes\cE(2s)\big)=\cH$, by the proof of Proposition \ref{prop:vanish}.
\end{itemize}
By exactness of $e$, \eqref{eq:comparison} is an isomorphism. This completes the proof of Theorem \ref{thm:kernel}.

\begin{remark}\label{rem:inputs}
The argument uses from the literature only the inputs (F1)--(F5) and the free field realization \eqref{eq:fft}. Among these, (F3) is the
statement that the commutant of the left currents in the chiral differential operators on $G$ is generated by the right currents, in the case where
the right currents have level $0$; it is the only input about chiral differential operators beyond their construction. The proof does not use the
uniqueness theorem of \cite{ACKL} or the trace identity: these enter only through the identification $\cB\cong\cW_\ell(\fso_{r+4},f_{\min})$ and
the simplicity of $\cB$, which give the maximality of the kernel. The simplicity of $\cH$ (Proposition \ref{prop:simple}) gives the maximality of
$\langle\Ld\rangle_{\mathring\cC}$ independently.
\end{remark}

\begin{cor}\label{cor:gen}
For even $r$ and $a\geq3$, the simple quotient $\cC/\langle\Ld\rangle$ of the $\fso_a$-coset is generated by its fields of weight $1$, $\frac32$ and $2$,
namely the currents of $\fsl_2\oplus\fso_r$, the fields $G$ and $T'$.
\end{cor}

\begin{proof}
This follows from Theorem \ref{thm:kernel}, Proposition \ref{prop:surj} and $\cB=\cD$.
\end{proof}

\begin{remark}\label{rem:C2}
Let $r\geq4$ be even and $a\geq3$. The weight-two space of $\cC$ is much larger than $\cB_2$, so $\langle\Ld\rangle$ is already large in weight two. In weight $2$, the
$O_a$-invariant part of $\cV$ has dimension $11+4\alpha+2\beta+\binom{\alpha+1}2$, where $\alpha=\dim\bigwedge^2\C^r$ and $\beta=\dim\Sym^2\C^r$. The
commutant is the kernel of $(D)_{(1)}$, which maps $O_a$-equivariantly to $\mathrm{Hom}_{O_a}\big(\bigwedge^2\C^a,\cV_1\big)$, a space of dimension $1+\beta$.
Hence we have $\dim\cC_2\geq\dim\cB_2+\beta$, and by Theorem \ref{thm:kernel}, $\dim\langle\Ld\rangle_2\geq\beta$. Indeed $\langle\Ld\rangle_2$ contains
$\Ld_{(1)}\cC_2$, and $\Ld_{(1)}=(L_A)_{(1)}+(L_B)_{(1)}$ on $\cC$ acts nontrivially on the extra fields, which involve the $\fso_a$-currents.
\end{remark}

\begin{remark}\label{rem:cosetcoset}
For even $r\geq4$, the coset of the $\fso_r$-currents also has a semi-infinite description. The $\fso_r$-currents act on the relative complex at the positive
level $a$. Lemma \ref{lem:invariants}, applied successively to the two commuting simple factors when $r=4$, shows that taking $\fso_r[t]$-invariants commutes with cohomology. Hence
$$\Com\big(L_a(\fso_r),\cW_\ell(\fso_{r+4},f_{\min})\big)\cong\Hrel{0}{L_s(\osp_{a|2})\otimes\cE_{a,r}}^{O_a/SO_a},$$
where $\cE_{a,r}=\Com\big(L_a(\fso_r),\cF(ar)\big)$.
Here $\cE_{a,r}$ is an extension of $L_r(\fso_a)$ (Howe duality), and the $\fso_a$-level of $L_s(\osp_{a|2})$ is $-2s=-2h-r$.
\end{remark}

\subsection{The case of odd $r$}\label{sec:odd}
Let $r\geq3$ be odd. Then $\fso_{r+4}$ is of type $B$, $\fg^\natural=\fsl_2\oplus\fso_r$, and the levels of $\cW_\ell(\fso_{r+4},f_{\min})$ are $K=s\in\frac12+\Z$
and $N=n$. The algebras $\cV$, $\mathring\cC$, $\cC$, $\cH$ and $\cB$ are defined, the diagonal level is again $-2h$, and Lemmas
\ref{lem:Ldiag} and \ref{lem:exact} hold in their respective ranges. The map $\pi\colon\cC\to\cB$ kills $\langle\Ld\rangle_\cC$ for $a\geq3$ and
$\langle H^T\rangle_{\mathring\cC}\cap\cC$ for $a=2$. The fields $J$, $G$ and $T$ are defined in $\cB$ as before, and $J$ and $G$ lie in the
image of $\pi$.

\begin{conj}\label{conj:odd}
Let $r\geq3$ be odd and $a=\ell+2\geq3$. Then:
\begin{enumerate}
\item $\Hrel{j}{\cV}=0$ for $j\neq0$, and $\cH$ is simple;
\item $\pi\colon\cC\to\cB$ is surjective, and its kernel is $\langle\Ld\rangle_\cC$, which is the maximal ideal of $\cC$;
\item $\cB=\cC/\langle\Ld\rangle\cong\cW_\ell(\fso_{r+4},f_{\min})$.
\end{enumerate}
\end{conj}

For $a=2$ and all $r\geq3$, Propositions \ref{prop:n2} and \ref{prop:heis} give (1) and surjectivity with invariant kernel $\langle
H^T\rangle_{\mathring\cC}\cap\cC$; Theorem \ref{thm:CthetaD} identifies the quotient. For $a=1$, i.e. $\ell=-1$, there is no cohomological
reduction and $\cB=\big(L_{r/2-1}(\osp_{1|2})\otimes
\cF(r)\big)^{\Z_2}$, which is isomorphic to $\cW_{-1}(\fso_{r+4},f_{\min})$ for all $r\geq3$ \cite{CFKLN}. For odd $r$ and $\ell\geq0$, the algebra $W=\cW_\ell(\fso_{r+4},f_{\min})$ is not lisse (cf.\ \cite{DM06}). Indeed, the degrees $t=L_0+\frac12H_0$ of the strong generators are nonnegative. For homogeneous $u,v$, every nonzero $u_{(-2)}v$ has degree $t(u)+t(v)+1$, so $C_2(W)\cap W[t=0]=0$. The degree-zero vectors $Y_{(-1)}^j\vac$ are all nonzero, since
\[
 X_{(1)}Y_{(-1)}^j\vac=j(K-j+1)Y_{(-1)}^{j-1}\vac,\qquad K=\ell+r/2\notin\Z .
\]
They have distinct conformal weights, hence their images in $W/C_2(W)$ are linearly independent. Since $s+2=\frac{r+2\ell+4}2$ has odd numerator and denominator $2$, the level $s$ is admissible for $\fsl_2$. We expect
$\cW_\ell(\fso_{r+4},f_{\min})$ to be quasi-lisse, and the Jordan block of Lemma \ref{lem:cas}, which does not depend on $s$, to produce logarithmic modules
in a suitable category of positive energy modules.

\subsubsection*{Where the method fails}
Each of the main steps of the proof for even $r$ uses that $s$ is an integer.
\begin{enumerate}
\item \emph{The affine input.} The realization \eqref{eq:fft} of $L_s(\osp_{a|2})$ as the commutant of $\fsp_{2s}$ needs $2s$ to be even. At half-integral $s$ the exponent in the integral-level generator $X_{(-1)}^{s+1}\vac$ is no longer an integer. The admissibility of the $\fsl_2$ level alone gives no presentation of the maximal ideal of $V^s(\osp_{a|2})$. The low-weight structure of the simple quotient and its Zhu algebra therefore need a separate argument.
\item \emph{Vanishing, simplicity and the kernel.} The proofs of Propositions \ref{prop:vanish} and \ref{prop:simple} and of Theorem \ref{thm:kernel} use
both \eqref{eq:fft} and a polarization of the fermions. For every odd $r$ and $a\geq3$ there is no $SO_a$-equivariant polarization of $\C^a\otimes\C^r$. Indeed, the standard $SO_a$-module $\C^a$ is irreducible, so every stable subspace is $\C^a\otimes S$ for some $S\subseteq\C^r$. Isotropy forces $S$ to be isotropic, of dimension at most $(r-1)/2$. Thus a stable isotropic subspace cannot have half the total dimension, even when $ar$ is even. For $a\geq3$ we do not know a substitute
for the free field algebra $\cS(as)\otimes\cE(2s)$. Note also that surjectivity of $\pi$ is not formal: a degree-zero cocycle need not be cohomologous
to an element of $\mathring\cC\otimes|0\rangle$.
\item \emph{The weight argument.} Since $\fsl_2$ is not integrable, $Y_{(-1)}$ is not nilpotent on the vacuum. So the twisted degree zero part of
$\cB$ is infinite-dimensional, and the bound $\tr_M\Omega_A\leq C(K)\dim M$ in Proposition \ref{prop:key}, which comes from integrability, is no
longer available.
\item \emph{The trace identity.} Theorem \ref{thm:traceid} is stated in \cite{Jin} for type $D$. A type $B$ analogue, for
$\cW^k(\fso_{2q+5},f_{\min})$, would be needed  with $\rho_B$ in place of $\rho_D$ in the estimate for $\Omega_D$.
\end{enumerate}
The identification of $\cD$ with a quotient of $\cW^\ell(\fso_{r+4},f_{\min})$ by Theorem \ref{thm:ACKL} should go through once the weight-two space of
$\cB$ is known. At $a=2$ the charged fermions give a lattice description of the full quotient before taking reflection invariants (Section
\ref{sec:level0}). For $a\geq3$, describing vertex generators of the relative cohomology remains a separate problem.

\section{Level zero and the charged fermion lattice}\label{sec:level0}

In this section $\ell=0$, so $a=n=2$, and $r\geq3$ is arbitrary. By Propositions \ref{prop:n2} and \ref{prop:heis}, $\cH\cong\Com(H^T,\cV)/\langle
H^T\rangle$ is simple and $\cB$ is its $\Z_2$-orbifold. For even $r$, Theorem \ref{thm:main} shows that $\cB\cong\cW_0(\fso_{r+4},f_{\min})$. Here we
give a proof using the charged fermion lattice and the conformal embedding of $\widehat{\fso}_r$ in $\widehat{\fsl}_r$. It applies to every integer $r\geq3$ and does not require integrability of the distinguished $\widehat{\fsl}_2$.

\subsection{Background}
\begin{lemma}\label{lem:twosubalgebras}
Let $D,E$ be vertex subalgebras of a vertex algebra and let $C$ be the vertex subalgebra they generate. Then
\[
 C=\mathrm{span}\{d_{(j)}u:\ d\in D,\ u\in E,\ j\in\Z\}.
\]
If an involution $\theta$ fixes $D$ pointwise and preserves $E$, then $E^\theta\subseteq D$ implies $C^\theta=D$.
\end{lemma}
\begin{proof}
Call the displayed span $S$. For fixed $u\in E$, weak associativity for the $D$-module containing $u$ shows that $\mathrm{span}\{d_{(j)}u\}$ is
stable under all $D$-modes. Explicitly, for $d,d'\in D$ choose $l$ with $d_{(j)}u=0$ for $j\ge l$. Taking coefficients in weak associativity as
in the proof of Lemma \ref{lem:ideal} expresses $d_{(m)}d'_{(n)}u$, modulo this span, as a finite sum of $d_{(m-i)}d'_{(n+i)}u$ with $i>0$.
Descending induction from $n\gg0$ proves stability. Translation preserves $S$ by the derivation rule. Skew-symmetry therefore identifies $S$ with
the span with $D$ and $E$ interchanged (both spans are translation stable). Thus $S$ is also stable under all $E$-modes. It contains the vacuum,
so it contains every iterated mode of the generators on the vacuum and equals $C$. Averaging gives $C^\theta=\mathrm{span}\{d_{(j)}u:d\in D,\
u\in E^\theta\}$. This equals $D$ when $E^\theta\subseteq D$.
\end{proof}
\subsubsection{The affine vertex superalgebra of $\osp_{2|2}$}\label{subsec:osp}
We fix generators of $V^k(\osp_{2|2})$ as follows. The even part is spanned by a Heisenberg field $J$ and $\fsl_2$-fields
$H,X,Y$; the odd part by $b,c,\bb,\bc$. The nonzero OPEs are
\begin{equation}\label{eq:ospOPE}
\begin{gathered}
J(z)J(w)\sim\tfrac k2(z-w)^{-2},\qquad H(z)H(w)\sim\tfrac k2(z-w)^{-2},\\ X(z)Y(w)\sim k(z-w)^{-2}+2H(w)(z-w)^{-1},\\
H(z)X(w)\sim X(w)(z-w)^{-1},\qquad H(z)Y(w)\sim-Y(w)(z-w)^{-1},\\
H(z)b(w)\sim\tfrac12b(w)(z-w)^{-1},\qquad H(z)c(w)\sim-\tfrac12c(w)(z-w)^{-1},\\
X(z)c(w)\sim-b(w)(z-w)^{-1},\qquad Y(z)b(w)\sim-c(w)(z-w)^{-1},\\
J(z)b(w)\sim\tfrac12\bb(w)(z-w)^{-1},\quad J(z)c(w)\sim\tfrac12\bc(w)(z-w)^{-1},\\
J(z)\bb(w)\sim-\tfrac12b(w)(z-w)^{-1},\quad J(z)\bc(w)\sim-\tfrac12c(w)(z-w)^{-1},\\
b(z)b(w)\sim\tfrac12X(w)(z-w)^{-1},\qquad c(z)c(w)\sim-\tfrac12Y(w)(z-w)^{-1},\\
b(z)c(w)\sim\tfrac k2(z-w)^{-2}+\tfrac12H(w)(z-w)^{-1},\\
b(z)\bc(w)\sim\tfrac12J(w)(z-w)^{-1},\qquad c(z)\bb(w)\sim-\tfrac12J(w)(z-w)^{-1},
\end{gathered}
\end{equation}
together with the same formulas for $\bb,\bc$ in place of $b,c$ (in the lines not involving $J$). In particular $(b,c)$ and $(\bb,\bc)$ are the two standard $\fsl_2$-doublets, and the bracket of $\fso_2=\C J$ rotates the pairs
$(b,\bb)$ and $(c,\bc)$.

The dual Coxeter number of $\osp_{2|2}$ is $1$ and its superdimension is $0$. A direct computation shows that the Sugawara
vector is
\begin{equation}\label{eq:sug}
L^{\osp}=\frac1{k+1}\Big(\no{JJ}+\no{HH}+\no{XY}-2\no{bc}-2\no{\bb\bc}\Big),\qquad c(L^{\osp})=\frac{k\cdot\mathrm{sdim}}{k+1}=0 .
\end{equation}
On the lowest weight space of a highest weight module, its zero mode acts by $\Omega/(2(k+1))$, where
\begin{equation}\label{eq:casimir}
\Omega=2J^2+2H^2+XY+YX+2(cb-bc)+2(\bc\bb-\bb\bc)\in U(\osp_{2|2})
\end{equation}
is the quadratic Casimir.

\subsubsection{Free fermions}
Let $\cF(2r)$ be generated by odd fields $\varphi_i,\psi_i$, $1\leq i\leq r$, with
$\varphi_i(z)\varphi_j(w)\sim\delta_{ij}(z-w)^{-1}\sim\psi_i(z)\psi_j(w)$ and $\varphi_i(z)\psi_j(w)\sim0$. Put
$$H^F=\tfrac12\sum_{i=1}^r\no{\varphi_i\psi_i},\qquad s_{ij}=\no{\varphi_i\varphi_j}+\no{\psi_i\psi_j},\qquad
\xi_{ij}=\no{\varphi_i\psi_j}+\no{\varphi_j\psi_i}.$$
Then $H^F(z)H^F(w)\sim-\frac r4(z-w)^{-2}$ and the $s_{ij}$ generate $L_2(\fso_r)$. Put $\chi_i^\pm=\varphi_i\mp i\psi_i$. The boson--fermion
correspondence \cite{KacVA} identifies $\cF(2r)$ with the integral lattice vertex superalgebra $V_{\Z^r}$. For the orthonormal basis
$u_1,\ldots,u_r$, the $\chi_i^\pm$ are nonzero scalar multiples of $e^{\pm u_i}$, with cocycles chosen consistently. The charge of $e^\beta$ for
$2iH^F_{(0)}$ is $|\beta|=\sum_i\beta_i$. The traceless currents generate $E=V_{A_{r-1}}=L_1(\fsl_r)$, where
$A_{r-1}=\{\beta\in\Z^r:|\beta|=0\}$. Together with $H^F$ they contain the full lattice Heisenberg space. We have
\begin{equation}\label{eq:fermionorbifold}
\cF(2r)^{SO_2}=\cH^F\otimes E,\qquad
E=L_2(\fso_r)\oplus L_2(\fso_r)(2\varepsilon_1).
\end{equation}
Here the second summand has finite top $\Sym^2_0\C^r$, the traceless symmetric tensors. For $r\geq5$ the second identity is the vacuum branching
rule for the conformal embedding \cite[Proposition 3.3(1)]{MZ}. At $r=4$ the two level-two $\widehat{\fsl}_2$ factors have total central charge
$3$, equal to that of $E$. Unitarity gives conformality, since the difference of the Sugawara vectors has norm zero. The integrable labels of
each factor are $0,1,2$ with conformal weights $0,3/16,1/2$. Complete reducibility and integrality of the weights in $E$ leave only the pairs
$(0,0)$ and $(2,2)$. Their multiplicities are one by the vacuum space and the weight-one decomposition $\fsl_4=\fso_4\oplus\Sym^2_0\C^4$. This
proves \eqref{eq:fermionorbifold} at $r=4$. For $r=3$ the half-trace convention gives the embedding $L_4(\fsl_2)\subset L_1(\fsl_3)$. Both central charges are $2$, so the same unitarity argument gives conformality. Among the integrable labels $0\leq j\leq4$, only $0$ and $4$ have integral conformal weight $j(j+2)/24$, equal to $0$ and $1$, respectively. The vacuum space and $\fsl_3=\fso_3\oplus\Sym^2_0\C^3$ give multiplicity one for both. The label $4$ is $2\varepsilon_1$ in the orthogonal notation.

The reflection $\theta$ negates $\varphi_i$ and fixes $\psi_i$. It fixes $s_{ij}$ and negates the traceless combinations of $\xi_{ij}$, which
span the top of the second summand. It therefore acts by $-1$ on that whole summand, and $E^\theta=L_2(\fso_r)$.
\subsubsection{Vertex generators of the Heisenberg quotient}
\begin{lemma}\label{lem:projection}
In the setting of Lemma \ref{lem:simplicity}, take $e$ isotropic with $(h,e)=1$, put $\cA=\ker h_{(0)}$ and $A=\Com(h,V)$. Suppose $\cA$ is
generated as a vertex algebra by $h,e$ and a set $S\subset A$ such that, for each $s\in S$, $e_{(0)}s=t_s s$ and $e_{(m)}s=0$ for $m>0$. Then the
images of $S$ generate $A/\langle h\rangle_A$ as a vertex algebra.
\end{lemma}
\begin{proof}
Let $P$ be the vertex subalgebra generated by $S$, so $P\subseteq A$. All iterated modes of $h,e,S$ on the vacuum span $\cA$. The commutator formula gives
\[
 [h_{(m)},s_{(j)}]=0,\qquad [e_{(m)},s_{(j)}]=t_s s_{(m+j)}
 \qquad(m,j\in\Z).
\]
Move creation modes of $h,e$ to the left and nonnegative Heisenberg modes to the right, where they kill the vacuum. Every commutator either is
scalar or shortens the word. Thus $\cA$ is spanned by products of negative Heisenberg modes applied to $P$. By \eqref{eq:Fockdecomp} and
\eqref{eq:Adecomp}, as vector spaces $\cA=\C[e_{(-1)},e_{(-2)},\ldots]\otimes A$. Projecting onto the constant term in these $e$-oscillators
gives $A=P+\sum_{m\geq1}h_{(-m)}A$. The sum is exactly $\langle h\rangle_A$ by Lemma \ref{lem:simplicity}.
\end{proof}
\subsection{The vertex algebra $\cC_0$}\label{sec:C}
Throughout this section $r\geq3$ is an arbitrary integer and
$$k=s=\frac r2,\qquad \kappa=\frac r4,\qquad \cV=L_k(\osp_{2|2})\otimes\cF(2r).$$
So $k$ denotes the level of $\osp_{2|2}$ here, while the minimal $\cW$-algebra has level $0$. The conformal vector of $\cV$ is
$L^\cV=L^{\osp}+L^\cF$, where $L^\cF$ is the standard conformal vector of $\cF(2r)$, so that $\varphi_i,\psi_i$ have weight $\frac12$. Then $J$ and
$H^F$ are primary of weight one, with $J_{(1)}J=\kappa$ and $H^F_{(1)}H^F=-\kappa$. Put
$$H^T=J+H^F,\qquad H^\perp=J-H^F,$$
so that $H^T_{(1)}H^T=0$, $H^T_{(1)}H^\perp=2\kappa=\frac r2$, and $H^T_{(0)}H^\perp=0$. Define
$$\cC_0=\Com(H^T,\cV)/\langle H^T\rangle\ \cong\ \cH .$$
The isomorphism with $\cH=\Hrel{0}{\cV}$ is Proposition \ref{prop:n2}. Here and below $\langle H^T\rangle$ is taken inside $\Com(H^T,\cV)$.

\subsubsection{Simplicity and the $O_2$-action}
By Proposition \ref{prop:heis}, $\cC_0$ is simple and $\langle H^T\rangle$ is the unique maximal graded ideal of $\Com(H^T,\cV)$. The zero modes $J_{(0)}$ and
$H^F_{(0)}$ act semisimply: $J_{(0)}$ rotates the pairs $(b,\bb)$, $(c,\bc)$ with eigenvalues $\pm\frac i2$, and $H^F_{(0)}$ rotates the pairs
$(\varphi_i,\psi_i)$ with eigenvalues $\pm\frac i2$.

Let $\theta$ be the automorphism of $\cV$ defined by
$$\theta:\quad \bb\mapsto-\bb,\ \ \bc\mapsto-\bc,\ \ J\mapsto-J,\ \ \varphi_i\mapsto-\varphi_i,$$
and fixing $b,c,H,X,Y$ and the $\psi_i$. It is an automorphism of \eqref{eq:ospOPE} and of $\cF(2r)$, and
$\theta(H^T)=-H^T$. Together with the $SO_2$-action generated by $J_{(0)}+H^F_{(0)}$ it generates an action of $O_2$ on
$\cV$, which preserves $\Com(H^T,\cV)$ and $\langle H^T\rangle$ and hence acts on $\cC_0$. By Lemma \ref{lem:projsimple},
$\cC_0^{\Z_2}$ is simple, where $\Z_2=\langle\theta\rangle$. Note that on $\Com(H^T,\cV)$ the zero modes $J_{(0)}$ and $-H^F_{(0)}$
agree. The diagonal $SO_2$ acts trivially on the commutant. The residual charge decomposition of $\cC_0$ is given by $2iJ_{(0)}$.

\subsubsection{Decomposition and the conformal vector}
Write $Q=2iJ_{(0)}$; on $L_k(\osp_{2|2})$ it has integer eigenvalues ("charge"), with $b\pm i\bb$ and $c\pm i\bc$ of charge
$\pm1$. Decompose
$$L_k(\osp_{2|2})=\bigoplus_{n\in\Z}\cH^J_n\otimes M_n,\qquad \cF(2r)=\bigoplus_{n\in\Z}\cH^{F}_{n}\otimes N_n,$$
where $\cH^J_n,\cH^F_n$ are Fock modules of the Heisenberg algebras generated by $J$ and $H^F$, $M_n$ is the space of
$J$-highest-weight vectors of charge $n$, and $N_n=L_1(\fsl_r)(\omega_{n\bmod r})$ is the space of $H^F$-highest-weight vectors of
$H^F$-charge $n$ (for the charge normalized so that the fermions have charge $\pm1$). Here $\omega_j$ is the $j$th fundamental
weight of $\fsl_r$ for $1\leq j<r$, and $\omega_0=0$. In the notation of the proof of
Lemma \ref{lem:simplicity}, $\Omega_{th}$ is $M_n\otimes N_{-n}$ for the appropriate $n$, so
\begin{equation}\label{eq:Cdecomp}
\cC_0\cong\bigoplus_{n\in\Z}V_n,\qquad V_n=M_n\otimes N_{-n},\qquad V_0=M_0\otimes L_1(\fsl_r),
\end{equation}
where $M_0=\Com(\cH^J,L_k(\osp_{2|2}))$. The residual operator $2iJ_{(0)}$ has charge $n$ on $V_n$, and $\theta(V_n)=V_{-n}$.

\begin{prop}\label{prop:conformal}
Let
$$T=L^{M_0}+L^{\fso_r},\qquad L^{M_0}=L^{\osp}-\tfrac1{2\kappa}\no{JJ}=\frac1{k+1}\big(\no{HH}+\no{XY}-2W^0\big),$$
where $L^{\fso_r}$ is the Sugawara vector of $L_2(\fso_r)$ and
$$W^0=\no{bc}+\no{\bb\bc}+\tfrac1{2k}\no{JJ}.$$
Then $T\in\Com(H^T,\cV)$, $\theta(T)=T$, and the image of $T$ in $\cC_0$ is a conformal vector of central charge $r-2$ whose
$L_0$-grading agrees with the grading inherited from $L^\cV$. More precisely,
\begin{equation}\label{eq:LvsT}
L^\cV=T+\tfrac2r\no{H^TH^\perp}.
\end{equation}
\end{prop}

\begin{proof}
The formula for $L^{M_0}$ follows from \eqref{eq:sug}, since $\frac1{k+1}(1+\frac1k)=\frac1k=\frac1{2\kappa}$. As the
Sugawara vector of the Heisenberg algebra $\cH^J$ is $\frac1{2\kappa}\no{JJ}$, the field $L^{M_0}$ commutes with $J$. Similarly
$L^\cF=-\frac1{2\kappa}\no{H^FH^F}+L^{\fsl_r}$, and $L^{\fsl_r}=L^{\fso_r}$ because $L_2(\fso_r)\subseteq L_1(\fsl_r)$ is a conformal
embedding. Hence
$$L^\cV=T+\tfrac1{2\kappa}\big(\no{JJ}-\no{H^FH^F}\big)=T+\tfrac1{2\kappa}\no{H^TH^\perp},$$
using $J=\frac12(H^T+H^\perp)$ and $H^F=\frac12(H^T-H^\perp)$. This proves \eqref{eq:LvsT}, and $T$ commutes with $H^T$ since $L^{M_0}$
commutes with $J$ and $L^{\fso_r}$ commutes with $H^F$.

For $a\in\Com(H^T,\cV)$ and $n\geq0$,
$$\no{H^TH^\perp}_{(n)}a=\sum_{j\geq0}H^T_{(-1-j)}H^\perp_{(n+j)}a+\sum_{j\geq0}H^\perp_{(n-1-j)}H^T_{(j)}a=\sum_{j\geq0}H^T_{(-1-j)}H^\perp_{(n+j)}a .$$
For $p\geq0$ we have $[H^T_{(m)},H^\perp_{(p)}]=m\,\frac r2\,\delta_{m+p,0}=0$ when $m\geq0$, so $H^\perp_{(p)}a\in\Com(H^T,\cV)$, and therefore
$\no{H^TH^\perp}_{(n)}a\in\langle H^T\rangle$. Thus $T_{(n)}$ and $L^\cV_{(n)}$ agree on $\cC_0$ for $n\geq0$; in particular $T_{(0)}=\partial$
and $T_{(1)}=L^\cV_0$ on $\cC_0$. The central charge of $T$ is $c(M_0)+c(L_2(\fso_r))=(0-1)+(r-1)=r-2$.
\end{proof}

\begin{prop}\label{prop:weights}
\begin{enumerate}
\item The $L_0$-weights of $V_n$ lie in $\frac n2+\Z$. The lowest weight of $V_{\pm1}$ is $\frac32$ and the lowest weight of
$V_{\pm2}$ is $3$; all weights of $V_n$ with $|n|\geq3$ are $\geq\frac{11}2$.
\item $(\cC_0^{\Z_2})_1=\fsl_2\oplus\fso_r$, spanned by $H,X,Y$ and the $s_{ij}$.
\item $(\cC_0^{\Z_2})_{3/2}$ is $2r$-dimensional, spanned by the even fields
$$A_{c,i}=\no{c\psi_i}+\no{\bc\varphi_i},\qquad A_{b,i}=\no{b\psi_i}+\no{\bb\varphi_i},\qquad 1\leq i\leq r,$$
which transform as $\C^2\otimes\C^r$ under $\fsl_2\oplus\fso_r$.
\item $(\cC_0^{\Z_2})_2$ is spanned by $W^0$, $T$ and normally ordered polynomials in the fields of weight one.
\end{enumerate}
\end{prop}

\begin{proof}
(1) Proposition \ref{prop:conformal} identifies the grading with the ambient one. A charge-$n$ affine PBW monomial needs at least $|n|$ odd
currents, and a charge-$-n$ fermion monomial at least $|n|$ fermions. Hence the total weight is at least $3|n|/2$ and belongs to $n/2+\Z$. At
$|n|=3$ at least one current costs weight two, since there are only two charge-$+1$ odd generators and two charge-$-1$ odd generators at mode
$-1$. At $|n|=1$ the bound is attained by a charged current times an oppositely charged fermion. Write $x^\pm=x\pm i\bar x$ for $x=b,c$. At
charge $2$ the state $b^+_{(-1)}c^+$ is nonzero: applying $b^-_{(1)}$ gives $-(k+1)b^+$ by \eqref{eq:ospOPE}. It is $J$-highest, since the
same-sign brackets vanish. Tensoring it with the product of two distinct charge-$-1$ fermions gives a simultaneous Heisenberg highest vector of
weight three, which survives by \eqref{eq:Adecomp}. Reflection gives the other sign.

(2) By (1), only $V_0$ contributes in weight one, and $(V_0)_1=\fsl_2\oplus\fsl_r$. The automorphism $\theta$ fixes $\fsl_2$, and on
$\fsl_r=\fso_r\oplus\Sym^2_0\C^r$ it fixes $\fso_r$ and negates the traceless part of the $\xi_{ij}$.

(3) By (1), $(\cC_0)_{3/2}$ is the lowest space of $V_1\oplus V_{-1}$. Its basis consists of the charge-balanced products $\no{x^+\chi_i^-}$ and
$\no{x^-\chi_i^+}$ for $x=b,c$ and $1\le i\le r$. They are simultaneous Heisenberg highest vectors. Their differences are $2i A_{x,i}$ and their
sums are $2B_{x,i}$. The reflection fixes the $A_{x,i}$ and negates
$$B_{c,i}=\no{c\varphi_i}-\no{\bc\psi_i},\qquad B_{b,i}=\no{b\varphi_i}-\no{\bb\psi_i}.$$

(4) By (1), weight two of $\cC_0$ lies in $V_0=M_0\otimes L_1(\fsl_r)$. The weight-two space of $M_0$ is spanned by normally ordered
quadratics in $H,X,Y$, their first derivatives, and by the four fields
\begin{equation}\label{eq:wt2}
\begin{gathered}
W^0=\no{bc}+\no{\bb\bc}+\tfrac1{2k}\no{JJ},\qquad V^0=\no{b\bc}-\no{\bb c}-\tfrac1k\no{JH}-\tfrac12\partial J,\\
C^0=\no{c\bc}+\tfrac1{2k}\no{JY},\qquad B^0=\no{b\bb}-\tfrac1{2k}\no{JX},
\end{gathered}
\end{equation}
which are the coset corrections of the $\fso_2$-invariant bilinears in the odd currents. $\theta$ fixes $W^0$ and negates
$V^0,C^0,B^0$. By \eqref{eq:fermionorbifold}, $L_1(\fsl_r)^\theta=L_2(\fso_r)$, which in weight two is spanned by derivatives and quadratics in the
$s_{ij}$ (including $L^{\fso_r}$). Finally, $T$ is expressed through $W^0$ and quadratics in the currents by Proposition
\ref{prop:conformal}.
\end{proof}

\subsubsection{Generation by charged fields}
\begin{prop}\label{prop:stronggen}
The vertex algebra $\cC_0$ is generated by $H,X,Y$, $E=L_1(\fsl_r)$ and the mixed fields $\no{x^\pm\chi_i^\mp}$ for $x=b,c$ and $1\le i\le r$. Equivalently, it is generated by $E$, $H,X,Y$ and the reflection-invariant fields $A_{x,i}$.
\end{prop}
\begin{proof}
Set $h=H^T$, $e=H^\perp/(2\kappa)$ and $\cA=\ker h_{(0)}$ in $\cV$. Let $K$ be the vertex subalgebra generated by $h,e$, the three $\fsl_2$
currents, $E$, and the indicated mixed fields. All are in $\cA$. The fields $h,e$ span $J,H^F$, so $K$ contains every lattice Heisenberg field.
It also contains $\mathbf1\otimes e^\lambda$ for every $\lambda\in A_{r-1}$.

For each homogeneous affine PBW word $v$ of charge $q$ we claim $v\otimes e^\beta\in K$ whenever $|\beta|=-q$. At length zero this is the
preceding lattice assertion. Suppose the claim holds for $v$ and let $y$ be an affine generating current of charge $p\in\{0,1,-1\}$ in the
complex basis. For a target exponent $\gamma$ with $|\gamma|=-q-p$, take $\alpha=-p u_1$ and $\beta=\gamma-\alpha$. Then $y\otimes e^\alpha\in K$
by construction and $v\otimes e^\beta\in K$ by induction. The lattice vertex operator formula gives
\[
\begin{split}
Y(y\otimes e^\alpha,z)(v\otimes e^\beta)
={}&c_{\alpha,\beta,v}\,z^{(\alpha,\beta)}
 \exp\!\left(\sum_{m\geq1}\frac{z^m}{m}\alpha_{(-m)}\right)
 \big(Y(y,z)v\otimes e^\gamma\big),
\end{split}
\]
where the nonzero scalar incorporates the cocycle and tensor-product sign, and the oscillators act on the lattice factor. The coefficients on the
left belong to $K$. After removing the displayed scalar and power of $z$, apply the inverse exponential. Each coefficient of the inverse is a
polynomial in creation modes of Heisenberg fields of $K$. Lower truncation makes each resulting coefficient a finite sum. This proves
\[
 (y_{(j)}v)\otimes e^\gamma\in K\qquad\text{for every }j\in\Z.
\]
In particular it proves the induction step for every negative mode. The PBW words span the simple affine quotient, and lattice oscillators
applied to the $e^\gamma$ span the fermion space. Thus $K=\cA$. This argument includes arbitrary orders of differentiation.

The copy of $E$ embeds in $\cC_0$ by the oscillator-free description \eqref{eq:Cdecomp}. The currents of $E$, $H,X,Y$ and the complex mixed
fields satisfy the hypotheses on $S$ in Lemma \ref{lem:projection}. Indeed the mixed fields pair opposite charges, have no positive $J$- or
$H^F$-modes, and are eigenvectors for both zero modes. The other fields commute with both Heisenberg currents. The lemma proves the first
assertion. For the second, fix $i$ and choose $j\ne i$. The Cartan zero mode of $u_i-u_j$ in $E$ acts with opposite eigenvalues $-1,+1$ on
$\no{x^+\chi_i^-}$ and $\no{x^-\chi_i^+}$. Their difference is $2iA_{x,i}$, so applying this zero mode gives their sum up to sign. Both fields
therefore lie in the subalgebra generated by $E$ and $A_{x,i}$.
\end{proof}
\subsection{The subalgebra $\cD$ is a quotient of $\cW^0(\fso_{r+4},f_{\min})$}\label{sec:D}

\begin{thm}\label{thm:D}
Let $\cD\subseteq\cC_0^{\Z_2}$ be the vertex subalgebra generated by $H,X,Y$, the $s_{ij}$, the fields $A_{c,i},A_{b,i}$, and $T$. Then
$\cD$ is strongly generated by these fields and $\cD$ is a homomorphic image of $\cW^0(\fso_{r+4},f_{\min})$.
\end{thm}

\begin{proof}
The generators of weights $1$ and $\frac32$ are primary for $T$: the currents are primary for their respective conformal vectors, and the mixed
fields are in the lowest spaces of $V_1\oplus V_{-1}$. Their singular products with $T$ are consequently derivatives or scalar multiples of the
generators. The $T,T$ OPE is Virasoro. Every singular product of two remaining generators has weight at most $2$ and is fixed by $\theta$.
Proposition \ref{prop:weights} puts all these products in the normally ordered span of the listed generators, since Proposition
\ref{prop:conformal} expresses $W^0$ through $T$ and current quadratics. OPE closure therefore gives strong generation.

The affine levels are $r/2$ and $2$, and $T$ has central charge $r-2=c(0)$ by Proposition \ref{prop:conformal}. The $2r$ fields $A_{x,i}$
transform as $\C^2\otimes\C^r$ and are affine primary, since the positive current modes lower weight within $V_1\oplus V_{-1}$. Their third-order
pairing contracts the double pole of the odd affine currents with the simple pole of the fermions. With the order of factors in Proposition \ref{prop:weights}, \eqref{eq:ospOPE} gives
\[
 (A_{b,i})_{(2)}A_{c,j}=-k\delta_{ij}\vac,\qquad
 (A_{c,i})_{(2)}A_{b,j}=k\delta_{ij}\vac .
\]
Indeed, each of the two fermion contractions crosses one odd affine current. The pairing vanishes on two $A_b$ fields or two $A_c$ fields. It is therefore nondegenerate. As
$p(0)=r\ne0$, it remains to check the weight-two pairing for Theorem \ref{thm:ACKL}.

The level-two orthogonal affine factor has nondegenerate weight-two pairing, including at $r=3$ where its standard $\fsl_2$ level is four.
For the other factor, put $K=r/2>1$. The universal $\fsl_2$ affine weight-two space splits under the horizontal action as
$V_2\oplus V_4\oplus V_0$, coming from the derivatives and the symmetric square of the currents. The pairings on these summands are
nonzero: the derivatives are detected by the second current modes, $Y_{(1)}^2X_{(-1)}^2\vac=2K(K-1)\vac$ detects the $V_4$ summand,
and the Sugawara vector has nonzero central charge $3K/(K+2)$. Thus the weight-two pairing stays nondegenerate in the affine image.
The cross products of the two weight-one current spaces have the tensor product pairing. By Proposition \ref{prop:weights},
the remaining direction is $T$ minus the sum of the two affine Sugawara vectors. It commutes with the currents and has central charge
$-1-3K/(K+2)\ne0$. This gives the required nondegeneracy and proves the asserted surjection.
\end{proof}

\subsection{The equality $\cC_0^{\Z_2}=\cD$}\label{sec:CthetaD}

\begin{thm}\label{thm:CthetaD}
For every integer $r\geq3$, $\cC_0^{\Z_2}=\cD$. Consequently $\cC_0^{\Z_2}\cong\cW_0(\fso_{r+4},f_{\min})$.
\end{thm}

\begin{proof}
Proposition \ref{prop:stronggen} gives that $\cD$ and $E$ generate $\cC_0$ as a vertex algebra. The reflection fixes $\cD$ pointwise, and
\eqref{eq:fermionorbifold} gives $E^\theta=L_2(\fso_r)\subseteq\cD$. Lemma \ref{lem:twosubalgebras} now gives $\cC_0^\theta=\cD$. Explicitly,
averaging a spanning mode product $d_{(j)}u$ replaces $u\in E$ by $(u+\theta u)/2\in L_2(\fso_r)$ for every $j\in\Z$. The orbifold is simple by
Proposition \ref{prop:heis}, so Theorem \ref{thm:D} identifies it with the simple quotient $\cW_0(\fso_{r+4},f_{\min})$.
\end{proof}

We record also the strong generation of the full algebra $\cC_0$ by its fields of weight at most two. Take the strong generators of $\cD$ in
Theorem \ref{thm:D} and a homogeneous basis of the reflection-odd subspace of weights at most two. They generate $\cC_0$ by Proposition
\ref{prop:stronggen}. Singular products of two odd generators are in $\cD$ by Theorem \ref{thm:CthetaD}. For mixed products, a current gives
weight at most two. For $T$, its zeroth product is a derivative and the higher products have weight at most two. For $A_{x,i}$ the only remaining
weight is $5/2$.

By \eqref{eq:Cdecomp} and Proposition \ref{prop:weights}, weight $5/2$ occurs only in $V_1\oplus V_{-1}$, one grade above their tops. In charge
$\pm1$, affine weight two is spanned by $\partial x^\pm$, $\no{Jx^\pm}$ and $\no{Zx^\pm}$, where $Z=H,X,Y$. Projecting onto $J$-highest vectors
kills $\no{Jx^\pm}$, keeps $\no{Zx^\pm}$ and sends $\partial x^\pm$ to $L^{M_0}_{-1}x^\pm$, by the Heisenberg Sugawara formula. In $N_{\mp1}$,
grade one above the top is spanned by modes $u_{(-1)}$ of $\fsl_r$-currents on the top, by affine PBW. Finally $L^{M_0}_{-1}\otimes1$ on
$V_{\pm1}$ is total translation minus $1\otimes L^{\fsl_r}_{-1}$. Thus weight $5/2$ is spanned by derivatives of the mixed top and by normally
ordered products of weight-one currents with that top. This proves closure of all singular products in the strong span. Using \eqref{eq:wt2}, the
resulting strong generators can be taken to be $H,X,Y$, the currents of $E$, the $A_{x,i},B_{x,i}$, and $W^0,V^0,C^0,B^0$.
\begin{cor}\label{cor:level0}
For every integer $r\geq3$, $\cH=\Hrel{0}{L_{r/2}(\osp_{2|2})\otimes\cF(2r)}$ is simple, $\Hrel{j}{\cV}=0$ for $j\neq0$, and
$$\cB=\cH^{\Z_2}\cong\cW_0(\fso_{r+4},f_{\min}).$$
The map $\pi\colon\cC\to\cB$ of Section \ref{sec:coset} is surjective. Its kernel is $\langle H^T\rangle_{\mathring\cC}\cap\cC=\sum_{m\geq1}H^T_{(-m)}\mathring\cC^-$, the unique maximal graded ideal of $\cC$.
\end{cor}

\begin{proof}
Combine Theorem \ref{thm:CthetaD} with Propositions \ref{prop:n2} and \ref{prop:heis}, and take $\Z_2$-invariants using Lemma \ref{lem:projsimple}.
\end{proof}

For even $r$ this recovers the case $\ell=0$ of Theorems \ref{thm:main} and \ref{thm:kernel}. For odd $r$ this proves the level-zero analogue of Conjecture \ref{conj:odd}, whose statement concerns positive levels.

\begin{cor}\label{cor:coset}
Let $r\geq3$, $k=r/2$, and let $\sigma$ denote the reflection of one coordinate of $\C^r$. There is a proper conformal inclusion
\[
 \Com(\cH^J,L_k(\osp_{2|2}))^{\langle\theta\rangle}
 \ \subsetneq\ \Com(L_2(\fso_r),\cW_0(\fso_{r+4},f_{\min}))^{\langle\sigma\rangle}.
\]
The algebra on the left is not lisse.
\end{cor}

\begin{proof}
In \eqref{eq:Cdecomp}, $M_0^\theta\otimes\vac$ commutes with $L_2(\fso_r)$ and is fixed by $\sigma$, which acts on the fermion columns. This action agrees with the orthogonal action on the generators in Theorem \ref{thm:D}. The conformal vector of the coset is $T-L^{\fso_r}=L^{M_0}$.

Every positive charge occurs in $L_k(\osp_{2|2})$. Indeed, take $b^+=b+i\bb$, $c^-=c-i\bc$ and put $\lambda\vac=c^-_{(1)}b^+$. By \eqref{eq:ospOPE}, $\lambda\ne0$. For every nonzero homogeneous $v$ and all sufficiently large integers $m$, the mode supercommutator gives
\[
 c^-_{(m)}b^+_{(-m)}v=(c^-_{(0)}b^+)_{(0)}v+m\lambda v .
\]
The right side can vanish for at most one $m$. Applying $b^+_{(-m)}$ therefore increases the charge by one for a suitable $m$. Induction from the vacuum gives all positive charges. A vector of least affine degree in a fixed charge is $J$-highest, so $M_n\ne0$ for all $n>0$.

Choose $0\ne v\in M_{2r}$ and put $\delta=\sum_i u_i$. The balanced vector $z=v\otimes e^{-2\delta}$ survives in $V_{2r}$ by \eqref{eq:Cdecomp}. Its lattice exponent is orthogonal to $A_{r-1}$, so $z$ commutes with $E$ and hence with $L_2(\fso_r)$. On $e^\beta$, reflection of the first fermion column acts by $(-1)^{(u_1,\beta)}$, since it negates both charged fermions of that column. It fixes $z$ and commutes with $\theta$. Thus $z+\theta z$ belongs to the stated coset orbifold. Its two nonzero components have charges $2r$ and $-2r$, so it lies outside $M_0^\theta$. In particular the two algebras differ in graded dimension, since every conformal-weight space is finite-dimensional.

Finally, let $d_n$ be the least affine degree at charge $n>0$. On $M_n$ the Heisenberg Sugawara energy is $-n^2/(4k)$, since $2iJ_{(0)}=n$ and $J_{(1)}J=k/2$. As a module for $M_0^\theta$, $M_n$ therefore has lowest conformal weight $d_n+n^2/(4k)$ and finite-dimensional graded pieces. These lowest weights are unbounded since $d_n\geq0$. The class of the conformal vector in the Zhu algebra acts on each nonzero lowest space by the corresponding scalar \cite{Zhu}. It cannot satisfy a nonzero polynomial. The Zhu algebra is therefore infinite-dimensional, which rules out $C_2$-cofiniteness.
\end{proof}

\appendix
\section{Ordinary modules for $r=4$ at levels zero and one}\label{app:tables}

We carried out the construction of Theorem \ref{thm:construction} for $r=4$, where $\fg^\natural=\fsl_2\oplus\fso_4=\fsl_2^{\oplus3}$, and
$\ell=0,1$. The computation has three steps.
\begin{enumerate}
\item \emph{Lie superalgebra side.} We computed the finite-dimensional irreducible $\osp_{n|2}$-module $U$ of integral highest weight $(A,\lambda)$
(Dynkin label $A\leq s$ for $\fsl_2$, $\fso_n$-weight $\lambda$). We use the Borel with positive even roots $2\delta$ and the standard positive roots of $\fso_n$, and with all odd roots having positive $\delta$-coefficient declared positive. We take the highest vector even. We took $|\lambda|\leq6$ for $n=2$ and $0\leq\lambda\leq8$ for $n=3$. Each $U$ was computed exactly, as the quotient of the Verma module
by its maximal submodule, weight space by weight space. We then computed its Casimir $C_\fg(U)$ and its decomposition under $\fsl_2\times O_n$.
\begin{itemize}
\item For $n=3$, $O_3=SO_3\times\{\pm1\}$, and $-1$ acts by $\epsilon(-1)^{p}$ on vectors of parity $p$; the two choices of $\epsilon$ are denoted $U^\pm$.
\item For $n=2$ and $\lambda\neq0$ we used $U\oplus U^\tau$, where $\tau$ is a reflection (denoted $U^{\pm}$ in the table). For $\lambda=0$ the superscript gives the sign of $\tau$ on the highest vector.
\end{itemize}
\item \emph{Fermion side.} In $\cF(nr)$ up to weight $3$, we determined for each $O_n$-type $\sigma$ occurring in that range the lowest weight $w_\sigma$ at which it
occurs, and the space $T_\sigma$ of vectors there that are singular for $\widehat{\fso}_n$ and $\widehat{\fso}_4$. For $n=3$ the types with nonzero $T_\sigma$ in this range give the level-rank pairs
$$(0,+)\leftrightarrow(0,0),\ (1,-)\leftrightarrow(1,1),\ (1,+)\leftrightarrow(2,2),\ (2,+)\leftrightarrow(2,0)\oplus(0,2),\ (0,-)\leftrightarrow(3,3),$$
$$(2,-)\leftrightarrow(3,1)\oplus(1,3),\ (3,-)\leftrightarrow(1,1),\ (3,+)\leftrightarrow(2,2),\ (4,+)\leftrightarrow(0,0),$$
at weights $0,\frac12,1,1,\frac32,\frac32,\frac32,2,2$. Here $(j,\pm)$ is $\fso_3$-spin $j$ with the sign of $-1\in O_3$, and $\fso_4$-weights are
written as pairs of $\fsl_2$-labels. One further horizontal type occurs in this range. The type $(4,-)$ first occurs at weight $5/2$: take four weight-$1$ fermions from distinct columns and a weight-$0$ fermion from one of those columns, all at mode $-1/2$. The raising operator gives a repeated fermion in that column, so their product is a spin-$4$ highest vector. Odd fermion number and spin $4$ require at least five fermions. At that weight $T_{(4,-)}=0$. Indeed the conformal embedding has standard $\fsl_2$ levels $(8;3,3)$, so a simultaneous highest vector of spin $4$ and labels $(x,y)$ would require
\[
 \frac52=2+\frac{x(x+2)+y(y+2)}{20},\qquad 0\leq x,y\leq3.
\]
The possible summands in the numerator are $0,3,8,15$, and no two sum to $10$.
For $n=2$ the data are: $\mathbf 1\leftrightarrow(0,0)$ at $0$; $\det\leftrightarrow(2,2)$ at $1$; and
$\rho_m\leftrightarrow\bigwedge^mR$ at $\frac m2$ for $1\leq m\leq4$, where $\rho_m$ is the two-dimensional $O_2$-module of charge $\pm m$.
\item \emph{Assembly.} For each input we determined $w(U)$ and retained the $\sigma$ realizing it with $\mathrm{Hom}_{O_n}(\sigma^*,U)\otimes
T_\sigma\ne0$. All retained inputs satisfy $2w(U)\leq4=r$, so the cochain lower bound follows from Theorem \ref{thm:construction}(2). In the weight conventions above the Casimir formula gives
\[
 h=w(U)+\frac{A(A+2-n)-\lambda(\lambda+n-2)}{2(n+4)}
 \qquad (r=4,\ n=2,3).
\]
The label $\nu$ is a constituent of the displayed multiplicity space.
\end{enumerate}
The tables give each resulting pair $(\nu,h)$ once, with one source $(A,\lambda)^\pm,\sigma$. We write $\nu=(a;x,y)$ for the three
$\fsl_2$-labels. In the level-zero table an integer $m$ in the $\sigma$ column denotes $\rho_m$. All rows have $x\equiv y\pmod2$.
This computation concerns only the lowest spaces of the specified untwisted inputs; it does not establish exhaustiveness for higher subquotients or twisted sectors.

\begin{table}[!ht]
\centering
\small
\begin{tabular}{cccc}
\multicolumn{4}{c}{$\cW_0(\fso_8,f_{\min})$, $c=2$, levels $(2;2,2)$}\\ \hline
$h$ & $\nu$ & $U$ & $\sigma$\\ \hline
$0$ & $(0;0,0)$ & $(0,0)^{+}$ & $\mathbf 1$ \\
$\tfrac{1}{12}$ & $(1;0,0)$ & $(1,0)^{+}$ & $\mathbf 1$ \\
$\tfrac{1}{4}$ & $(0;1,1)$ & $(1,-4)^{\pm}$ & $3$ \\
$\tfrac{1}{4}$ & $(1;0,0)$ & $(2,-5)^{\pm}$ & $4$ \\
$\tfrac{1}{3}$ & $(0;0,0)$ & $(2,0)^{-}$ & $\mathbf 1$ \\
$\tfrac{1}{3}$ & $(0;0,2)$ & $(1,-3)^{\pm}$ & $2$ \\
$\tfrac{1}{3}$ & $(0;2,0)$ & $(1,-3)^{\pm}$ & $2$ \\
$\tfrac{1}{3}$ & $(2;0,0)$ & $(2,0)^{+}$ & $\mathbf 1$ \\
$\tfrac{1}{2}$ & $(1;1,1)$ & $(1,-1)^{\pm}$ & $1$ \\
$\tfrac{7}{12}$ & $(0;1,1)$ & $(1,0)^{-}$ & $1$ \\
$\tfrac{7}{12}$ & $(1;0,2)$ & $(2,-3)^{\pm}$ & $2$ \\
$\tfrac{7}{12}$ & $(1;2,0)$ & $(2,-3)^{\pm}$ & $2$ \\
$1$ & $(0;2,2)$ & $(0,0)^{-}$ & $\det$ \\
$1$ & $(2;0,2)$ & $(2,-2)^{\pm}$ & $2$ \\
$1$ & $(2;2,0)$ & $(2,-2)^{\pm}$ & $2$ \\
\hline
\end{tabular}
\vspace{0.3em}
\begin{tabular}{cccc}
\multicolumn{4}{c}{$\cW_1(\fso_8,f_{\min})$, $c=0$, levels $(3;3,3)$}\\ \hline
$h$ & $\nu$ & $U$ & $\sigma$\\ \hline
$-\tfrac{1}{7}$ & $(0;0,0)$ & $(1,1)^{-}$ & $(0,+)$ \\
$0$ & $(0;0,0)$ & $(0,0)^{+}$ & $(0,+)$ \\
$0$ & $(1;0,0)$ & $(1,0)^{+}$ & $(0,+)$ \\
$\tfrac{1}{14}$ & $(0;1,1)$ & $(1,2)^{+}$ & $(1,-)$ \\
$\tfrac{1}{7}$ & $(0;0,2)$ & $(1,3)^{-}$ & $(2,+)$ \\
$\tfrac{1}{7}$ & $(0;2,0)$ & $(1,3)^{-}$ & $(2,+)$ \\
$\tfrac{1}{7}$ & $(2;0,0)$ & $(2,0)^{+}$ & $(0,+)$ \\
$\tfrac{3}{14}$ & $(0;1,1)$ & $(2,2)^{-}$ & $(1,-)$ \\
$\tfrac{3}{14}$ & $(1;1,1)$ & $(2,2)^{+}$ & $(1,-)$ \\
$\tfrac{2}{7}$ & $(0;0,2)$ & $(2,3)^{+}$ & $(2,+)$ \\
$\tfrac{2}{7}$ & $(0;2,0)$ & $(2,3)^{+}$ & $(2,+)$ \\
$\tfrac{2}{7}$ & $(1;0,0)$ & $(3,1)^{+}$ & $(0,+)$ \\
$\tfrac{2}{7}$ & $(1;0,2)$ & $(2,3)^{-}$ & $(2,+)$ \\
$\tfrac{2}{7}$ & $(1;2,0)$ & $(2,3)^{-}$ & $(2,+)$ \\
$\tfrac{2}{7}$ & $(2;0,0)$ & $(3,1)^{-}$ & $(0,+)$ \\
$\tfrac{3}{7}$ & $(0;0,0)$ & $(3,0)^{-}$ & $(0,+)$ \\
$\tfrac{3}{7}$ & $(3;0,0)$ & $(3,0)^{+}$ & $(0,+)$ \\
$\tfrac{1}{2}$ & $(1;1,1)$ & $(2,1)^{+}$ & $(1,-)$ \\
$\tfrac{1}{2}$ & $(2;1,1)$ & $(2,1)^{-}$ & $(1,-)$ \\
$\tfrac{4}{7}$ & $(0;2,2)$ & $(1,2)^{-}$ & $(1,+)$ \\
$\tfrac{4}{7}$ & $(1;0,2)$ & $(3,3)^{+}$ & $(2,+)$ \\
$\tfrac{4}{7}$ & $(1;2,0)$ & $(3,3)^{+}$ & $(2,+)$ \\
$\tfrac{4}{7}$ & $(2;0,2)$ & $(3,3)^{-}$ & $(2,+)$ \\
$\tfrac{4}{7}$ & $(2;2,0)$ & $(3,3)^{-}$ & $(2,+)$ \\
$\tfrac{9}{14}$ & $(0;1,1)$ & $(2,0)^{-}$ & $(1,-)$ \\
$\tfrac{9}{14}$ & $(0;1,3)$ & $(1,3)^{+}$ & $(2,-)$ \\
$\tfrac{9}{14}$ & $(0;3,1)$ & $(1,3)^{+}$ & $(2,-)$ \\
$\tfrac{6}{7}$ & $(1;2,2)$ & $(1,1)^{+}$ & $(1,+)$ \\
$1$ & $(0;2,2)$ & $(1,0)^{-}$ & $(1,+)$ \\
$1$ & $(2;0,2)$ & $(3,2)^{-}$ & $(2,+)$ \\
$1$ & $(2;2,0)$ & $(3,2)^{-}$ & $(2,+)$ \\
$1$ & $(3;0,2)$ & $(3,2)^{+}$ & $(2,+)$ \\
$1$ & $(3;2,0)$ & $(3,2)^{+}$ & $(2,+)$ \\
$\tfrac{3}{2}$ & $(0;3,3)$ & $(0,0)^{-}$ & $(0,-)$ \\
\hline
\end{tabular}
\end{table}

The finite construction gives $15$ distinct non-spinorial pairs at $\ell=0$ and $34$ at $\ell=1$. Conjecture \ref{conj:modules} also allows subquotients starting above the lowest space of an input. We record three features of these tables.
\begin{itemize}
\item The families of Corollary \ref{cor:families} appear: $(a;0,0)$ at $h=\frac{a^2}{12}$ for $\ell=0$, and at $h=\frac{a(a-1)}{14}$ for $\ell=1$. So do
$(0;2,2)$ at $h=1$, which is the $\theta$-odd part of $\cH$ (see Section \ref{sec:level0}), and $(0;3,3)$ at $h=\frac32$.
\item At $\ell=1$, the ordinary pair $((0;0,0),-1/7)$ comes from the trivial horizontal type in $U=(1,1)^-$. Its fermion weight is zero, so the
lower-cochain bound is automatic. Its ordinary lowest space is $\fg^\natural$-trivial. Write $c_{\mathrm{eff}}=c-24h_{\min}$ for the effective
central charge, where $h_{\min}$ is the smallest lowest conformal weight among irreducible ordinary modules. Here $c=0$ and $h_{\min}\leq-1/7$,
so $c_{\mathrm{eff}}\geq24/7$.
\item Distinct inputs can give the same irreducible lowest-space pair. For $n=2$, the paired input $U=(1,\pm5)$ gives $(\nu,h)=((0;0,0),0)$, the vacuum pair.
\end{itemize}

\end{document}